\documentclass{article}

\usepackage{arxiv2}

\usepackage{amsmath,amssymb,amsthm}

\usepackage{mathtools}
\usepackage{graphicx}
\usepackage{booktabs}
\usepackage{enumitem}
\usepackage{xcolor}

\usepackage[numbers,sort&compress]{natbib}
\usepackage{hyperref}
\usepackage{bbm}
\usepackage{pifont}
\usepackage{algorithm}
\usepackage{algpseudocode}

\newtheorem{definition}{Definition}
\newtheorem{proposition}{Proposition}
\theoremstyle{definition}
\newtheorem{remark}{Remark}

\providecommand{\affmark}[1]{\textsuperscript{#1}}
\newcommand{\cmark}{\ding{51}} % check mark
\newcommand{\xmark}{\ding{55}} % cross mark
\newcommand{\Z}{\mathcal{Z}}
\DeclareMathOperator*{\argmin}{arg\,min}

\newif\ifauthornotes
\authornotesfalse
\newcommand{\authornote}[1]{\ifauthornotes{\color{red}\textbf{[Author:} #1\textbf{]}}\fi}
\title{A closed-form zone coherence penalty for electric last-mile routing with nonlinear partial recharging}

\author{%
  {\large
       Catalina J. Villalba\,\raisebox{-0.35ex}{\href{https://orcid.org/0000-0001-5680-7709}{\includegraphics[scale=0.06]{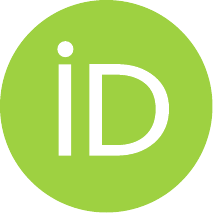}}}\affmark{a,*}}\
  \vskip 7pt
  {\small\itshape
    \affmark{a}\,Instituto de Computação, Universidade Estadual de Campinas (UNICAMP), Campinas, Brazil\\}
  \vskip 5pt
  {\small
    \affmark{*}\,Corresponding author.\quad
    \textit{E-mail address:} \texttt{catajv@unicamp.br} (C.~J.~Villalba).\par}
}

\date{\today}

\begin{document}
\maketitle
\begin{abstract}
Last-mile drivers tend to stay within operator-defined zones, while electric routes must respect battery range. We propose a closed-form zone coherence penalty with a single weight that counts zone transitions and re-entries: it prices transitions within a route and rewards cuts at zone boundaries across routes. We embed it in an electric vehicle routing problem with soft time windows (E-VRPTW) and nonlinear partial recharging, solved by a memetic algorithm whose Split decoder evaluates penalty, battery and charging together.

On 2021 Amazon Last Mile Routing Research Challenge (ALMRRC) routes, with synthetic charging stations and energy parameters and with time windows inactive, the penalty and the battery both act on route length, so splitting a route and recharging it are substitutes. On one route, and without battery constraints, moderate weights reorder stops without splitting and close {$61\%$} of the gap to the penalty's single-route lower bound at under $4\%$ extra travel. Across 25 routes, at a deliberately high stress-test weight where splitting partly reflects incomplete search and vehicles are cheap, a single partial recharge before the first customer cuts vehicle use from 3.72 to 3.05 routes relative to a depletion-only model. The penalty lowers zone transitions from 34.5 to 22.6 per solution, against 20.6 in executed driver tours; under a travel-plus-transition objective, the drivers' choices imply at least 79 s of travel per avoided transition.

Against MILP optima ($6$--$10$ customers) and incumbents ($12$ customers), the algorithm matches vehicle, charging and transition counts on nine of twelve small synthetic instances within $0.41\%$ of cost, and solves $76$ of $92$ Schneider benchmark instances feasibly.
\end{abstract}


% =====================================================================
\section{Introduction}
\label{sec:intro}
% =====================================================================

Electrifying urban delivery fleets couples two route-level requirements: \emph{zone coherence} and \emph{battery feasibility}. In last-mile delivery, drivers tend to finish one geographic zone before moving to the next; the winning entry of the 2021 Amazon Last Mile Routing Research Challenge (ALMRRC) exploited this regularity \cite{CookHeldHelsgaun2024}, as did other high-scoring methods \cite{Wu2022Drivers}, and Section~\ref{sec:driver-comparison} measures it on executed driver sequences, as earlier analyses of the challenge data also report \cite{SunArslan2025}. Electric vehicles add limited range and nonlinear partial recharging, which also shape route structure \cite{Montoya2017}.

The two requirements interact because both depend on route length: a route that crosses many zones lowers its zone cost when it is cut at a zone boundary, and a route that exceeds its battery is restored either by a recharge or by a cut. Planning them separately misprices the choice between reordering stops, recharging and adding a vehicle, and no model we know of prices zone order softly together with partial recharging: {territory-based approaches either design service districts for subsequent routing \cite{Sandoval2022,Lespay2022} or restrict routing decisions through territory assignments \cite{Schneider2015TerritoryVRP}, so zones enter as fixed assignments and are not priced}; data-driven last-mile methods {derive zone regularities from executed tours, as constraints and penalties extracted from historical sequences \cite{CookHeldHelsgaun2024} or as learned models \cite{Wu2022Drivers,DieterCaron2024}}; clustered electric routing imposes consecutive service within each cluster and prices cluster entries \cite{Jin2026CluEVRP}; and the electric vehicle routing problem with time windows (E-VRPTW), including its nonlinear-charging variants \cite{Montoya2017,Froger2019,Zhang2022Capacitated}, has no zone term (Table~\ref{tab:lit-positioning}).

We price coherence with a closed-form penalty controlled by a single coherence weight $\lambda_{\mathrm{Z}}$, which needs no training data and treats the operator's zones as advisory, and we ask three questions on real ALMRRC routes:
\begin{itemize}[leftmargin=2.6em,itemsep=1pt]
  \item[(RQ1)] How much coherence can reordering stops within a route achieve before the solver splits it?
  \item[(RQ2)] How can zone coherence be priced in an E-VRPTW with nonlinear partial recharging, and how does recharging under a pre-service charging policy change the trade-off between coherence and fleet size?
  \item[(RQ3)] Where do executed driver tours sit on that trade-off, and what weight do they imply?
\end{itemize}

Our contributions are:
\begin{itemize}[leftmargin=1.6em,itemsep=1pt]
  \item a zone coherence penalty $\Phi_{\mathrm{Z}}$ that counts \emph{transitions} (zone-boundary crossings) and \emph{re-entries} (returns to a zone already left), with an identity (Proposition~\ref{prop:phi-identity}) showing that $\Phi_{\mathrm{Z}}(R)=2T(R)-|\Z(R)|+1$, where $T(R)$ is the number of transitions of route $R$ and $|\Z(R)|$ the number of zones it visits. On a fixed customer set the re-entry term therefore only doubles the price of a transition, while across routes the identity determines how much each cut saves; it also gives the lower bounds used to read the experiments;
  \item an E-VRPTW with nonlinear partial recharging that includes this penalty (model M3b, which answers the first part of RQ2), using a saturating exponential recharge profile whose closed-form inverse gives exact recharge times for that profile and keeps feasibility checks inside the decoder cheap;
  \item a hybrid memetic algorithm whose Split decoder scores the penalty, battery and charging rules in one pass and places at most one recharge per route, before its first customer, tested on ALMRRC routes of $90–160$ stops in the tiers and up to $183$ in the weight sweep;
  \item a computational study on ALMRRC that addresses RQ1--RQ3 through a sweep of $\lambda_{\mathrm{Z}}$, a three-tier ablation and a comparison with executed driver tours; and
  \item a validation against exact mixed-integer linear programming (MILP) solutions on small instances and against the Schneider E-VRPTW benchmark.
\end{itemize}

Section~\ref{sec:lit} reviews the literature. Section~\ref{sec:problem} states the problem and Section~\ref{sec:formulation} develops the model family: the baseline M1, a capacitated vehicle routing problem with soft time windows (CVRPTW), the zone model M2, and the electric extensions M3a (depletion without recharging) and M3b (nonlinear partial recharging). Section~\ref{sec:method} describes the memetic algorithm. Section~\ref{sec:experiments} validates the solver against MILP solutions and the Schneider benchmark, then calibrates the battery, defines the coherence metrics, reports the sweep of $\lambda_{\mathrm{Z}}$, the single-route ablation, the multi-route tiers and the driver comparison. Section~\ref{sec:discussion} discusses the findings and their limitations, and Section~\ref{sec:conclusion} concludes.

% =====================================================================
\section{Literature review}
\label{sec:lit}
% =====================================================================

% ---------------------------------------------------------------------
\subsection{The VRPTW and hybrid genetic search}
\label{sec:lit-vrptw}
% ---------------------------------------------------------------------

The vehicle routing problem (VRP) with time windows (VRPTW) has been studied since {the seminal work of Solomon \cite{Solomon1987}, who introduced the classical VRPTW benchmark instances and studied several route-construction heuristics}; the exact and heuristic methods that followed, including branch-and-cut, branch-and-price-and-cut, large neighborhood search and population-based metaheuristics, are surveyed by {Toth and Vigo \cite{TothVigo2014}}.

Among metaheuristics, the giant-tour/Split memetic architecture {introduced by Prins \cite{Prins2004} and subsequently developed into the hybrid genetic search (HGS) framework by Vidal \cite{Vidal2012HGS}} has become a leading approach for VRP variants. HGS represents solutions as \emph{giant tours}, permutations of the customers without depot visits, which the \emph{Split} algorithm decodes into multi-route solutions by solving a shortest-path problem over an auxiliary graph whose arcs are candidate routes; {Vidal \cite{Vidal2016Split}} showed that Split runs in $\mathcal{O}(n)$ time for the capacitated VRP under mild assumptions. Combined with local search and population-diversity control, as in the open-source implementation of {Vidal \cite{VidalHGS2022}}, this architecture has produced state-of-the-art results on capacitated VRP (CVRP) benchmarks, and its extension with adaptive diversity management {by Vidal \cite{Vidal2013HGSTW}} on VRPTW-class benchmarks. We retain the giant-tour and Split representation; the evolutionary loop is simplified (Section~\ref{sec:evolution}), and the decoder is extended to evaluate the zone penalty and battery feasibility (Section~\ref{sec:split}).

% ---------------------------------------------------------------------
\subsection{The electric VRPTW and nonlinear charging}
\label{sec:lit-evrptw}
% ---------------------------------------------------------------------

Electric vehicle routing emerged as a distinct area with the green VRP of {Erdo\u{g}an and Miller-Hooks \cite{ErdoganMillerHooks2012}}, which introduced refueling stations into the routing decision. {Schneider et al.\ \cite{Schneider2014}} extended it to time windows, defining the E-VRPTW and solving it with a hybrid of variable neighborhood search and tabu search.

Two assumptions of the original E-VRPTW have since been relaxed. {Keskin and \c{C}atay \cite{KeskinCatay2016}} lifted the requirement of full recharging, showing that partial recharging yields shorter routes. {Montoya et al.\ \cite{Montoya2017} introduced nonlinear charging functions into the electric vehicle routing problem, relating the state of charge to the charging duration and representing this relationship by piecewise-linear concave approximations that account for the declining charging rate as the state of charge increases}, and showed that ignoring this nonlinearity yields infeasible plans when charging times are underestimated and overly conservative ones when they are overestimated. The piecewise-linear form suits MILP models. We instead assume a saturating exponential profile (Section~\ref{sec:M3b}), whose closed-form inverse gives the exact charging time needed to reach a given energy level, so feasibility checks inside local search need no discretization. The recharge times are exact for this assumed profile, which is not fitted to measured charging curves (Section~\ref{sec:discussion}).

Subsequent work refined the nonlinear-charging E-VRP: {Froger et al.\ \cite{Froger2019}} proposed improved formulations and algorithmic components, and {Lee \cite{Lee2020}} developed a branch-and-price method that embeds the nonlinear charging function in the pricing subproblem. Heterogeneous fleets, multiple charging technologies and capacitated stations have been studied by {Hiermann et al.\ \cite{HiermannPuchinger2016}, Nafstad et al.\ \cite{Lee2024BPC} and Lam et al.\ \cite{Zhang2022Capacitated}}, respectively; {the latter} combine time windows with piecewise-linear recharging. Computational studies show that partial recharging outperforms full recharging \cite{KeskinCatay2016,Montoya2017}. {Desaulniers et al.\ \cite{Desaulniers2016Exact}} solve the E-VRPTW with full and partial recharging exactly by branch-price-and-cut on instances with up to $100$ customers and $21$ stations; most last-mile routes are larger, with a median of $150$ and up to $221$ stops in our 300-route ALMRRC sample (Table~\ref{tab:dataset}).

% ---------------------------------------------------------------------
\subsection{Districting, territory design and routing}
\label{sec:lit-districting}
% ---------------------------------------------------------------------

{Districting and territory-design problems, including applications related to routing, are surveyed and discussed in the edited volume of R\'ios-Mercado \cite{RiosMercado2020}.} One line of work first designs territories, through clustering, set partitioning or optimization over basic spatial units, and then routes within each, as in {Haugland et al.\ \cite{Haugland2007}} (delivery districts under stochastic demand), {Lei et al.\ \cite{LeiLaporteGuo2012}} (districting for routing with stochastic customers) and {Bender et al.\ \cite{Bender2018}} (districting for parcel delivery services). {Recent last-mile applications follow the same design-then-route logic: Sandoval et al.\ \cite{Sandoval2022} design delivery districts for an express postal company, and Lespay and Suchan \cite{Lespay2022} model territory design for a multi-period VRPTW as a mixed-integer program, compute territories from past demand and use them for operational routing in the following period.} Territory design has also been studied without a routing component, for example {by Nucamendi-Guill\'en et al.\ \cite{NucamendiGuillen2018}, who design sales territories with a bilevel model, whose bilevel model evaluates salesperson routes at the lower level}.

{The territory-based routing framework of Schneider et al.\ \cite{Schneider2015TerritoryVRP} is particularly relevant, because it studies the trade-off between service consistency and routing flexibility under time-window constraints: territories are designed in a first phase, and daily routes are planned within them in a second.} {Territory-based routing} captures zone locality but assumes that a suitable partition is available and that strict adherence to it is desirable. The second assumption is problematic in last-mile delivery, where zone boundaries are coarse and an occasional cross-zone move can reduce travel, and it is the one we relax. We retain the first, taking the partition as exogenous (Assumption~A2, Section~\ref{sec:problem}); ALMRRC supplies an operator-defined zone label for every stop, so the partition is observed. Our penalty $\Phi_{\mathrm{Z}}$ treats it as advisory: deviations are permitted at a controllable rate, and the penalty depends on the order of stops within a route, not only on which zones a route serves.

The closest combinatorial relatives of zone coherence are clustered routing problems. In the clustered VRP, each cluster of customers must be served by a single vehicle in consecutive visits \cite{Battarra2014Clustered}; the soft-clustered VRP keeps the single-vehicle requirement but drops the consecutive-visit requirement \cite{HintschIrnich2020}. Jin et al.\ \cite{Jin2026CluEVRP} extend the clustered VRP to electric vehicles, with charging stations inside or outside clusters, consecutive service within each cluster, and vehicle start-up, cluster-entry and energy costs, on instances adapted from clustered VRP benchmarks. It is the closest model to ours; it differs in treating clusters as service blocks rather than pricing the order of zones within a route, and in its data. A zone-coherent route in the sense of Section~\ref{sec:problem} satisfies the consecutive-visit requirement for its own zones, so $\Phi_{\mathrm{Z}}$ can be read as a soft, route-level relaxation of that requirement that, unlike both problems, does not assign each zone to a single vehicle. 

A different kind of regularity, across days instead of within a route, is studied in the consistent VRP literature \cite{Groer2009,Kovacs2014,Feillet2014}, which penalizes or constrains changes in driver assignment and arrival times. It shares our premise that a soft regularity term can justify a modest increase in travel cost; $\Phi_{\mathrm{Z}}$ applies that premise within a route.

% ---------------------------------------------------------------------
\subsection{Data-driven last-mile routing and the Amazon challenge}
\label{sec:lit-lastmile}
% ---------------------------------------------------------------------

ALMRRC \cite{Merchan2022} released $9{,}184$ historical delivery routes ($6{,}112$ in the training release and $3{,}072$ in the evaluation release; all instances used here come from the training release) executed by Amazon drivers in five US metropolitan areas. Each route carries stop-level metadata (geolocations, zone labels, package dimensions and, for some packages, time windows) and the stop sequence the driver actually followed. Windows are sparse: a training route has on average $18.6$ packages with a time window out of $238.5$ \citep[Table~2]{Merchan2022}, about $8\%$. Our experiments do not load them (Section~\ref{sec:exp-data}). Submissions were scored by their similarity to these executed sequences and not by travel time, on the premise that experienced drivers encode operational knowledge that distance- or time-optimal routing misses \cite{Merchan2022}.

Zone sequencing proved central in the challenge, {although the mechanisms differ. The winning approach of Cook et al.\ \cite{CookHeldHelsgaun2024} encodes regularities identified in historical driver tours, including zone precedences, as constraints and penalties within a local-search framework; Wu et al.\ \cite{Wu2022Drivers} learn a probabilistic (Markov) model of zone sequences for zone-level planning before ordering the stops within each zone; Dieter et al.\ \cite{DieterCaron2024} combine machine learning and optimization in a hybrid decision-support framework; and Zattoni Scroccaro et al.\ \cite{ZattoniScroccaro2024} recover routing preferences from observed routes by inverse optimization}; Sun and Arslan \cite{SunArslan2025} learn a transition weight matrix from features of high-quality executed routes and use it in a TSP solver. All rest on the premise that drivers complete one zone before moving to the next, and that preserving this regularity yields solutions closer to operational practice. The winning entry is itself an optimization method; what distinguishes it from ours is the source of the zone term. Its precedence penalties are estimated from historical sequences and target sequence similarity, whereas $\Phi_{\mathrm{Z}}$ is closed-form, has one weight, needs no historical data and enters a routing objective together with an energy model.

% ---------------------------------------------------------------------
\subsection{Positioning of the present work}
\label{sec:lit-positioning}
% ---------------------------------------------------------------------

Table~\ref{tab:lit-positioning} positions this paper against the most directly comparable references. The \emph{Within-route order} column records whether the zone term depends on the order of stops within a route, as opposed to which customers a route serves.

Unlike the {data-driven} approaches, we encode coherence as a parametric penalty whose single weight $\lambda_{\mathrm{Z}}$ moves the solution from the travel-optimal one ($\lambda_{\mathrm{Z}}=0$) toward increasingly coherent ones; the limit $\lambda_{\mathrm{Z}}\to\infty$ is the cheapest partition into single-zone routes, an operationally degenerate solution (Remark~\ref{rem:phi-scale}). The weight must be chosen for the instance (Sections~\ref{sec:exp-pareto} and~\ref{sec:driver-comparison}), and the resulting trade-offs can be inspected by operations managers.

\begin{table}[h]
\centering
\small
\caption{Positioning relative to the closest prior work. TW: time windows; Battery (NL): battery with nonlinear (including piecewise-linear) charging; Within-route order: whether the zone or cluster term depends on the order of stops within a route. \cmark\ denotes that the feature is treated; \xmark\ that it is not. {In the zone columns, \emph{hard} denotes a territory- or cluster-assignment mechanism (constraints, not an objective penalty); \emph{derived}, constraints and penalties extracted from historical driver tours; \emph{learned}, a learned zone-sequence model; \emph{soft}, a closed-form penalty in the objective.} $^{a}$In the model; time windows bind only in the Schneider benchmark, where the zone penalty is off, and the recharge profile is linear (Section~\ref{sec:schneider}).}
\label{tab:lit-positioning}
\begin{tabular}{lccccc}
\toprule
Reference & TW & Battery (NL) & Zone penalty & Within-route order & Last-mile data \\
\midrule
\cite{Schneider2014}                & \cmark & \xmark & \xmark & \xmark & \xmark \\
\cite{Montoya2017}                  & \xmark & \cmark & \xmark & \xmark & \xmark \\
\cite{Froger2019}                   & \xmark & \cmark & \xmark & \xmark & \xmark \\
\cite{Zhang2022Capacitated}         & \cmark & \cmark & \xmark & \xmark & \xmark \\
\cite{Battarra2014Clustered} & \xmark & \xmark & hard & hard & \xmark \\
\cite{HintschIrnich2020}   & \xmark & \xmark & hard & \xmark & \xmark \\
\cite{Jin2026CluEVRP} & \xmark & \xmark\authornote{Check the charging profile in Jin et al.\ (2026) and set \cmark\ or \xmark.} & hard & hard & \xmark \\
\cite{Schneider2015TerritoryVRP}    & \cmark & \xmark & hard   & \xmark & \xmark \\
\cite{Wu2022Drivers}                & \xmark & \xmark & learned & learned & \cmark \\
\cite{CookHeldHelsgaun2024}         & \cmark & \xmark & {derived} & {derived} & \cmark \\
\textbf{This paper}                  & \cmark$^{a}$ & \cmark & soft   & soft & \cmark \\
\bottomrule
\end{tabular}
\end{table}

% =====================================================================
\section{Problem description}
\label{sec:problem}
% =====================================================================

We consider a last-mile operation in which a fleet of homogeneous electric vehicles departs from a central depot, serves geographically dispersed customers, and returns within a single planning horizon. The setting follows the urban networks of ALMRRC \cite{Merchan2022}, where each route is the daily workload of one driver in one vehicle. The model nevertheless allows up to $|K|$ vehicles at a fixed cost $\gamma$ per route, so a multi-route solution spreads one driver-day over several vehicle-days; Section~\ref{sec:discussion} discusses what this implies for the vehicle counts we report.

The area is partitioned into a fixed set of zones $\mathcal{Z}$, sub-regions defined by the operator for planning and territory management (e.g.\ postal sectors, census tracts or delivery areas), and each customer belongs to exactly one zone. ALMRRC zone labels are operator-assigned and need not be contiguous. Our loader uses each label as given; stops without a zone label are assigned to one placeholder zone, so they count as a single zone in $\Phi_{\mathrm{Z}}$ and in the coherence metrics. A \emph{zone-coherent} route completes all deliveries in a zone before moving to the next and never returns to a zone it has left. Coherence is expected to simplify navigation and package handling for drivers, and executed ALMRRC tours show this regularity (Section~\ref{sec:driver-comparison}); we take it as a modeling premise and do not quantify these benefits here. Because strict coherence is often unattainable without high cost, we penalize deviations from it in the objective and do not impose it as a hard constraint.

Each vehicle has load capacity $Q$, and each customer $i$ has a time window $[e_i, l_i]$: early arrival means waiting, late arrival is penalized, and service takes a fixed dwell time $s_i$. Each vehicle leaves the depot with a full battery of capacity $Q_b$ (in energy units) and consumes energy at rate $h$ per unit of travel time. If a route cannot be completed on one charge, the vehicle must visit one or more charging stations from the set $F$. Charging is \emph{partial}: the vehicle need not charge fully, but the recharge rate falls as the battery fills, following the concave profile of Section~\ref{sec:M3b}.

Formally, an instance is the tuple
\begin{equation}
\mathcal{I} \;=\;
\bigl(G,\; \{q_i, s_i, e_i, l_i, z_i\}_{i \in V_0},\;
Q,\; K,\; Q_b,\; h,\; \alpha,\; F,\; \mathcal{Z}\bigr),
\label{eq:instance}
\end{equation}
with components:

\begin{description}[leftmargin=2.6em,itemsep=2pt,topsep=3pt]
\item [$G = (N', A)$] A complete directed graph on $N' = \{0\} \cup V_0 \cup F$, where node~$0$ is the depot, $V_0 = \{1,\dots,n\}$ the customers and $F$ the charging stations. Arc $(i,j) \in A$ has travel time $d_{ij} \ge 0$. The non-electric models M1 and M2 use the subgraph induced by $\{0\} \cup V_0$, with arc set $A_N=\{(i,j)\in A: i,j\in\{0\}\cup V_0,\ i\ne j\}$.
  \item[$q_i$] Demand of customer $i$, in the units of $Q$ (in ALMRRC, the total volume of the stop's packages, $\text{depth}\times\text{height}\times\text{width}$ in cm$^3$).
  \item[$s_i$] Service time at customer $i$, incurred between arrival and departure (in ALMRRC, the sum of the planned service times of the stop's packages, in seconds; $30$~s is used where a package has none).
  \item[$e_i,l_i$] Time window of customer $i$; arrival before $e_i$ means waiting, and arrival after $l_i$ is permitted but penalized, since windows are soft (Section~\ref{sec:M1}).
  \item[$z_i \in \mathcal{Z}$] Zone of customer $i$, exogenous and unique (assumption~A2).
  \item [$Q$] Vehicle load capacity, common to the fleet (assumption~A1) (in ALMRRC, the executor capacity recorded for the route, in cm$^3$; $4\times10^{6}$~cm$^3$ where it is missing).
  \item [$K$] Fleet of $|K|$ homogeneous vehicles; a solution uses at most $|K|$ routes.
  \item [$Q_b$] Battery capacity; every vehicle leaves the depot fully charged.
  \item[$h$] Energy consumed per unit of travel time, so arc $(i,j)$ consumes $h\,d_{ij}$ independently of load (assumption~A3).
  \item [$\alpha$] Rate parameter of the concave recharge profile (Section~\ref{sec:M3b}).
  \item [$F$] Charging stations, each with unlimited capacity and revisitable within a route (assumption~A6).
  \item [$\mathcal{Z}$] Zone partition, fixed over the planning horizon.
\end{description}

\noindent The penalty weights $\lambda_{\mathrm{Z}}$, $\lambda_{\mathrm{TW}}$ and $\lambda_{\mathrm{ch}}$ and the per-route cost $\gamma$ express planner priorities; they are introduced with the model variants in Section~\ref{sec:formulation}. Instance parameters are collected in Table~\ref{tab:parameters} and the default weights in Table~\ref{tab:exp-setup}.

We adopt the following assumptions:
\begin{enumerate}[label=\textbf{A\arabic*.},leftmargin=3em,itemsep=3pt]
  \item Homogeneous fleet: all vehicles have the same capacity, battery size and energy consumption rate.
  \item Fixed zone partition: the zone assignment $z_i$ is exogenous and fixed over the planning horizon, and zones do not overlap.
  \item Linear energy consumption: depletion on arc $(i,j)$ equals $h \cdot d_{ij}$, independent of load.
  \item Single depot: all routes start and end at node $0$.
  \item Time-window terms are evaluated at customers and never at stations. Windows are soft throughout: lateness is penalized through the violation $W(R)$ defined in~\eqref{eq:tw-violation}, not forbidden.
  \item Stations have unlimited capacity (no queuing) and may be revisited within a route; station capacity could be added through queuing constraints without changing the structure of the formulation.
\end{enumerate}

A1 and A3 are standard in the E-VRPTW literature \cite{Schneider2014,KeskinCatay2016,Montoya2017}, although A3 simplifies the load-dependent consumption modeled in part of that literature \cite{Goeke2015}; both are consistent with the data available in our experiments (Section~\ref{sec:experiments}).

A \emph{feasible solution} serves every customer exactly once with at most $|K|$ routes, none exceeding the capacity $Q$, and, in the electric models M3a and M3b, keeps the state of charge non-negative along every route (constraints \eqref{eq:M1-part}--\eqref{eq:M1-fleet}, \eqref{eq:M3a-feasibility} and \eqref{eq:M3b-feasibility}). Time windows are \emph{soft}, then, violations do not affect feasibility but enter the objective through $\lambda_{\mathrm{TW}}\,W(R)$, so the model covers operations in which windows express preferences and not contractual delivery intervals. Solution quality is measured by the objective of the applicable model (Section~\ref{sec:formulation}).

% =====================================================================
\section{Mathematical formulation}
\label{sec:formulation}
% =====================================================================

We develop a family of models of increasing complexity that share a combinatorial structure and differ in their objective terms and route-feasibility requirements. Section~\ref{sec:notation} fixes notation, and Sections~\ref{sec:M1}--\ref{sec:M3b} present M1 to M3b in order of generality.

% =====================================================================
\subsection{Notation and preliminaries}
\label{sec:notation}
% =====================================================================

Let $G = (N', A)$ be the graph of \eqref{eq:instance}. The non-electric models use $N = \{0\} \cup V_0$; M3a and M3b use $N' = N \cup F$, and the MILP of M3b uses $N'' = \{0\} \cup V_0 \cup F'$ with the station copies of Section~\ref{sec:M3b}. A \emph{route} is a sequence $R = (r_0 = 0,\, r_1,\, \dots,\, r_{n_R},\, r_{n_R+1} = 0)$ of $n_R$ non-depot stops, indexed by position $p$. In M1--M3a every stop is a customer; in M3b some stops may be stations, and $R^{c}$ denotes the subsequence of customers of $R$. A \emph{solution} $\mathcal{R}$ partitions $V_0$ among $m = |\mathcal{R}| \le |K|$ routes. In the MILPs, $k \in K$ indexes vehicles and big-$M$ constants are written $\bar{M}$. The depot and the stations carry no zone label, so zone terms involve customers only (Remark~\ref{rem:arcs}). Table~\ref{tab:parameters} lists the instance parameters.

\begin{table}[ht]
\centering
\caption{Model parameters.}
\label{tab:parameters}
\begin{tabular}{lp{9cm}}
\toprule
\textbf{Symbol} & \textbf{Meaning} \\
\midrule
$d_{ij}$              & Travel time on arc $(i,j) \in A$, the single ALMRRC metric used throughout; the results sections call $\sum d_{ij}$ over a solution ``travel distance'' for readability. \\
$q_i$                 & Demand of customer $i \in V_0$ \\
$s_i$                 & Service time at customer $i \in V_0$ ($s_0 = 0$, and $s_f = 0$ at stations) \\
$[e_i,\, l_i]$        & Time window of customer $i \in V_0$ \\
$z_i \in \mathcal{Z}$ & Zone of customer $i \in V_0$ \\
$Q$                   & Vehicle load capacity \\
$Q_b$                 & Battery energy capacity (models M3a--M3b) \\
$h$                   & Energy consumption rate (energy per unit travel time) \\
$\alpha$              & Rate parameter of the nonlinear recharge profile \eqref{eq:phi-exact} (model M3b) \\
$\Delta t^{*}$        & Reference charge duration used to calibrate $\alpha$, defined by $\phi(0,\Delta t^{*}) = 0.8\,Q_b$ \\
$g$                   & Inverse recharge rate (time per unit energy) of the linear profile $\phi_{\mathrm{lin}}$ (Section~\ref{sec:M3b}), used only in the exact validation and the Schneider benchmark \\
$\nu$                 & Number of copies of each charging station (Section~\ref{sec:stations}) \\
$|K|$                 & Fleet size (maximum number of routes) \\
$\gamma$              & Fixed cost per route (fleet-size weight) \\
\bottomrule
\end{tabular}
\end{table}

For a route $R$, the travel time and the load are
\begin{equation}
    c(R) \;=\; \sum_{p=0}^{n_R} d_{r_p,\,r_{p+1}},
    \qquad
    \ell(R) \;=\; \sum_{p:\, r_p \in V_0} q_{r_p}.
    \label{eq:cost-load}
\end{equation}

Arrival times follow the wait-if-early recurrence
\begin{equation}
    \tau_{r_1} = \max\!\bigl(d_{0,r_1},\, e_{r_1}\bigr),
    \qquad
    \tau_{r_p} = \max\!\bigl(\tau_{r_{p-1}} + s_{r_{p-1}} + d_{r_{p-1},r_p},\;
                               e_{r_p}\bigr),
    \quad p \ge 2,
    \label{eq:arrival}
\end{equation}
with $s_f = e_f = 0$ at stations, and the cumulative time-window violation is
\begin{equation}
    W(R) \;=\; \sum_{p:\, r_p \in V_0} \max\!\bigl(0,\; \tau_{r_p} - l_{r_p}\bigr).
    \label{eq:tw-violation}
\end{equation}

% =====================================================================
\subsection{Model M1: capacitated VRP with soft time windows}
\label{sec:M1}
% =====================================================================

M1 is a capacitated vehicle routing problem with soft time windows (CVRPTW). It seeks a partition $\mathcal{R}$ minimizing travel time, time-window excess and fleet size:
\begin{align}
    \min_{\mathcal{R}} \quad &
    \sum_{R \in \mathcal{R}} \bigl[\, c(R) + \lambda_{\mathrm{TW}}\, W(R) + \gamma \,\bigr]
    \label{eq:M1-obj}\\[4pt]
    \text{subject to}\quad &
    {\color{black}\sum_{R \in \mathcal{R}}\sum_{p=1}^{n_R}\mathbbm{1}[r_p = i] = 1,}
    \quad {\color{black}\forall i \in V_0,}
    \label{eq:M1-part}\\
    & \ell(R) \le Q, \quad \forall R \in \mathcal{R},
    \label{eq:M1-cap}\\
    & |\mathcal{R}| \le |K|.
    \label{eq:M1-fleet}
\end{align}

Constraint~\eqref{eq:M1-part} serves every customer exactly once, \eqref{eq:M1-cap} enforces capacity and \eqref{eq:M1-fleet} bounds the number of routes. The weight $\lambda_{\mathrm{TW}} > 0$ trades travel efficiency against schedule adherence, and the per-route cost $\gamma\geq 0$, which contributes $\gamma |\mathcal{R}|$, penalizes the number of vehicles; $\gamma =0$ and no lateness recover the pure travel-time objective.

For reference, M1 admits the standard three-index formulation; the exact validation of Section~\ref{sec:milp-validation} solves instead the two-index model of Appendix~\ref{app:milp}, which adds stations and scores transitions across station visits. Let $x_{ij}^k \in \{0,1\}$ indicate that vehicle~$k$ traverses arc $(i,j)$, and let $u_i$, $\tau_i \ge 0$ and $w_i \ge 0$ be the cumulative load after serving customer~$i$, the arrival time and the time-window excess at customer~$i$; the depot departs at $\tau_0 = 0$ with $s_0 = 0$.

\begin{align}
    \min \quad &
    \sum_{k \in K}\sum_{(i,j)\in {\color{black}A_N}} d_{ij}\,x_{ij}^k
    + \lambda_{\mathrm{TW}} \sum_{i \in V_0} w_i
    + \gamma \sum_{k \in K}\sum_{j \in V_0} x_{0j}^k
    \label{eq:M1-milp-obj}\\
    \text{s.t.}\quad &
    \sum_{k \in K}\sum_{j \ne i} x_{ij}^k = 1,
    &&\forall i \in V_0,
    \label{eq:M1-visit}\\
    &\sum_{j \in N} x_{ji}^k = \sum_{j \in N} x_{ij}^k,
    &&\forall i \in V_0,\ \forall k \in K,
    \label{eq:M1-flow}\\
    &\sum_{j \in V_0} x_{0j}^k \le 1,
    &&\forall k \in K,
    \label{eq:M1-depart}\\
    &u_j \ge u_i + q_j - Q\!\Bigl(1-\textstyle\sum_k x_{ij}^k\Bigr),
    &&\forall i,j \in V_0,\ i \ne j,
    \label{eq:M1-load}\\
    &q_i \le u_i \le Q,
    &&\forall i \in V_0,
    \label{eq:M1-cap-milp}\\
    &\tau_j \ge \tau_i + s_i + d_{ij}
               - \bar{M}\!\Bigl(1-\textstyle\sum_k x_{ij}^k\Bigr),
    &&\forall (i,j) \in {\color{black}A_N},\ j \ne 0,
    \label{eq:M1-time}\\
    &e_i \le \tau_i,\quad w_i \ge \tau_i - l_i,\quad w_i \ge 0,
    &&\forall i \in V_0,
    \label{eq:M1-tw}\\
    &x_{ij}^k \in \{0,1\}.
    \label{eq:M1-bin}
\end{align}
Constraint~\eqref{eq:M1-flow} conserves flow, so a vehicle that visits a customer also leaves it, but it does not exclude subtours disconnected from the depot. The load constraints~\eqref{eq:M1-load} exclude them when $q_j > 0$ for every customer, and the time constraints~\eqref{eq:M1-time} exclude them whenever travel or service times along a cycle are positive. Arcs into the depot are excluded from \eqref{eq:M1-time}, since the single depot node carries the common departure time and timing the return through it would close a cycle.

% =====================================================================
\subsection{Model M2: CVRPTW with zone coherence penalty}
\label{sec:M2}
% =====================================================================

\emph{Zone coherence} formalizes the requirement that a vehicle complete service in one zone before entering another, avoiding back-and-forth movement across zones. We measure deviations from this ideal with a route-level penalty.

Let $R^{c} = (c_1,\dots,c_{n^c})$ be the customer subsequence of a route $R$ (equal to $(r_1,\dots,r_{n_R})$ in M1--M3a), and write $\zeta_p = z_{c_p}$ for the zone of its $p$-th customer. For $p \ge 2$, two binary indicators capture the undesirable moves:
\begin{align}
    \delta_p(R) &= \mathbbm{1}\bigl[\zeta_p \ne \zeta_{p-1}\bigr],
    \label{eq:delta}\\
    \rho_p(R)   &= \mathbbm{1}\bigl[\zeta_p \ne \zeta_{p-1}
                   \;\wedge\; \exists\, j \le p-2 : \zeta_j = \zeta_p\bigr].
    \label{eq:rho}
\end{align}
The \emph{transition indicator} $\delta_p$ equals one when the route crosses a zone boundary at position $p$; the \emph{re-entry indicator} $\rho_p$ equals one when the newly entered zone was visited and left earlier on the same route.

\begin{definition}[zone coherence penalty] For a route $R$, the zone coherence penalty is
\begin{equation}
\Phi_{\mathrm{Z}}(R) \;\coloneqq\; \sum_{p=2}^{n^c}
\bigl[\,\delta_p(R) + \rho_p(R)\,\bigr].
\label{eq:zone-penalty}
\end{equation}
\end{definition}

Each transition costs one unit and each re-entry one more, so a re-entry costs two units against one for a first-time transition. The two counts are not independent. Write $T(R)=\sum_{p=2}^{n^c}\delta_p(R)$ for the number of transitions of $R$ and $\Z(R)$ for the set of zones it visits.

\begin{proposition}[Structure of $\Phi_{\mathrm{Z}}$]
\label{prop:phi-identity}
For every route $R$ with at least one customer,
\begin{equation}
\sum_{p=2}^{n^c}\rho_p(R) \;=\; T(R) - \bigl(|\Z(R)|-1\bigr),
\qquad
\Phi_{\mathrm{Z}}(R) \;=\; 2\,T(R) - |\Z(R)| + 1 .
\label{eq:phi-identity}
\end{equation}
Consequently $\Phi_{\mathrm{Z}}(R) \ge |\Z(R)|-1 \ge 0$, with $\Phi_{\mathrm{Z}}(R)=|\Z(R)|-1$ if and only if $R$ visits each of its zones in a single run, and $\Phi_{\mathrm{Z}}(R)=0$ if and only if $R$ is single-zone.
\end{proposition}
\begin{proof}
A transition at position $p$ enters a zone $\zeta_p \ne \zeta_{p-1}$. Either $\zeta_p$ appears for the first time, which happens exactly once for each zone of $\Z(R)$ other than $\zeta_1$, or it has appeared earlier, in which case $\rho_p(R)=1$. Hence the route has $T(R)-(|\Z(R)|-1)$ re-entries, and \eqref{eq:zone-penalty} gives the identity. Every zone of $\Z(R)$ other than $\zeta_1$ is entered at least once, so $T(R)\ge|\Z(R)|-1$, with equality exactly when no zone is re-entered; substituting into the identity gives the bounds.
\end{proof}

Proposition~\ref{prop:phi-identity} shows that, for a fixed customer set, $|\Z(R)|$ is constant, so the re-entry term doubles the transition penalty without distinguishing re-entries from first-time transitions: a change of $\Delta T$ transitions changes $\Phi_{\mathrm{Z}}$ by $2\Delta T$. Across routes, however, it affects customer partitioning. If a route $R$ is cut into $R_1$ and $R_2$, the total penalty falls by $1+|\Z(R_1)\cap\Z(R_2)|$ when the cut lies on a zone boundary and by $|\Z(R_1)\cap\Z(R_2)|-1$ when it lies inside a zone (which is then shared), so a cut never increases the penalty and a cut at a boundary always lowers it. The saving grows with the number of zones the two routes share, so across routes the penalty credits splitting a zone between vehicles instead of assigning it to one; the transition count $T(R)$ alone, under which a boundary cut saves one and an interior cut nothing, does not have this property. The experiments vary $\Phi_{\mathrm{Z}}$ as a whole, without a separate re-entry ablation. The identity also allows an MILP formulation without precedence variables, given below.

M2 adds the zone penalty to the objective of M1:
    \begin{equation}
    \min_{\mathcal{R}} \quad
    \sum_{R \in \mathcal{R}}
    \bigl[\, \gamma + c(R) + \lambda_{\mathrm{TW}}\,W(R) + \lambda_{\mathrm{Z}}\,\Phi_{\mathrm{Z}}(R) \,\bigr]
        \label{eq:M2-obj}
    \end{equation}
subject to \eqref{eq:M1-part}--\eqref{eq:M1-fleet}, where $\lambda_{\mathrm{Z}} \ge 0$ is the zone weight. Since $d_{ij}$ is a travel time, $\lambda_{\mathrm{Z}}$ is measured in seconds of travel per penalty unit.

\begin{remark}
\label{rem:phi-scale}
As $\lambda_{\mathrm{Z}}\to\infty$, optimal solutions of \eqref{eq:M2-obj} favor single-zone routes, requiring at least $|\Z|$ routes. In the absence of binding constraints, and if travel times satisfy the triangle inequality, merging same-zone routes saves $\gamma$ without increasing travel, so the non-electric models tend toward one route per zone. This limit is operationally degenerate, as each zone requires a separate depot round trip. Thus, the $57$ routes found for the $30$-zone calibration instance at $\lambda_{\mathrm{Z}}=10^4$ (Section~\ref{sec:exp-pareto}) indicate incomplete consolidation but not optimality. Normalizing the penalty per route does not change this limit; vehicle costs and fleet constraints determine its operational impact.
\end{remark}

To express $\Phi_{\mathrm{Z}}$ in the arc-flow framework, we use \eqref{eq:phi-identity}. Let $A_{V_0}=\{(i,j)\in A: i,j\in V_0,\ i\ne j\}$ be the customer-to-customer arcs. The transition term $\xi_{ij}^k = x_{ij}^k \cdot \mathbbm{1}[z_i \ne z_j]$, $(i,j)\in A_{V_0}$, is a constant multiple of $x_{ij}^k$ and needs no additional constraints. Let $\hat{A} = \{(u,v)\in A : u \in \{0\}\cup V_0,\ v \in V_0\}$ be the arcs entering a customer, including those leaving the depot, so that every customer on the route of vehicle $k$ has exactly one entering arc in $\hat{A}$ with $x^k_{uv}=1$, and let the binary $\omega_{z}^{k}$ indicate that vehicle $k$ serves zone $z$:
\begin{equation}
\omega_{z}^{k} \;\le\; \sum_{\substack{(u,v)\in \hat{A}\\ z_v = z}} x_{uv}^{k},
\qquad \omega_{z}^{k} \in \{0,1\},
\qquad \forall z \in \Z,\ \forall k \in K.
\label{eq:zone-visit}
\end{equation}
By \eqref{eq:phi-identity}, the zone term of vehicle $k$ is $2\sum_{(i,j)\in A_{V_0}} \xi^k_{ij} - \sum_{z\in\Z}\omega^k_z + \sum_{j\in V_0} x^k_{0j}$, where the last sum is one if vehicle $k$ is used and zero otherwise. Since $\omega^k_z$ enters with a negative coefficient, an optimal solution sets $\omega^k_z=1$ exactly for the zones that vehicle $k$ serves, so the term equals $\Phi_{\mathrm{Z}}$ of its route. Including the depot arcs in $\hat{A}$ is necessary, since the first customer of a route is entered from the depot. The objective of the three-index MILP for M2 is then
    \begin{equation}
        \min \quad
        \sum_k\sum_{(i,j)} d_{ij}\,x_{ij}^k
        + \lambda_{\mathrm{TW}} \sum_i w_i
        + \gamma \sum_{k \in K}\sum_{j \in V_0} x_{0j}^k
        + \lambda_{\mathrm{Z}} \sum_{k \in K} \Bigl[\, 2\!\!\sum_{(i,j)\in A_{V_0}}\!\! \xi_{ij}^k - \sum_{z\in\Z}\omega_z^k + \sum_{j\in V_0} x_{0j}^k \Bigr],
        \label{eq:M2-milp-obj}
    \end{equation}
subject to \eqref{eq:M1-visit}--\eqref{eq:M1-bin} and \eqref{eq:zone-visit}. This linearization is exact but is not needed in our validation: Appendix~\ref{app:milp} prices transitions only and shows that a transition-only optimum without re-entries is also optimal for the full objective.

\begin{remark}
\label{rem:arcs}
Restricting the zone terms of \eqref{eq:M2-milp-obj} to customer-to-customer arcs $A_{V_0}$ makes \eqref{eq:M2-milp-obj} agree with \eqref{eq:zone-penalty}, which never scores the depot arcs $(0,r_1)$ and $(r_{n_R},0)$, whose zone labels are undefined; the depot arcs enter \eqref{eq:zone-visit} only to register the zone of the first customer of a route. In M3b, $\Phi_{\mathrm{Z}}$ is evaluated on the customer subsequence $R^c$, so a station visit neither creates nor breaks a zone run: $z_a, f, z_a$ contributes no transition and $z_a, z_a, f, z_b$ contributes one. An arc-based count restricted to $A_{V_0}$ would miss the second transition, so the MILP used in Section~\ref{sec:milp-validation} scores customer--station--customer paths explicitly (Appendix~\ref{app:milp}).
\end{remark}

% =====================================================================
\subsection{Model M3a: M2 with battery depletion constraint}
\label{sec:M3a}
% =====================================================================

M3a adds to M2 a hard energy budget: no intermediate charging is permitted, so the battery must suffice for the entire route. Let $b_{r_p}^{\mathrm{arr}} \ge 0$ be the state of charge on arrival at $r_p$, with $b_{r_0}^{\mathrm{arr}} = Q_b$ (fully charged at the depot). Depletion is linear in travel time,
    \begin{equation}
        b_{r_p}^{\mathrm{arr}}
        \;=\; b_{r_{p-1}}^{\mathrm{arr}} - h \cdot d_{r_{p-1},\,r_p},
        \qquad p = 1,\dots,n_R+1,
        \label{eq:M3a-battery}
    \end{equation}
and battery feasibility requires
    \begin{equation}
        b_{r_p}^{\mathrm{arr}} \;\ge\; 0,
        \qquad \forall p \in \{1,\dots,n_R+1\},\ \forall R \in \mathcal{R}.
        \label{eq:M3a-feasibility}
    \end{equation}
The objective of M3a is \eqref{eq:M2-obj}; constraint \eqref{eq:M3a-feasibility} restricts the feasible set without changing the cost function.

% =====================================================================
\subsection{Model M3b: full electric VRPTW with nonlinear partial recharge}
\label{sec:M3b}
% =====================================================================

M3b is the full E-VRPTW: it extends M3a with intermediate recharging at the stations $F$. Stations are physical nodes of $F$ that a route may visit several times; constraint~\eqref{eq:M1-part} counts customers only. The MILP of Appendix~\ref{app:milp} represents repeated visits by copies $F'$, $|F'| = \nu |F|$, with node set $N'' = \{0\} \cup V_0 \cup F'$. For each stop $r_p$, let $b_{r_p}^{\mathrm{arr}}$ and $b_{r_p}^{\mathrm{dep}}$ be the state of charge on arrival and departure, and $\Delta t_{r_p} \ge 0$ be the charging time, non-zero only at stations. At customers and the depot no charging occurs:
    \begin{equation}
        b_{r_p}^{\mathrm{dep}} \;=\; b_{r_p}^{\mathrm{arr}},
        \qquad \Delta t_{r_p} = 0,
        \qquad r_p \in V_0 \cup \{0\},
        \label{eq:M3b-customer}
    \end{equation}
whereas at a station, a partial recharge adds the amount $\phi(\cdot,\cdot)$ defined below:
    \begin{equation}
        b_{r_p}^{\mathrm{dep}}
        \;=\; b_{r_p}^{\mathrm{arr}} + \phi\!\bigl(b_{r_p}^{\mathrm{arr}},\,\Delta t_{r_p}\bigr),
        \qquad b_{r_p}^{\mathrm{dep}} \;\le\; Q_b,
        \qquad r_p \in {\color{black}F}.
        \label{eq:M3b-station}
    \end{equation}
Consumption along arcs and battery feasibility are given by
    \begin{equation}
        b_{r_{p+1}}^{\mathrm{arr}}
        \;=\; b_{r_p}^{\mathrm{dep}} - h \cdot d_{r_p,\,r_{p+1}}
        \label{eq:M3b-arc}
    \end{equation}
with $b_{r_0}^{\mathrm{dep}} = Q_b$,
and
    \begin{equation}
        b_{r_p}^{\mathrm{arr}} \ge 0,\qquad 0 \le b_{r_p}^{\mathrm{dep}} \le Q_b,
        \qquad \forall p.
        \label{eq:M3b-feasibility}
    \end{equation}

We assume a saturating exponential recharge profile,
    \begin{equation}
        \phi(b,\,\Delta t)
        :=\; (Q_b - b)\!\left(1 - e^{-\alpha\,\Delta t / Q_b}\right),
        \label{eq:phi-exact}
    \end{equation}
where $\alpha > 0$ is calibrated so that a vehicle starting from empty reaches $80\%$ charge in a target fast-charge time $\Delta t^{*}$, i.e.\ $\phi(0,\Delta t^{*}) = 0.8\,Q_b$. The function $\phi$ is strictly increasing and concave in $\Delta t$ and $b + \phi \to Q_b$ as $\Delta t \to \infty$, capturing the diminishing returns of charging near capacity, qualitatively like the concave constant-current/constant-voltage curves approximated by {Montoya et al.\ \cite{Montoya2017}}. We adopt the exponential because its closed-form inverse makes exact feasibility checks inside local search inexpensive. A MILP treatment of \eqref{eq:phi-exact} would require a piecewise-linear approximation \cite{Montoya2017}; the exact validation of Section~\ref{sec:milp-validation} avoids it by running both solvers with the linear profile $\phi_{\mathrm{lin}}(b,\Delta t)=\min\{\Delta t/g,\,Q_b-b\}$, which charges at the constant rate $1/g$ up to $Q_b$.

The M3b objective adds to \eqref{eq:M2-obj} the travel to and from stations and a penalty on total charging time at rate $\lambda_{\mathrm{ch}}$. Charging also delays all downstream arrivals, so the recurrence \eqref{eq:arrival} becomes
\begin{equation}
\tau_{r_p} \;=\; \max\!\bigl(\tau_{r_{p-1}} + s_{r_{p-1}} + \Delta t_{r_{p-1}} + d_{r_{p-1},r_p},\; e_{r_p}\bigr), \quad p\ge 2 ,
\label{eq:arrival-M3b}
\end{equation}
with $s_f = e_f = 0$ at stations. $W(R)$ is evaluated from \eqref{eq:arrival-M3b} at customers only, so the recharge dwell enters time-window feasibility:
    \begin{equation}
        \min_{\mathcal{R},\,\Delta t} \quad
        \sum_{R \in \mathcal{R}}\biggl[
        c(R) + \gamma + \lambda_{\mathrm{TW}}\,W(R) + \lambda_{\mathrm{Z}}\,\Phi_{\mathrm{Z}}(R)
        + \lambda_{\mathrm{ch}}\!\!\sum_{p:\, r_p \in {\color{black}F}}\!\!\!\Delta t_{r_p}
        \biggr]
        \label{eq:M3b-obj}
    \end{equation}
subject to \eqref{eq:M1-part}--\eqref{eq:M1-fleet} and \eqref{eq:M3b-customer}--\eqref{eq:M3b-feasibility}, with $\phi$ given by \eqref{eq:phi-exact}. The solver of Section~\ref{sec:method} fixes the charging times by a greedy rule and therefore does not attain the minimization over $\Delta t$ (Section~\ref{sec:repair}).

Setting $\lambda_{\mathrm{ch}}=1$ would price charging time exactly like travel time in $c(R)$. We adopt $\lambda_{\mathrm{ch}}=0.5$ (Table~\ref{tab:exp-setup}), pricing charging at half the value of driving time because a recharge stop is unattended dwell. When time windows are slack ($W(R)=0$), only the ratio $\lambda_{\mathrm{ch}}/\alpha$ enters the objective (Remark~\ref{rem:ratio}), so this choice then amounts to a rescaling of $\alpha$; $\lambda_{\mathrm{ch}}=1$ is included in the sweep of Table~\ref{tab:sensitivity}. The ALMRRC experiments use \eqref{eq:phi-exact}; the exact validation and the Schneider benchmark use $\phi_{\mathrm{lin}}$ (Sections~\ref{sec:milp-validation} and~\ref{sec:schneider}).

% =====================================================================
\subsection{Computational complexity}
\label{sec:complexity}
% =====================================================================

M1 contains the traveling salesman problem as the special case $|K|=1$ with non-binding capacity and time windows, so its optimization version is $\mathcal{NP}$-hard. When the fleet bound binds, even deciding feasibility is $\mathcal{NP}$-complete, since partitioning $V_0$ into at most $|K|$ routes of load at most $Q$ is the bin-packing decision problem; with $|K| \ge n$, as in our experiments, singleton routes are always feasible provided $q_i \le Q$. M2 contains M1 as the special case $\lambda_{\mathrm{Z}} = 0$, and M3a and M3b contain M2 as the special case of a battery that never binds, so all variants are $\mathcal{NP}$-hard. The battery and station-insertion rules make each solution evaluation more expensive, which motivates the metaheuristic of Section~\ref{sec:method}.

% =====================================================================
\section{Solution method}
\label{sec:method}
% =====================================================================

All variants are solved by one hybrid memetic algorithm built on the giant-tour and Split architecture {of Prins \cite{Prins2004} and Vidal et al. \cite{Vidal2012HGS,Vidal2016Split,VidalHGS2022}}, differing only in the decoder's scoring and feasibility rules; it does not implement the population-diversity management of HGS (Section~\ref{sec:evolution}). Section~\ref{sec:evolution} describes the evolutionary loop, Section~\ref{sec:split} the Split decoder, Section~\ref{sec:repair} the station-insertion repair used by M3b, and Section~\ref{sec:summary} the variants compared in the experiments.

% =====================================================================
\subsection{Evolutionary loop and local search}
\label{sec:evolution}
% =====================================================================

Algorithm~\ref{alg:memetic} summarizes the method. Giant tours (Figure~\ref{fig:giant-tour}a) are evolved {following Prins \cite{Prins2004} and Vidal \cite{VidalHGS2022}}, with the order crossover (OX) of {Oliver et al.\ \cite{OliverSmithHolland1987}} and an elitist survivor rule that keeps distinct giant tours. A fraction $\theta$ of the offspring (Table~\ref{tab:exp-setup}) undergoes local search with intra-route \emph{2-opt}, inter-route \emph{relocate} and \emph{route elimination}. The 2-opt and relocate moves are scored on travel time alone: the zone penalty, the battery state and the charging decisions are not evaluated inside these two moves, but only when the improved route set is re-encoded as a giant tour and re-scored by Split, which accepts the move only if the full objective does not worsen. Route elimination empties the smallest routes by reinserting their customers elsewhere, and it is the operator that actively reduces fleet size, since an improving relocate rarely empties a route. It accepts an insertion only where capacity holds and no lateness is created. The model keeps soft windows, and the decoder prices lateness through $\lambda_{\mathrm{TW}}W(R)$ by default. The only exception is the Schneider benchmark, whose windows are hard: there Split also treats a late arrival as infeasible, so that solutions are comparable with the best-known ones (Section~\ref{sec:schneider}). Because our ALMRRC runs do not load the dataset's package time windows (Section~\ref{sec:exp-data}) and the validation instances are generated without windows, no reported run actually incurs a lateness penalty. Improved route sets are re-encoded as giant tours, re-scored by Split and kept only if the objective, including $\gamma$, does not worsen. The population is initialized with random permutations, discarding infeasible individuals (up to $20\,n_{\mathrm{pop}}$ attempts, where $n_{\mathrm{pop}}$ is the population size); parents are drawn by size-$3$ tournaments; each pair yields one offspring through order crossover followed by swap and or-opt mutation, so one offspring batch the size of the population is produced per generation; the survivors are the lowest-cost distinct giant tours of the combined parent--offspring pool, an elitist plus-selection rule whose only diversity control is that no giant tour appears twice, a weaker mechanism than the distance-based diversity management of HGS \cite{Vidal2012HGS}; and the loop stops at the generation cap $t_{\max}$ or after $\mathit{patience}$ consecutive generations without improvement.

 Because 2-opt and relocate are scored on travel time alone, local search pulls each route toward a travel-optimal, zone-incoherent order. Split keeps the giant-tour order and only chooses cut points, so its only way to lower $\Phi_{\mathrm{Z}}$ is to cut, and every cut at a zone boundary lowers it (Section~\ref{sec:M2}). Reordering toward coherence is left to crossover and mutation. At large $\lambda_{\mathrm{Z}}$ the cheapest improvement available to the decoder is an extra route, the likely reason why the solver splits at $\lambda_{\mathrm{Z}}=10^{3}$ although single-route solutions with a lower objective exist (Section~\ref{sec:exp-pareto}). Penalty-aware 2-opt and relocate, which evaluate the change in $\Phi_{\mathrm{Z}}$ of a move in $\mathcal{O}(n_R)$ with the hash-set sweep of Section~\ref{sec:split}, would remove this bias.

\begin{algorithm}[t]
\caption{Hybrid memetic algorithm (common to all variants).}
\label{alg:memetic}
\begin{algorithmic}[1]
\Require instance $\mathcal{I}$, variant switches (Table~\ref{tab:variants}), population size $n_{\mathrm{pop}}$, generation cap $t_{\max}$, local-search fraction $\theta$
\State build an initial population $\mathcal{P}$ of $n_{\mathrm{pop}}$ giant tours and decode each with Split
\For{$t = 1,\dots,t_{\max}$}
  \ForAll{offspring of generation $t$}
    \State select parents $\pi_1, \pi_2$ $\in \mathcal{P}$
    \State $\pi \gets \mathrm{Mutate}(\mathrm{OX}(\pi_1, \pi_2))$; \ $\mathcal{R} \gets \mathrm{Split}(\pi)$ \Comment{OX: order crossover; Section~\ref{sec:split}}
    \If{the offspring is selected for local search (probability $\theta$)}
      \State $\mathcal{R}' \gets$ local search on $\mathcal{R}$ (2-opt, relocate, route elimination)
      \State $\pi'$ $\gets$ giant tour of $\mathcal{R}'$; \ $\mathcal{R}'' \gets \mathrm{Split}(\pi')$
      \If{$C(\mathcal{R}'') \le C(\mathcal{R})$} \Comment{$C$: objective of the variant} \State $\pi \gets \pi'$; \ $\mathcal{R} \gets \mathcal{R}''$ \EndIf
    \EndIf
    \State add $\pi$ to $\mathcal{P}$
  \EndFor
  \State reduce $\mathcal{P}$ to $n_{\mathrm{pop}}$ members by keeping the lowest-cost distinct giant tours
\EndFor
\State \Return the best decoded solution found
\end{algorithmic}
\end{algorithm}

% =====================================================================
\subsection{Split decoding}
\label{sec:split}
% =====================================================================

\begin{figure}[h!]
\centering
\includegraphics[width=0.86\textwidth]{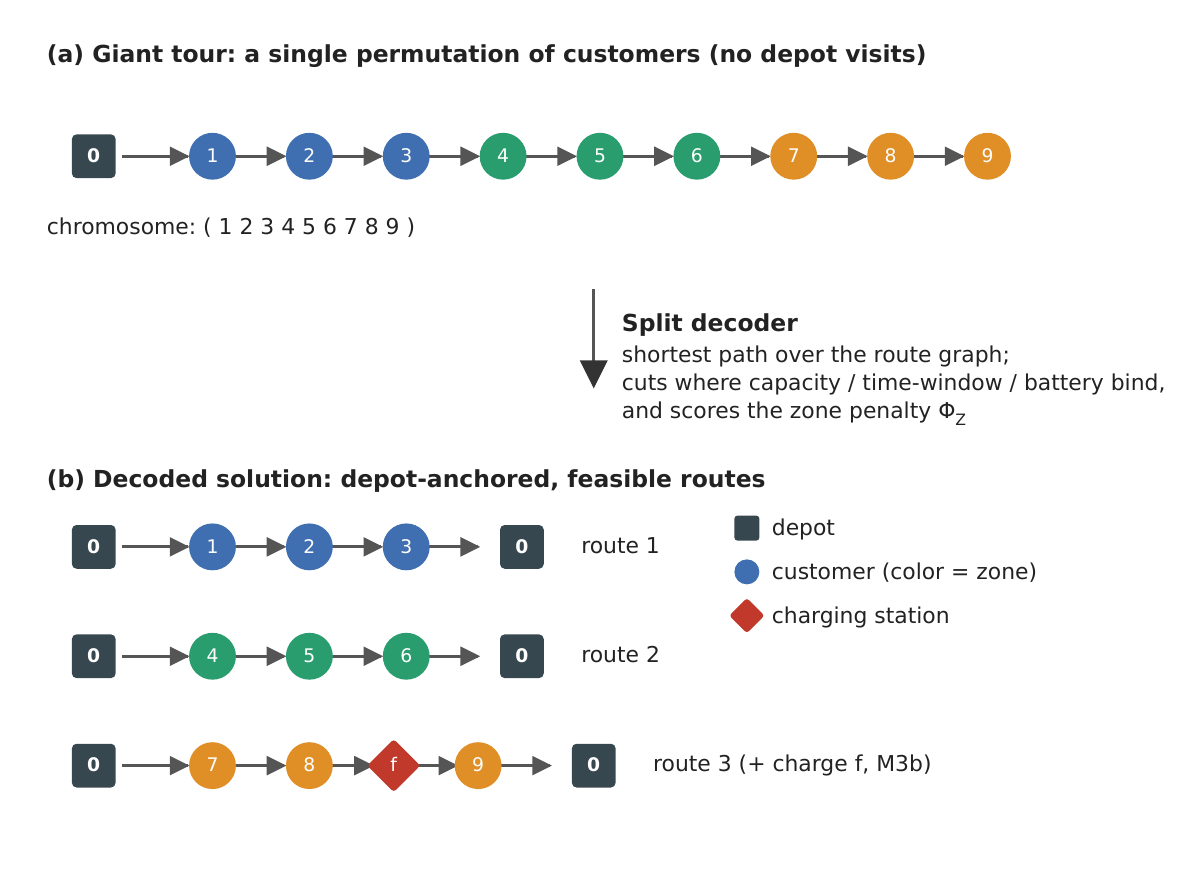}
\caption{Giant-tour encoding and Split decoding. {The recharge in (b) illustrates the model, which allows a recharge anywhere on a route; the repair of Section~\ref{sec:repair} places it before the first customer.}}
\label{fig:giant-tour}
\end{figure}

The \emph{Split} decoder (Figure~\ref{fig:giant-tour}b) cuts each permutation into depot-anchored routes via a shortest path over an auxiliary graph of candidate routes{, which does not bound the number of routes; every experiment sets the fleet bound $|K|$ to the number of customers, so it never binds}. Its $\mathcal{O}(n)$ implementation for the capacitated VRP relies on monotonicity assumptions on arc costs \cite{Vidal2016Split} that we do not establish for time windows, battery state and the prefix-dependent $\Phi_{\mathrm{Z}}$. Our decoder examines at most $n(n+1)/2$ candidate routes, and a cumulative-demand bound truncates a candidate once capacity is exceeded. For M1--M3a, candidates are extended incrementally from prefix quantities (cumulative distance, time, load and energy carried as the end index grows), $\mathcal{O}(1)$ per extension and $\mathcal{O}(n^2)$ overall. For M3b this is not possible, because condition~(ii) of Section~\ref{sec:repair} depends on the energy needed to finish the whole candidate, so extending a candidate can move its recharge to an earlier arc. Each M3b candidate is therefore re-evaluated from its first stop, in one pass over its stops plus a scan of the $|F|$ stations at an energy-infeasible arc, giving $\mathcal{O}(n^3)$ evaluations of stops and at most $\mathcal{O}(n^2|F|)$ station checks in the worst case. Inside Split, the variants differ as follows:
\begin{itemize}[leftmargin=2.2em,itemsep=2pt]
  \item M1: the cuts enforce vehicle capacity and the route cost includes the time-window violation $\lambda_{\mathrm{TW}}W(R)$;
  \item M2: the same pass scores $\Phi_{\mathrm{Z}}$ \eqref{eq:zone-penalty} in $\mathcal{O}(n_R)$ time via a single hash-set sweep;
  \item M3a: a candidate route is rejected whenever the depletion check \eqref{eq:M3a-feasibility} fails;
  \item M3b: an energy-infeasible route is repaired by the station-insertion rule of Section~\ref{sec:repair}.
\end{itemize}
Because zone and battery state are carried as prefix quantities and the repair runs only on energy-infeasible arcs, thousands of evaluations per generation remain affordable even on the largest ALMRRC routes, where the formulation of Section~\ref{sec:formulation} is intractable.

% =====================================================================
\subsection{Station-insertion repair}
\label{sec:repair}
% =====================================================================

The route is decoded sequentially, checking \eqref{eq:M3b-feasibility} arc by arc. A charging stop is inserted on the arc $(r_{p-1}, r_p)$ toward the next customer if either
\begin{enumerate}[label=(\roman*),leftmargin=2.2em,itemsep=2pt]
  \item the departure charge is insufficient, $b^{\mathrm{dep}}_{r_{p-1}} < h\,d_{r_{p-1},r_p}$; or
  \item arriving at $r_p$ would leave less charge than the rest of the route requires,
        $b^{\mathrm{dep}}_{r_{p-1}} - h\,d_{r_{p-1},r_p} < E^{\mathrm{rem}}_{r_p}$, where $E^{\mathrm{rem}}_{r_p}=h\sum_{q=p}^{n_R} d_{r_q,r_{q+1}}$ is the energy needed to travel from $r_p$ through the remaining customers of the candidate route and back to the depot ($r_{n_R+1}=0$).
\end{enumerate}
Condition~(ii) looks ahead over the whole remaining route and subsumes~(i). Stations may be revisited (A6), so the repair scans the $|F|$ physical stations; the copies $F'$ are needed only in the MILP. The repair imposes no per-station visit cap.

When an insertion is required on the arc $(r_{p-1}, r_p)$, the set of \emph{reachable} stations is
\begin{equation}
    F_{\mathrm{feas}}
    =
    \Bigl\{
    f \in F
    \;\Big|\;
    h\,d_{r_{p-1},f} \le b^{\mathrm{dep}}_{r_{p-1}}
    \ \text{and}\
    \Delta t_f \ \text{in \eqref{eq:M3b-mincharge} is finite}
    \Bigr\},
    \label{eq:M3b-feasset}
\end{equation}
the stations the vehicle can reach with non-negative charge and at which one charge can cover the rest of the route. The selected station minimizes the local detour cost, the extra travel through $f$ plus a penalty on charging time:
\begin{equation}
    f^{\star}
    \;=\;
    \argmin_{f \in F_{\mathrm{feas}}}
    \bigl[\,
    d_{r_{p-1},f}
    + d_{f,r_p}
    - d_{r_{p-1},r_p}
    + \lambda_{\mathrm{ch}}\,\Delta t_f
    \,\bigr].
    \label{eq:M3b-insert}
\end{equation}
If $F_{\mathrm{feas}}=\emptyset$, the repair fails on this arc, and Split discards this candidate route and keeps only cut points that yield shorter candidates. The charge is sized to a \emph{remaining-route} requirement: the vehicle recharges just enough to reach $r_p$ and complete the rest of the route back to the depot. 

With arrival charge $b_f^{\mathrm{arr}} = b^{\mathrm{dep}}_{r_{p-1}} - h\,d_{r_{p-1},f}$ at $f$, the energy required after charging is
\begin{equation}
    E_f
    \;=\;
    h\,d_{f,r_p}
    \;+\;
    E^{\mathrm{rem}}_{r_p},
    \label{eq:M3b-energyreq}
\end{equation}
and the minimum charging time is
\begin{equation}
    \Delta t_f
    \;=\;
    \min\bigl\{\Delta t \ge 0 \;\big|\;
    b_f^{\mathrm{arr}}
    + \phi\!\left(b_f^{\mathrm{arr}},\Delta t\right)
    \ge
    E_f
    \bigr\}.
    \label{eq:M3b-mincharge}
\end{equation}
Inverting \eqref{eq:phi-exact} gives the closed form
\begin{equation}
    {\color{black}\Delta t_f
    \;=\;
    \begin{cases}
    0, & E_f \le b_f^{\mathrm{arr}},\\[2pt]
    -\dfrac{Q_b}{\alpha}\ln\!\Bigl(1-\dfrac{E_f - b_f^{\mathrm{arr}}}{Q_b-b_f^{\mathrm{arr}}}\Bigr), & b_f^{\mathrm{arr}} < E_f < Q_b,\\[6pt]
    \infty, & E_f \ge Q_b,
    \end{cases}}
    \label{eq:M3b-invert}
\end{equation}
so a vehicle that already holds the required energy, including one arriving with a full battery, needs no charge, and a requirement of $Q_b$ or more cannot be met; in the last case $f$ is excluded from $F_{\mathrm{feas}}$. The vehicle then departs $f$ with charge $b_f^{\mathrm{arr}} + \phi(b_f^{\mathrm{arr}},\Delta t_f)$, travels to $r_p$, and the scan resumes.

By construction, the rule needs at most one recharge per route: after an insertion the vehicle carries exactly the energy that the rest of the route requires, so in exact arithmetic no later arc violates~(i) or~(ii). Because a route starts with a full battery, condition~(ii) holds on the depot arc $(0,r_1)$ exactly when the energy of the whole route exceeds $Q_b$. Every recharge is therefore inserted between the depot and the first customer, and the route is accepted only if the energy from the station through all its customers back to the depot, $E_f$, fits within one charge; the recharge replaces the energy spent reaching the station. The repair therefore implements a pre-service charging policy: a special case of the E-VRPTW variant with at most one partial recharge per route studied by Desaulniers et al.\ \cite{Desaulniers2016Exact}, with the recharge fixed before the first customer. If the remaining requirement at that arc cannot be supplied by one charge ($E_f\ge Q_b$ at every reachable station for the exponential profile, $E_f>Q_b$ for the linear one), the repair cannot serve this sequence of customers as one route; Split then discards it as a candidate and serves the same customers with shorter routes, each of which may receive its own recharge. Every route that Split returns is battery-feasible. In floating-point arithmetic the vehicle can leave the station a fraction of an energy unit below $E_f$, so condition~(ii) fires again later on the route and inserts a further stop that recharges only the energy of its own detour. These duplicate stops explain every insertion count above one per route reported in Section~\ref{sec:experiments} ($1.40$ insertions on one route in Table~\ref{tab:pareto}, about $1.2$ per route in Figure~\ref{fig:battery}(b) and five to seven on five routes in Table~\ref{tab:sensitivity}); in the tiers they account for $6$ of the $118$ Tier-2 insertions and $27$ of the $282$ Tier-3 insertions, and they make the affected M3b costs slightly higher than the rule requires. 

{To check that the reported results do not depend on these stops, we replayed every stored M3b solution of the tiers, the battery calibration, the zone-coherence sweep, the sensitivity sweeps and the Schneider benchmark ($1{,}405$ runs) with a corrected decoder, without rerunning the genetic search. The corrected decoder tolerates a state-of-charge shortfall of $10^{-9}Q_b$ in its comparisons and admits a recharge only before the first customer; it re-evaluates the stored routes and re-splits the stored final giant tour, and keeps the cheaper of the two. The route count changes in $2$ of the $1{,}405$ runs (Tier~2: $3.05$ to $3.04$ routes on average; Tier~3: $2.36$ to $2.355$), mean costs change by less than $0.11\%$ in every analysis, and the same $76$ Schneider instances remain feasible. Every corrected solution passes an independent replay of its state of charge, including the return to the depot, and has at most one recharge per route, before the first customer. Without the duplicates, the mean insertions per solution are $0.90$ in Tier~2, $0.57$ (M3b) and $0.72$ (M3b-nz) in Tier~3, $1.00$ at $\lambda_{\mathrm{Z}}=1$ in Table~\ref{tab:pareto} and $5.0$ at every value in Table~\ref{tab:sensitivity}, with one per route at $Q_b=2000$ in Figure~\ref{fig:battery}(b). The tables and figures below report the original runs.} Every analysis in Section~\ref{sec:experiments}, including the exact validation and the Schneider benchmark, uses this rule except the five-route sweep (Section~\ref{sec:exp-pareto}).

The solver therefore does not optimize over $\Delta t$ in \eqref{eq:M3b-obj}: each recharge is set to the amount needed to complete the route and never revised. Reported M3b values are upper bounds on \eqref{eq:M3b-obj}, and part of any cost difference against M2 or M3a reflects this restricted charging policy as well as the cost of charging. Every route that this policy accepts remains feasible under a policy that also allows later or repeated recharges, so for a given giant tour such a policy could only lower the decoded cost; the fleet savings of M3b reported below are measured under the restricted policy.

% =====================================================================
\subsection{Model variants}
\label{sec:summary}
% =====================================================================

The computational study evaluates seven configurations of the solver, obtained by toggling four switches (Table~\ref{tab:variants}): \cmark/\xmark\ marks whether a component is active, and the objective column gives the function minimized (without $\Phi_{\mathrm{Z}}$ when ``Zone'' is \xmark). ``Depletion-only'' (the hard constraint \eqref{eq:M3a-feasibility}) and ``Recharge'' (station insertion, Section~\ref{sec:repair}) both enforce battery feasibility, by rejection and by repair respectively, and never co-occur; since local search is disabled only in M0, the variants form a nested design. The four components are:

\begin{itemize}[leftmargin=2.2em,itemsep=2pt]
  \item \textbf{LS:} memetic local search, applied to a fraction of the offspring each generation and disabled only in the pure genetic-algorithm (GA) baseline \textbf{M0}.
  \item \textbf{Zone:} the penalty $\lambda_{\mathrm{Z}}\,
        \Phi_{\mathrm{Z}}(R)$ of \eqref{eq:zone-penalty} in objective \eqref{eq:M2-obj}; active in M2, M3a and M3b.
  \item \textbf{Depletion-only:} the hard constraint \eqref{eq:M3a-feasibility}, which rejects any energy-infeasible route and permits no recharging; active in M3a and M3a-nz.
  \item \textbf{Recharge:} charging-station insertion with nonlinear partial recharge (Section~\ref{sec:repair}, objective \eqref{eq:M3b-obj}), which repairs an energy-infeasible leg; active in M3b and M3b-nz.
\end{itemize}

M0 is not a separate model: it minimizes \eqref{eq:M1-obj}, like M1, but without local search, so comparing M0 with M1 isolates the contribution of local search. M1 is the CVRPTW baseline \eqref{eq:M1-obj}, and the zone model M2 adds the zone penalty \eqref{eq:M2-obj}. The electric tier imposes energy feasibility on the zone model in two alternative ways: M3a as a hard depletion budget, and M3b, the full model proposed in this paper, through station insertion with partial recharge \eqref{eq:M3b-obj}. The \emph{no-zone} variants M3a-nz and M3b-nz switch the penalty off ($\lambda_{\mathrm{Z}}=0$), so comparing each with its zone-on counterpart isolates the effect of the penalty under a fixed energy mechanism.

\begin{table}[h]
\centering
\caption{The seven ablation variants and the four switches that define them.}
\label{tab:variants}
\begin{tabular}{l cccc l l}
\toprule
Variant & LS & Zone & Depletion-only & Recharge & Objective & Role \\
\midrule
\textbf{M0}     & \xmark & \xmark & \xmark & \xmark & \eqref{eq:M1-obj} & Pure-GA baseline \\
\textbf{M1}     & \cmark & \xmark & \xmark & \xmark & \eqref{eq:M1-obj} & CVRPTW baseline (GA+LS) \\
\textbf{M2}     & \cmark & \cmark & \xmark & \xmark & \eqref{eq:M2-obj} & Zone model \\
\midrule
\textbf{M3a}    & \cmark & \cmark & \cmark & \xmark & \eqref{eq:M2-obj} & Zone model + battery depletion \\
\textbf{M3a-nz} & \cmark & \xmark & \cmark & \xmark & \eqref{eq:M1-obj} & Battery depletion, zone ablated \\
\textbf{M3b}    & \cmark & \cmark & \xmark & \cmark & \eqref{eq:M3b-obj} & Full model (proposed) \\
\textbf{M3b-nz} & \cmark & \xmark & \xmark & \cmark & \eqref{eq:M3b-obj} & Full model, zone ablated \\
\bottomrule
\end{tabular}
\end{table}

% =====================================================================
\section{Computational study}
\label{sec:experiments}
% =====================================================================

Sections~\ref{sec:exp-setup} and~\ref{sec:exp-data} describe the design and data. Sections~\ref{sec:milp-validation} and~\ref{sec:schneider} validate the solver against exact optima and the Schneider E-VRPTW benchmark. Sections~\ref{sec:exp-battery}--\ref{sec:exp-pareto} set the model parameters: they calibrate the battery, define the coherence metrics and sweep the zone weight on the calibration route and five others. Sections~\ref{sec:exp-ablation}, \ref{sec:multi-route-tests} and~\ref{sec:exp-top5} report Tiers~1--3 at the chosen weight; and Sections~\ref{sec:driver-comparison}--\ref{sec:exp-convergence} cover the driver comparison, sensitivity, convergence and runtime. Because the variants minimize different objectives (\eqref{eq:M1-obj} for M0, M1 and M3a-nz; \eqref{eq:M2-obj} for M2 and M3a; \eqref{eq:M3b-obj} for M3b and M3b-nz, with $\lambda_{\mathrm{Z}}=0$ in the latter), raw objective values are not comparable across them; we read results primarily through route counts, station insertions and feasibility, and use cost only as a within-objective indicator.

% =====================================================================
\subsection{Experimental design and setup}
\label{sec:exp-setup}
% =====================================================================

The solver is implemented in Python and run on ALMRRC routes \cite{Merchan2022} on a Linux machine with an Intel Core Ultra~7~155H processor (up to $4.80$~GHz, $16$ cores, $22$ threads) and $32$~GB of RAM. Each solve is single-threaded, and independent (configuration, seed) tasks were distributed across worker processes, so the reported runtimes correspond to one core per solve. Unless Table~\ref{tab:provenance} states otherwise, each configuration runs five independent seeds per instance, and we report means and standard deviations over seeds.

Two defaults in Table~\ref{tab:exp-setup} deserve comment. The battery capacity $Q_b = 4000$ is calibrated in Section~\ref{sec:exp-battery}. The zone weight $\lambda_{\mathrm{Z}} = 10^{3}$ is set by the sweep of Section~\ref{sec:exp-pareto}, which, like the battery calibration, precedes the tiers: it is the smallest grid weight at which the route count changes.
% , and on the calibration route the penalty reorders without splitting up to $10^{2}$; the data give no upper bound on the operational weight.

\begin{table}[h!]
\centering
\caption{Default experimental parameters. The per-route cost $\gamma$ and the battery capacity $Q_b$ take other values in some analyses; Table~\ref{tab:provenance} records them.}
\label{tab:exp-setup}
\begin{tabular}{lll}
\toprule
Group & Parameter & Value \\
\midrule
Algorithm & Seeds per configuration; generations; population; patience & $5$; $150$; $25$; $30$ \\
          & Local-search fraction $\theta$ & $0.15$ \\
Penalties & Zone $\lambda_{\mathrm{Z}}$; time-window $\lambda_{\mathrm{TW}}$; charging $\lambda_{\mathrm{ch}}$;  $\gamma$& $1000$; $10$; $0.5$; $100$ \\
Energy    & $Q_b$; $h$; recharge rate $\alpha$; stations $|F|$; copies $\nu$ (MILP only) & $4000$; $0.5$; $2.5$; $10$; $3$ \\
\bottomrule
\end{tabular}
\end{table}

The study has three tiers:
\begin{itemize}[leftmargin=2.2em,itemsep=2pt]
  \item \textbf{Tier~1 (depth):} all seven variants on the calibration route (below), toggling one switch at a time.
  \item \textbf{Tier~2 (breadth):} $\{$M1, M2, M3a, M3b$\}$ on $25$ routes ($90$--$160$ stops) stratified across five ALMRRC delivery stations.
  \item \textbf{Tier~3 (interaction):} M1, M3b-nz and M3b on $40$ routes in the same size band, $36$ of which are not in Tier~2.
\end{itemize}

\paragraph{The calibration route.}
Single-effect analyses use one instance, avoiding route-to-route confounding: ALMRRC route \texttt{RouteID\_00143bdd-0a6b-49ec-bb35-36593d303e77} (the \emph{calibration route}), with $118$ stops over $30$ zones. It is smaller than the dataset median ($150$ stops) but unusually dispersed ($30$ zones against a median of $20$, i.e.\ $3.9$ stops per zone against a mean of $7.6$; Table~\ref{tab:dataset}), so it is demanding for the zone penalty and yields low absolute concentrations. The battery calibration, single-route sweep, Tier~1, sensitivity study and convergence traces all use it; it belongs to none of the multi-route samples.

Budgets and objectives differ across analyses (Table~\ref{tab:provenance}). The per-route cost $\gamma$ is $100$ in the tiers, the single-route sweep and the battery calibration and takes other values elsewhere (Table~\ref{tab:provenance}), so costs are compared only within an analysis. All ALMRRC analyses use $150$ generations except the five-route sweep, which retains an earlier budget of $120$ and an earlier version of the charging repair (Section~\ref{sec:exp-pareto}). The solver is deterministic given a seed and a parameter set, so every table is reproducible run for run.

\begin{table}[h!]
\centering
\caption{Provenance of each analysis: seeds, generation budget and whether the
per-route cost $\gamma$ enters the objective. All analyses use a population of $25$ and local-search fraction $\theta=0.15$ except the Schneider benchmark, which uses $30$ and $\theta=0.2$, sets $\lambda_{\mathrm{ch}}=0$ and $\lambda_{\mathrm{Z}}=0$ and enforces hard time windows (Section~\ref{sec:schneider}), the five-route sweep, which uses $30$, $\theta=0.2$ and an earlier version of the charging repair, the battery calibration and convergence traces, which use $\theta=0.2$ without early stopping, and the exact validation, which uses $20$, keeps the best of its five seeds, runs the linear recharge profile and limits each MILP to $600$~s (Section~\ref{sec:milp-validation}).}
\label{tab:provenance}
\small
\begin{tabular}{llrrc}
\toprule
Analysis & Instances & Seeds & Generations & $\gamma$ \\
\midrule
Tier~1 ablation            & calibration route & $5$ & $150$ & $100$ \\
Tier~2 panel               & $25$ routes       & $5$ & $150$ & $100$ \\
Tier~3 panel               & $40$ routes       & $5$ & $150$ & $100$ \\
Battery calibration        & calibration route & $5$ & $150$ & $100$ \\
M3b sensitivity sweeps     & calibration route & $5$ & $150$ & $5000$ \\
Convergence traces         & calibration route & $3$ & $150$ & $0$ \\
Zone coherence sweep (M2, M3b) & calibration route & $5$ & $150$ & $100$ \\
Zone coherence sweep (five routes) & $5$ routes & $8$ & $120$ & $0$ \\
Exact validation           & $12$ synthetic    & $5$ & $120$ & $5000$ \\
Schneider benchmark        & $92$ instances    & $10$ & $300$ & $100$ \\
\bottomrule
\end{tabular}
\end{table}

% =====================================================================
\subsection{Dataset characterization}
\label{sec:exp-data}
% =====================================================================

Table~\ref{tab:dataset} profiles a sample of $300$ ALMRRC routes. A typical route has about $148$ stops over $20$ zones, about $7.6$ stops per zone: dense local clusters of the kind that $\Phi_{\mathrm{Z}}$ rewards clearing one at a time. Route size ranges from $57$ to $221$ stops, so $Q_b$ is calibrated on the instances themselves (Section~\ref{sec:exp-battery}).

Capacity does not bind, the load factor (route demand divided by $Q$) averages $0.76$ and exceeds one only at the extreme tail, and M1 returns a single route on all $125$ Tier-2 and $200$ Tier-3 runs. Time windows are inactive: our ALMRRC loader does not load the package time windows (about $8\%$ of packages carry one; Section~\ref{sec:lit-lastmile}), so $W(R)=0$ on every Tier-1, Tier-2, Tier-3, sweep and driver run. Time windows are exercised only on the Schneider instances (Section~\ref{sec:schneider}). We leave the ALMRRC windows out so that these experiments isolate the interaction between the zone penalty and the battery; with about $19$ windowed packages per route, they would affect at most that many of a typical route's $148$ stops. The fleet bound $|K|$ equals the number of stops and is non-restrictive by construction, so it never prevents splitting; the many routes returned at $\lambda_{\mathrm{Z}}=10^{4}$ are discussed in Remark~\ref{rem:phi-scale}. On ALMRRC, therefore, only the zone penalty and the battery bind.

\begin{table}[h!]
\centering
\caption{ALMRRC route characteristics over $300$ routes (times in seconds).}
\label{tab:dataset}
\begin{tabular}{lrrrrr}
\toprule
Feature & Mean & Std & Min & Median & Max \\
\midrule
Stops per route        & 147.91 & 30.91 &  57.00 &  150.00 &  221.00 \\
Zones per route        &  20.40 &  4.97 &   8.00 &   20.00 &   37.00 \\
Stops per zone         &   7.63 &  2.32 &   2.52 &    7.41 &   17.78 \\
Load factor            &   0.76 &  0.14 &   0.44 &    0.77 &    1.01 \\
Mean travel time (s)   & 362.91 & 103.70 & 189.24 & 345.50 &  935.30 \\
Max travel time (s)    & 2137.13 & 618.24 & 951.50 & 2144.60 & 4083.20 \\
\bottomrule
\end{tabular}
\end{table}

\subsubsection{Synthetic charging infrastructure}
\label{sec:stations}

ALMRRC contains no charging infrastructure, so stations are synthetic: for each route, $|F|=10$ stations are placed in ten randomly chosen zones, one per zone (one in every zone on routes with fewer than ten zones), each co-located with the customer nearest its zone's geographic centroid (the zones are drawn using the run's \texttt{station\_seed}). The layout is route-specific, consistent with a depot-district charging deployment, and identical across configurations, so within-instance comparisons are exact. It varies across seeds, so seed-level standard deviations combine search variance with layout variance. The repair scans the ten physical stations directly (Section~\ref{sec:repair}); the setting $\nu=3$ in Table~\ref{tab:exp-setup} applies only to the station copies of the MILP (Section~\ref{sec:milp-validation}).
% Because each station shares a customer's location, it inherits that customer's row and column of the ALMRRC travel-time matrix; station travel therefore uses the real customer travel metric rather than coordinate-derived distances, which would lie on a different scale and make stations near-free to reach.

The energy parameters are also synthetic: $Q_b=4000$ energy units, $h=0.5$ units per unit travel time and $\alpha=2.5$, so that $\alpha\,\Delta t^{*} = -Q_b\ln(0.2)$ gives $\Delta t^{*} = 2{,}575$ time units from empty to $80\%$ (Section~\ref{sec:M3b}). A full battery covers $8{,}000$ units of travel time, about $0.95$ times the mean single-tour distance found on the calibration route at $\lambda_{\mathrm{Z}}=0$ ($8{,}386$), which is thus slightly energy-deficient at the operating point. Where charging occurs is a property of this construction.

% =====================================================================
\subsection{Exact validation on small instances}
\label{sec:milp-validation}
% =====================================================================

\begin{figure}[h!]
\centering
\includegraphics[width=\textwidth]{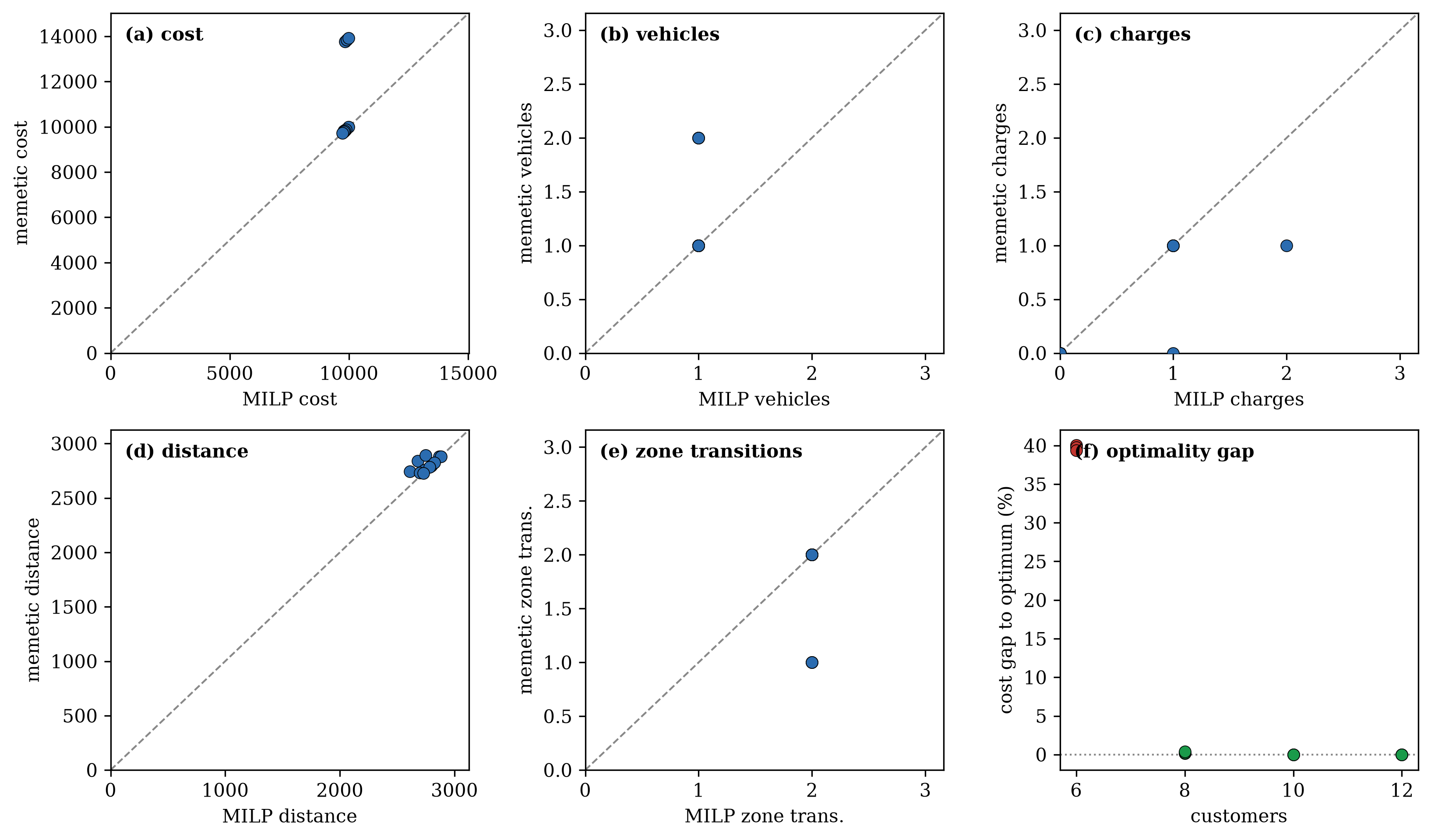}
\caption{Memetic versus MILP solutions on the twelve instances: (a) cost, (b) vehicles, (c) charges, (d) travel distance and (e) zone transitions, against the dashed diagonal; (f) cost gap by instance size (green below $0.5\%$, orange $0.5$--$5\%$, red above $5\%$). Coincident markers overlap; every off-diagonal point in (b), (c) and (e) is a $6$-customer instance.}
\label{fig:milp}
\end{figure}

\begin{figure*}[t]
\centering
\includegraphics[width=0.49\textwidth]{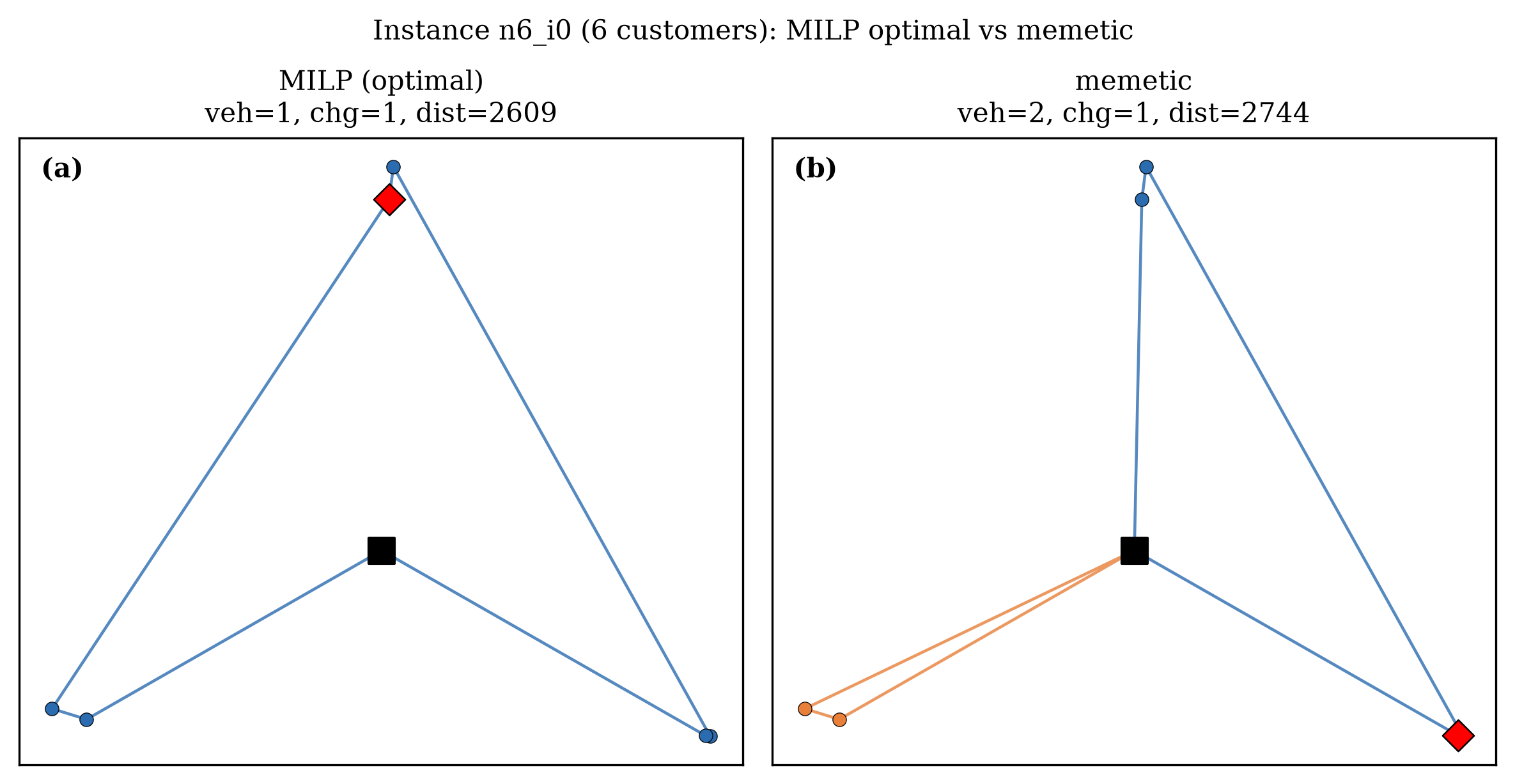}\hfill
\includegraphics[width=0.49\textwidth]{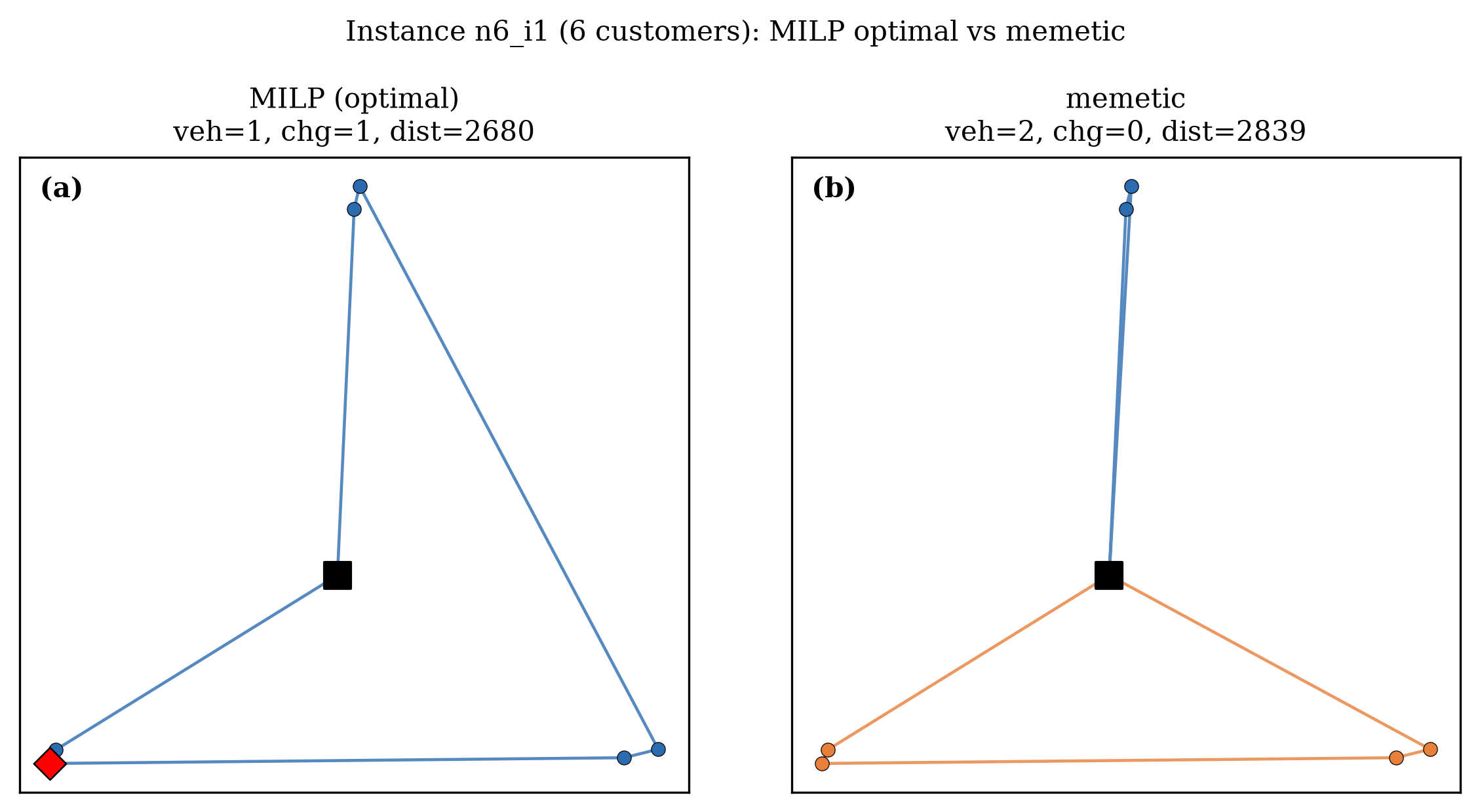}\\[4pt]
\includegraphics[width=0.49\textwidth]{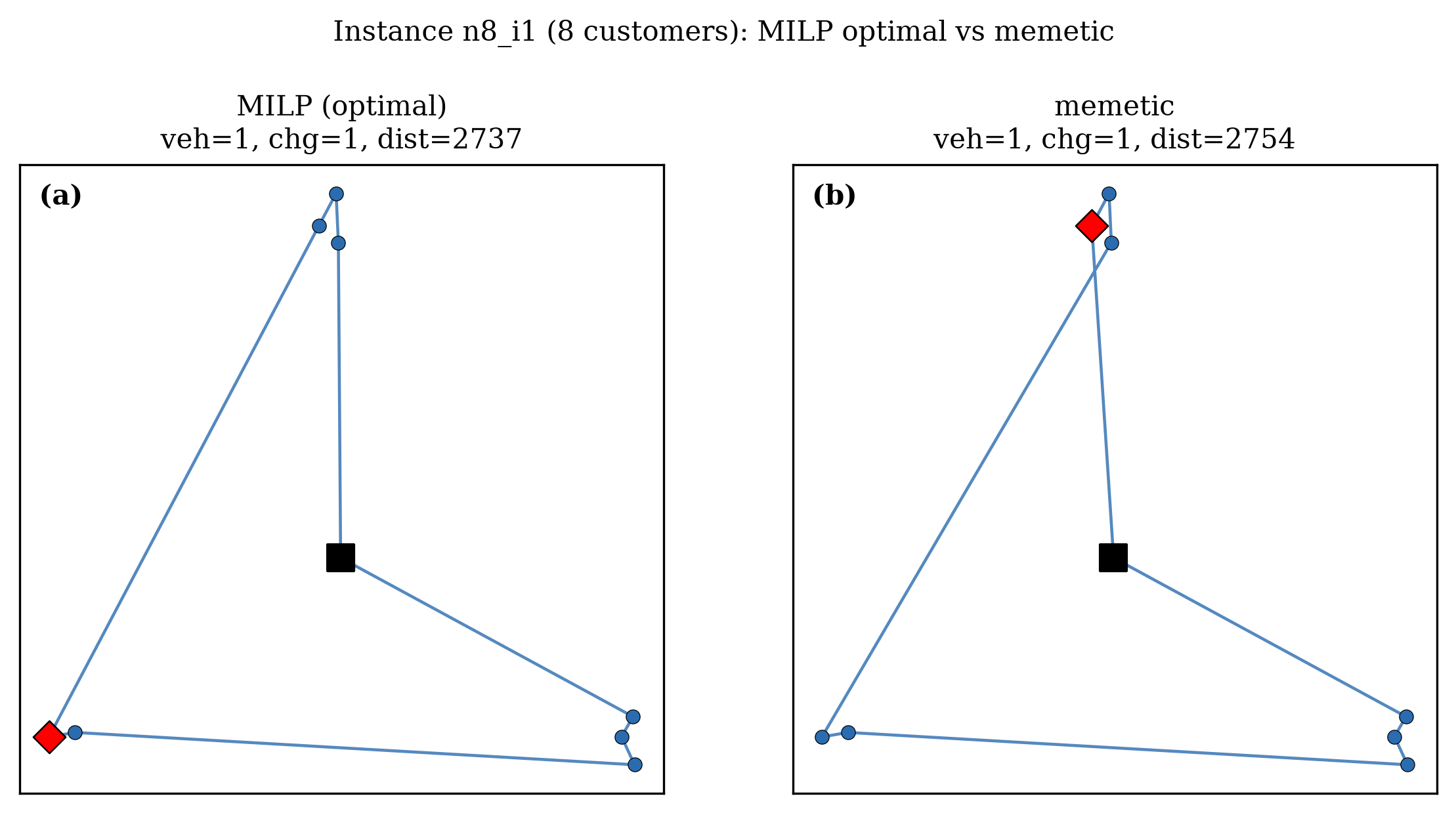}\hfill
\includegraphics[width=0.49\textwidth]{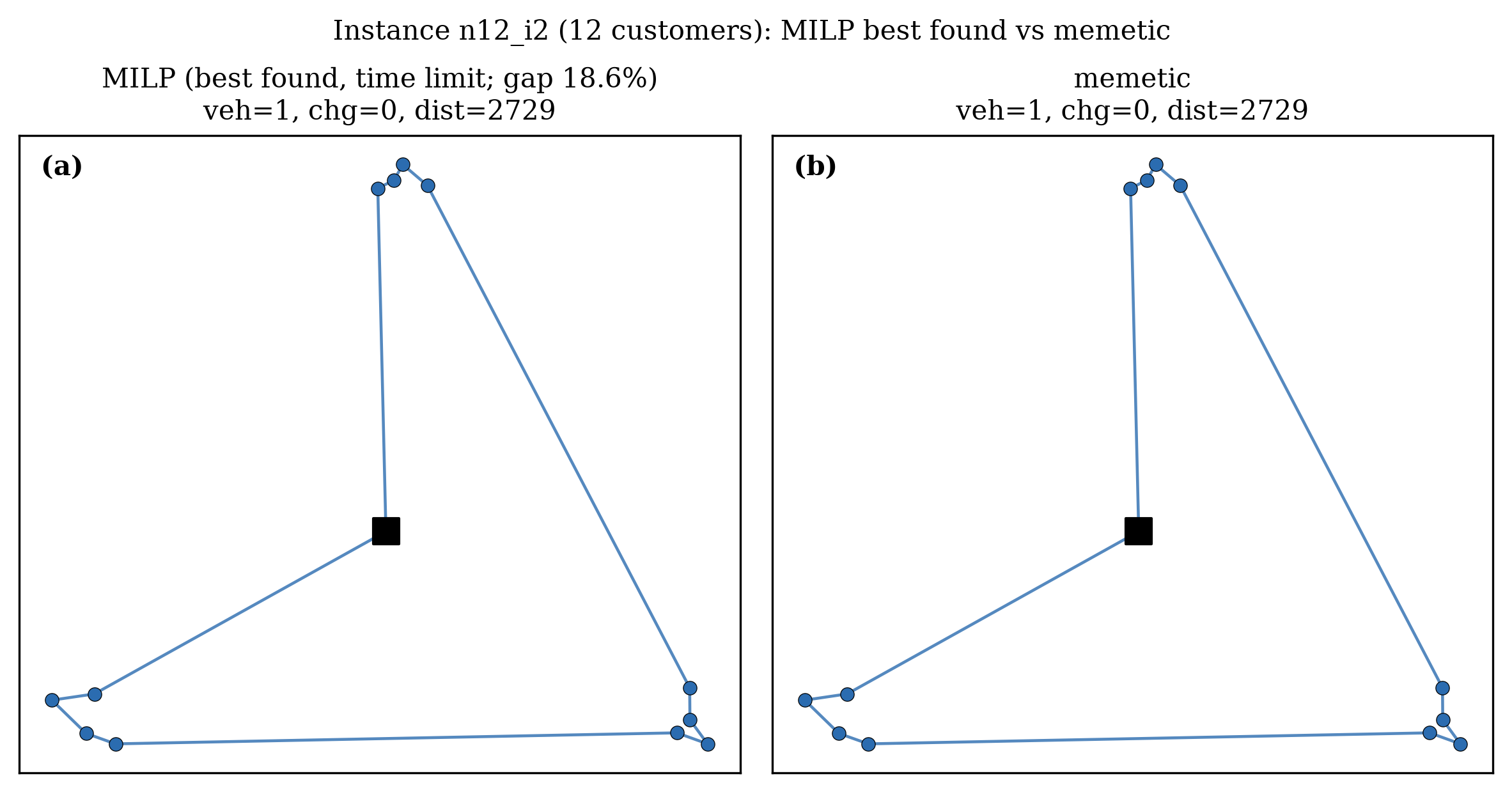}
\caption{MILP (left of each pair) versus memetic (right) routes on \texttt{n6\_i0} and \texttt{n6\_i1} (top) and on \texttt{n8\_i1} and \texttt{n12\_i2} (bottom). Colors distinguish routes, the square is the depot and red diamonds mark charging stops. At $6$ customers the memetic algorithm opens a second vehicle where the optimum recharges one; at $8$ it recharges once on a locally reordered tour; at $12$ it returns the MILP incumbent.}
\label{fig:milp-routes}
\end{figure*}

The ALMRRC instances are too large for exact solution, so they cannot show how far the decoder is from an optimum. We therefore compare it with a two-index (vehicle-flow) MILP that extends M2 to M3b (Appendix~\ref{app:milp}), on twelve synthetic instances with $6$ to $12$ customers (Table~\ref{tab:milp}, Figures~\ref{fig:milp} and~\ref{fig:milp-routes}). Both solvers minimize the same objective with the linear profile $\phi_{\mathrm{lin}}$, since \eqref{eq:phi-exact} is not MILP-representable without approximation. Each instance has three interleaved zones, $|F|=2$ stations at customer locations (three copies each) and $Q_b$ equal to $0.35$ times the energy of a single round trip (one tour that visits all customers in their generated order and returns to the depot); charging is required in the optima of the $6$- and $8$-customer instances but not of the $10$- and $12$-customer ones.~This is a consequence of how $Q_b$ is set. The generated order is interleaved across the three zones, so its round trip crosses a zone boundary at almost every step and its length grows with the number of customers, whereas the zone-coherent optimum visits each zone as a block and crosses between zones only twice regardless of instance size. The optimal route's energy is therefore nearly constant in the number of customers, while $Q_b=0.35\times(\text{generated-order energy})$ grows with it; the two cross between $8$ and $10$ customers, so the larger optima fit within a single charge and need no recharging. The weights are $\gamma=5000$, $\lambda_{\mathrm{Z}}=10^{3}$, $\lambda_{\mathrm{ch}}=0.5$ and $\lambda_{\mathrm{TW}}=10$, and the memetic result is the best of five seeds.

The MILP prices zone transitions only. Since $\Phi_{\mathrm{Z}}$ is at least the number of transitions for every solution, with equality when there is no re-entry (Proposition~\ref{prop:phi-identity}), and no MILP solution contains a re-entry, every proven MILP optimum is also optimal for the objective with $\Phi_{\mathrm{Z}}$ (Appendix~\ref{app:milp}). Every MILP route is battery-feasible up to solver tolerance (violations of at most $0.012$ energy units). The MILP proves optimality on the $6$-, $8$- and $10$-customer instances, for the restricted reference of Appendix~\ref{app:milp}: at most three visits per station, no consecutive station visits, and costs within $0.06$ of the unperturbed optimum because of the tie-break; at $12$ customers it stops at the $600$~s limit with gaps of $17.7$--$22.4\%$, and its incumbents serve as the reference.

On the $8$-, $10$- and $12$-customer instances the memetic algorithm reproduces the vehicle, charge and zone-transition counts of the MILP, within $0.41\%$ of its cost ($0.08\%$ on average). At $10$ and $12$ customers, where no charging is needed, it returns the MILP tour itself; at $8$ customers both solvers recharge once and the memetic tours differ only by local reordering ($0.4$--$1.2\%$ more travel). Charging is required on six of the twelve instances; the algorithm reproduces the optimal charging plan on the three with $8$ customers and fails on the three with $6$ (below), so the evidence on charging decisions rests on these six instances. Capacity and time windows never bind (every MILP solution uses one vehicle with zero lateness), so these instances test routing, charging and the zone penalty but not those constraints, and they do not test the choice between recharging and an extra vehicle when more than one route is needed.

The $6$-customer instances expose the limitation. One vehicle that recharges once (twice on \texttt{n6\_i2}) is optimal, but the memetic algorithm splits the same visiting order into two routes and lands $39.4$--$40.0\%$ above the optimum. On \texttt{n6\_i0} the two-route solution still recharges once (Figure~\ref{fig:milp-routes}), so the extra vehicle does not even replace the recharge. Replaying the repair on these instances shows why. On any single route, condition~(ii) fires on the first arc, where the remaining requirement at the reachable stations ($1{,}068$--$1{,}510$ energy units) exceeds $Q_b$ ($865$--$902$); no station qualifies, and all $720$ visiting orders are infeasible as one route. The repair can neither defer the recharge to the middle of the route, as the optimum does on \texttt{n6\_i0} and \texttt{n6\_i1}, nor split it into two recharges, as it does on \texttt{n6\_i2} (Section~\ref{sec:repair}).

The memetic algorithm needs at most $2.1$~s per instance for all five seeds, whereas the mean MILP time grows from $1.3$~s at $6$ customers to $222.6$~s at $10$, which rules out the exact approach at the $57$--$221$ stops of the main study.

\begin{table}[h!]
\centering
\caption{Exact validation on twelve synthetic instances (means per row; MILP optima up to $10$ customers, $600$~s incumbents at $12$; charging is required in the optima at $6$ and $8$ customers only). \emph{Veh.\ match} and \emph{Zone match} count instances on which the memetic algorithm equals the MILP vehicle and zone-transition counts; gaps are $(\text{memetic}-\text{MILP})/\text{MILP}$, and the memetic time covers all five seeds.}
\label{tab:milp}
\begin{tabular}{rrccrrrr}
\toprule
Customers & Inst. & Veh.\ match & Zone match & Cost gap & Dist.\ gap & MILP time & Mem.\ time \\
\midrule
$6$  & $3$ & $0/3$ & $0/3$ & $+39.7\%$ & $+5.4\%$ & $1.3$~s   & $0.6$~s \\
$8$  & $3$ & $3/3$ & $3/3$ & $+0.3\%$  & $+0.7\%$ & $25.7$~s  & $1.4$~s \\
$10$ & $3$ & $3/3$ & $3/3$ & $0.0\%$   & $0.0\%$  & $222.6$~s & $1.3$~s \\
$12$ & $3$ & $3/3$ & $3/3$ & $0.0\%$   & $0.0\%$  & $600.0$~s & $2.0$~s \\
\midrule
$8$--$12$ & $9$ & $9/9$ & $9/9$ & $+0.1\%$ & $+0.2\%$ & $282.8$~s & $1.6$~s \\
\bottomrule
\end{tabular}
\end{table}

% =====================================================================
\subsection{Validation on the Schneider E-VRPTW benchmark}
\label{sec:schneider}
% =====================================================================

Since ALMRRC has no published optima, we also run the solver on the standard E-VRPTW benchmark of {Schneider et al.\ \cite{Schneider2014}}, against the best-known solutions (BKS) for the \emph{full-recharge} problem {as tabulated by Keskin and \c{C}atay \cite{KeskinCatay2016}, who evaluate their method on these $36$ small and $56$ large instances}: proven optima for the $36$ small instances, and the best values found by several heuristics for the $56$ large ones.\authornote{Name the study that first reported each BKS value used (e.g., Schneider et al.\ for the small-instance optima), instead of attributing all values to Keskin and \c{C}atay.} With a different objective and no zones, this is a proof-of-concept check that the shared E-VRPTW machinery (time windows, capacity, battery feasibility and station insertion) is correctly implemented.

\begin{figure}[h!]
\centering
\includegraphics[width=0.62\textwidth]{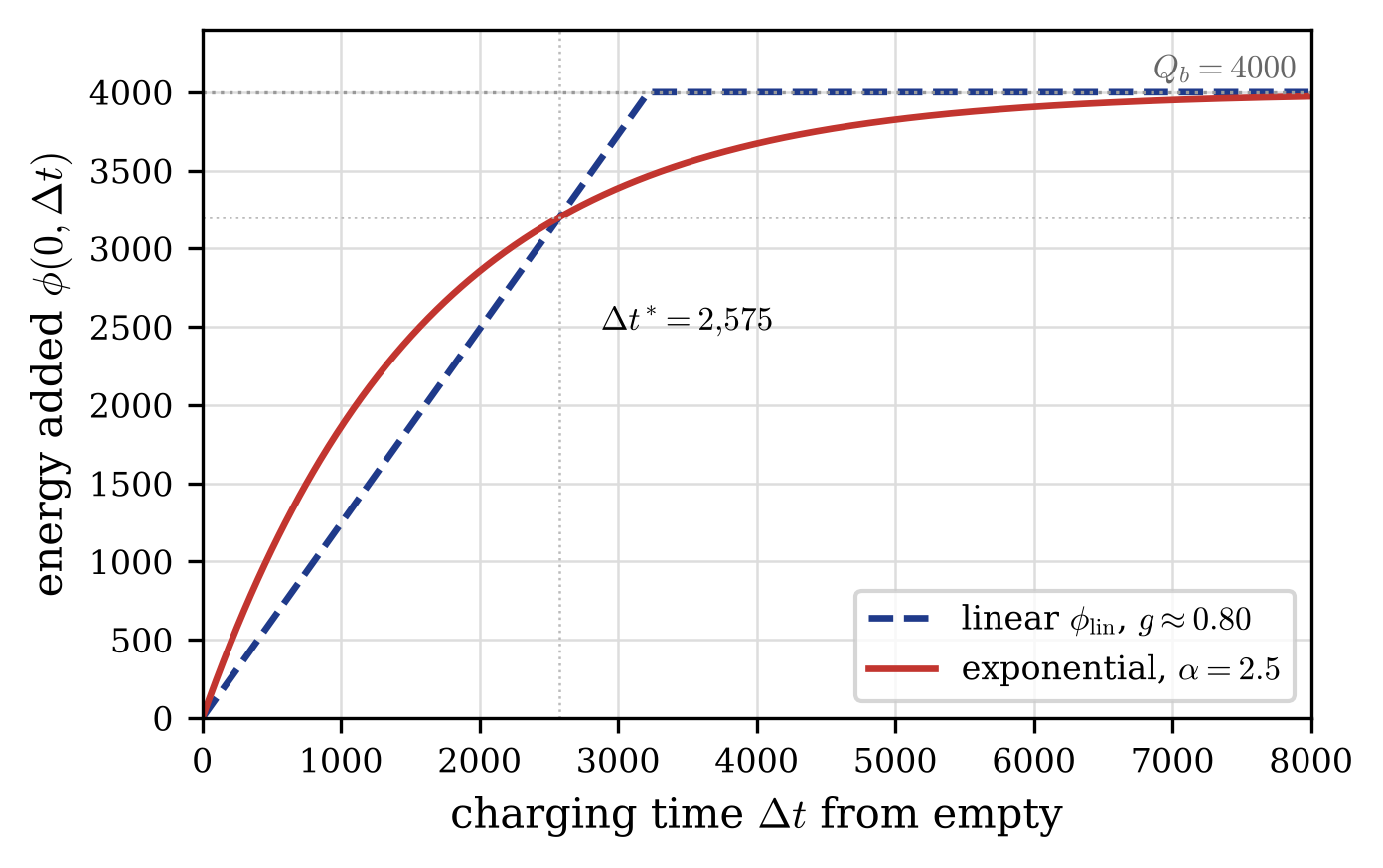}
\caption{Recharge profiles from empty: the linear model $\phi_{\mathrm{lin}}$ of the Schneider benchmark comparison and the exponential profile \eqref{eq:phi-exact} of the ALMRRC experiments. Both are drawn on $Q_b=4000$: the exponential with $\alpha=2.5$ reaches $80\%$ at $\Delta t^{*}=2{,}575$, and the linear profile uses $g=\Delta t^{*}/(0.8\,Q_b)\approx0.80$, so that both reach $80\%$ at $\Delta t^{*}$. On the Schneider instances $\phi_{\mathrm{lin}}$ uses each instance's own $Q_b$ and $g$.}
\label{fig:recharge-profiles}
\end{figure}

Three differences qualify the results:

\begin{enumerate}
    \item \textbf{Recharging model:} {Schneider et al.\ \cite{Schneider2014}} recharge fully at every station visit, whereas M3b, like the E-VRPTW with partial recharging (EVRPTW-PR) of {Keskin and \c{C}atay \cite{KeskinCatay2016}}, recharges only what the route requires. Matches or improvements on the BKS therefore reflect the less restrictive charging model, and positive gaps understate our shortfall, since a like-for-like partial-recharge reference would be at least as short. M3b uses the linear profile $\phi_{\mathrm{lin}}$ (Figure~\ref{fig:recharge-profiles}) with each instance's own battery capacity, consumption rate and recharge rate. {Keskin and \c{C}atay \cite{KeskinCatay2016} also report partial-recharge solutions, obtained heuristically with adaptive large neighborhood search, and Desaulniers et al.\ \cite{Desaulniers2016Exact} give exact optima, obtained by branch-price-and-cut, for the small instances under both charging policies}; these are the like-for-like references for M3b. The gaps below are computed against the full-recharge BKS.

    \item \textbf{Objective function:} The benchmark ranks solutions lexicographically, first by vehicles and then by distance; our weighted objective with $\gamma=100$ and $\lambda_{\mathrm{ch}}=0$ approximates this order but does not enforce it. Because the benchmark's time windows are hard and ours soft (Section~\ref{sec:M1}), we run Split and route elimination with hard windows: a candidate route that arrives late at any customer is infeasible, so no returned solution has lateness and $\lambda_{\mathrm{TW}}$ is never charged.

    \item \textbf{Zone information:} The instances carry no zone labels, so the penalty is inactive ($\lambda_{\mathrm{Z}}=0$) and the main modeling contribution cannot be evaluated here.
\end{enumerate}

Every returned solution satisfies each instance's time-window, capacity and state-of-charge constraints. Split does not check the depot due date, so an independent audit replays every solution and counts any that returns to the depot after it as infeasible. Because M3b may recharge partially, its solutions are feasible for the partial-recharge variant studied by {Keskin and \c{C}atay \cite{KeskinCatay2016}}, but not necessarily for the full-recharge problem against which the BKS are reported.

\begin{table}[t]
\centering
\caption{Proof-of-concept validation of M3b on the Schneider E-VRPTW benchmark, by instance class
(M3b with linear partial recharge, $\gamma=100$, $10$ random seeds and $300$ generations). $\Delta K$: vehicles over the BKS.}
\label{tab:schneider}
\begin{tabular}{lrrrrrr}
\toprule
Class & \#inst & Feasible & Match & $\le\!1$ veh & $\Delta K$ (median) & Median gap (\%) \\
\midrule
small ($5$)   & 12 & $12$ ($100\%$) & $0\%$ & $67\%$ & $+1.0$ & 19.9 \\
small ($10$)  & 12 & $12$ ($100\%$) & $0\%$ & $17\%$ & $+2.5$ & 16.0 \\
small ($15$)  & 12 & $10$  ($83\%$) & $0\%$ & $20\%$ & $+2.0$ & 26.3 \\
\cmidrule(lr){1-7}
small (pooled) & 36 & $34$  ($94\%$) & $0\%$ & $35\%$ & $+2.0$ & 21.0 \\
large ($100$) & 56 & $42$  ($75\%$) & $0\%$ &  $0\%$ & $+5.0$ & 30.2 \\
\midrule
All           & 92 & $76$  ($83\%$) & $0\%$ & $16\%$ & $+3.0$ & 27.7 \\
\bottomrule
\end{tabular}
\end{table}

% \begin{figure}[h!]
% \centering
% \includegraphics[width=0.92\textwidth]{fig_schneider}
% \caption{Schneider benchmark: (a) distance gap to the BKS and (b) fleet-size difference over the BKS, by instance size. Horizontal bars are class medians, as in Table~\ref{tab:schneider}; table, text and figure are computed from the same result file. The dashed line in (b) marks a one-vehicle difference. The $16$ instances for which no feasible charging plan was found are excluded from (a).}
% \label{fig:schneider}
% \end{figure}

In Table~\ref{tab:schneider}, \emph{Feasible} is the share of instances with a solution {that passes this audit}, and the remaining columns are computed over feasible instances only: \emph{Match} and \emph{$\le 1$ veh} give the share whose vehicle count equals, or is within one of, the BKS; $\Delta K$ is the median vehicle difference (ours minus BKS); and the last column is the median distance gap, $100\,(\text{our best}-\text{BKS})/\text{BKS}$.

On the $5$--$15$-customer instances, the solver is feasible on $34$ of $36$ but never matches the BKS fleet size: it comes within one vehicle on $12$ ($35\%$), a share that falls from $67\%$ at $5$ customers (median $+1$) to $17\%$ and $20\%$ at $10$ and $15$, and uses a median of two extra vehicles (maximum six). The median distance gap is $21.0\%$ (mean $22.5\%$), and four instances have a shorter distance than the BKS, as the less restrictive charging model permits; all four use more vehicles than the BKS, so none improves on it under the benchmark's lexicographic ranking. On these tight-battery instances the solver systematically adds tours where the reference solutions chain several recharges onto one vehicle.

On the $100$-customer instances both gaps widen: a median of five extra vehicles (mean $+6.8$, maximum $+16$), none within one vehicle of the BKS, and a median distance gap of $30.2\%$ (mean $39.9\%$). $42$ of the $56$ instances are feasible; the $14$ failures all lie in the tight-window \texttt{r1} and \texttt{rc1} classes ($20$ instances), namely all eight of \texttt{rc101}--\texttt{rc108} and \texttt{r101}, \texttt{r102}, \texttt{r103}, \texttt{r105}, \texttt{r106} and \texttt{r108}, while \texttt{r104}, \texttt{r107} and \texttt{r109}--\texttt{r112} remain feasible. With \texttt{R202-15} and \texttt{RC204-15} among the small instances, $16$ instances are infeasible in total. Over all classes, seven further instances lie within $5\%$ above the best-known distance. Every instance admits a full-recharge solution, which is also feasible for our less restrictive model, so both the distance gaps and the $16$ failures are shortcomings of the solver, not of the model: the greedy repair places each recharge at a fixed position and can miss a charging plan that a joint search would find, and Split does not check the depot due date, so part of the failures may be due-date violations caught only by the audit. The failures concentrate in the tight-window classes, where the delay added by a recharge most easily creates lateness.

Four additional factors help explain the larger gaps. Under our weighted objective, the penalty for using an additional vehicle is only $\gamma = 100$, which is small compared with the total route lengths in these instances. Consequently, the solver may favor solutions with more vehicles that would be rejected under a lexicographic ranking. Moreover, while the small-instance references are proven optima, the large-instance BKS were obtained {with dedicated heuristics under a lexicographic objective, such as the adaptive large neighborhood search of Keskin and \c{C}atay \cite{KeskinCatay2016}, which selects among several removal and insertion mechanisms adaptively}. In contrast, our solver includes only a single route-elimination operator, which is particularly limiting in wide-window classes, where a single vehicle may serve more than thirty customers. Finally, the computational budget is relatively modest (population of $30$ and $300$ generations; Table~\ref{tab:provenance}), and many runs with $100$ customers reach the generation limit before achieving convergence. The duplicate stops of Section~\ref{sec:repair} are also more frequent here ($689$ of the $4{,}102$ insertions across all runs) and add detour distance, so they widen the distance gaps slightly.

Together with Section~\ref{sec:milp-validation}, the benchmark delimits what has been validated: both use the linear profile, so the nonlinear recharge is exercised only in the ALMRRC runs, which have no reference solutions.

% =====================================================================
\subsection{Battery calibration}
\label{sec:exp-battery}
% =====================================================================

\begin{figure}[h]
\centering
\includegraphics[width=\textwidth]{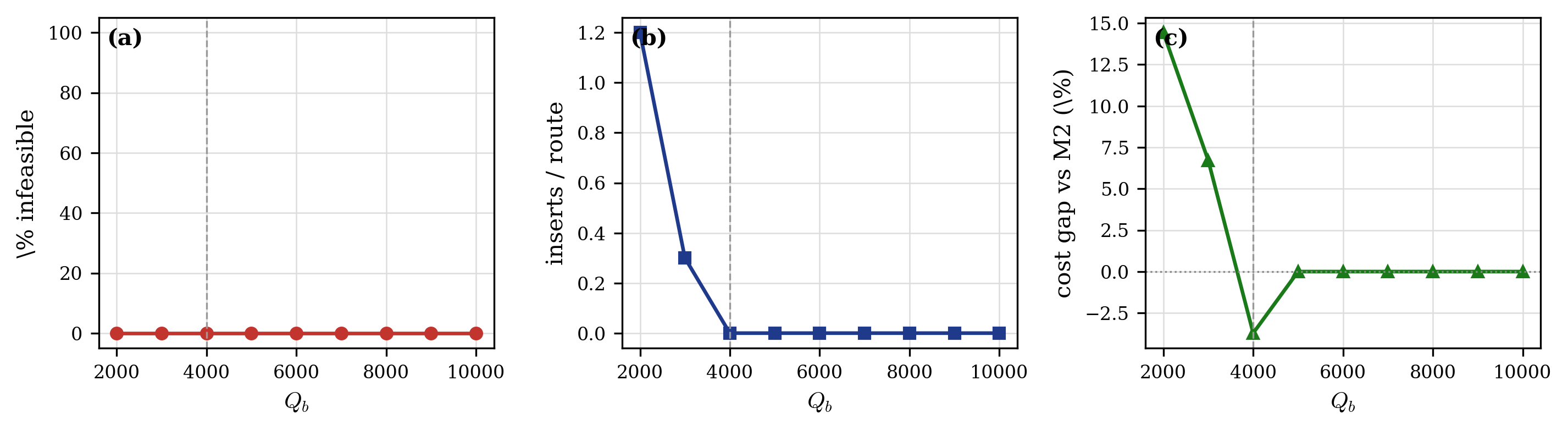}
\caption{Battery calibration on the calibration route versus $Q_b$: (a) M3a infeasibility rate ($0\%$ at every capacity, since the fleet is unbounded), (b) M3b station insertions per route (the only per-route panel, since the fleet varies) and (c) M3b cost gap over M2. The operating point used throughout the study is $Q_b=4000$.}
\label{fig:battery}
\end{figure}

For ALMRRC, we sweep $Q_b$ over $[2000,10000]$ in nine steps on the calibration route, with $5$ seeds of M2, M3a and M3b per value at $\lambda_{\mathrm{Z}}=10^{3}$ and $\gamma=100$ (Figure~\ref{fig:battery}). We choose $Q_b$ as the smallest capacity at which M3b stops charging on this route at the demonstration weight; by design, therefore, single-route analyses at that weight carry no charging evidence. M3a is feasible at every capacity (panel~a): because the fleet bound is non-restrictive, it can always split further, so a tight battery raises its cost without making the instance unsolvable. At $Q_b=2000$, M3b recharges heavily (about $1.2$ insertions per route; panel~b), still needs about $4.0$ routes, twice its battery-unconstrained count, and costs about $14\%$ more than M2 (panel~c), since it must both split and detour to charge. By $Q_b\approx4000$ insertions vanish and the route count reaches its battery-unconstrained floor of about two, M3b being marginally cheaper than M2 ($-3.7\%$, {within search variance}); for $Q_b \ge 5000$ the two coincide, since M3b without charging reduces to M2. The calibration runs use a local-search fraction of $0.2$ and no early stopping, unlike Tier~1, so they do not reproduce Table~\ref{tab:main_ablation}, where the same comparison gives $-1.0\%$. We fix $Q_b=4000$, the smallest capacity that attains this floor.

This choice has two consequences. On the $90$--$160$-stop Tier-2 and Tier-3 routes, the longer routes remain closer to infeasibility, hence the varying charging rates reported below ($52\%$ of Tier-2 runs, $40\%$ of Tier-3 runs); a per-route energy-deficit statistic would characterize this heterogeneity directly. On the calibration route at $\lambda_{\mathrm{Z}}=10^{3}$, the solution splits into sub-tours that each close on the battery, so M3b never recharges there (Tables~\ref{tab:main_ablation} and~\ref{tab:pareto}). Recharging is exercised by the zone-off variants (M3b-nz recharges on every seed), in Tiers~2 and~3, at tighter capacities in this sweep, and at $\lambda_{\mathrm{Z}}\le10^{2}$ in the zone-weight sweep.

% =====================================================================
\subsection{Measuring zone coherence}
\label{sec:zone-metric}
% =====================================================================

{Inspired by the emphasis on territorial regularity in the districting literature \cite{RiosMercado2020}, we define two route-level measures of zone concentration. Unlike geographic compactness measures, they assess how the stops of each route are distributed over the operator-defined zones.} For a solution with routes $R_1,\dots,R_m$, let $V(R)\subseteq V_0$ be the customer stops of route $R$ (the elements of $R^{c}$), $z_i\in\Z$ the zone of stop $i$ (written $z(i)$ where a subscript would be unwieldy), and $n_z(R)=\lvert\{\,i\in V(R): z(i)=z\,\}\rvert$ the number of stops of $R$ in zone $z$. The strictest measure, \emph{purity}, is the fraction of single-zone routes,
\begin{equation}
  \mathrm{Purity}
  \;=\;
  \frac{1}{m}\sum_{j=1}^{m}
  \mathbbm{1}\!\left[\,
  \bigl\lvert\{\,z\in\Z : n_z(R_j)>0\,\}\bigr\rvert = 1
  \,\right],
  \label{eq:zone-purity}
\end{equation}
which is uninformative at ALMRRC scale: with about $148$ stops over $20$ zones (Table~\ref{tab:dataset}), every route of a solution with a handful of vehicles spans several zones, and single-zone routes appear only in solutions fragmented into $15$--$20$ tiny routes. To capture partial coherence, we use the dominant-zone \emph{concentration} of a route, the share of its stops in its most-visited zone,
\begin{equation}
  \mathrm{conc}(R)
  \;=\;
  \frac{\max_{z\in\Z}\, n_z(R)}{\lvert V(R)\rvert}
  \;\in\;
  \Bigl[\tfrac{1}{\lvert\Z(R)\rvert},\,1\Bigr],
  \qquad
  \Z(R)=\{z: n_z(R)>0\},
  \label{eq:zone-conc}
\end{equation}
and its stop-weighted mean over the solution,
\begin{equation}
  \mathrm{Conc}
  \;=\;
  \frac{\sum_{j=1}^{m} \lvert V(R_j)\rvert\,\mathrm{conc}(R_j)}
       {\sum_{j=1}^{m} \lvert V(R_j)\rvert}
  \;=\;
  \frac{1}{\lvert V_0\rvert}\sum_{j=1}^{m}\max_{z\in\Z} n_z(R_j).
  \label{eq:zone-conc-solution}
\end{equation}
$\mathrm{Conc}=1$ if and only if every route is single-zone ($\mathrm{Conc}=1 \Leftrightarrow \mathrm{Purity}=1$), and values near $1/(\text{zones per route})$ indicate stops spread evenly across many zones. Unlike purity, $\mathrm{Conc}$ varies smoothly and registers the penalty even when no route is single-zone; the tables report purity only to document that single-zone routes do not occur at this scale. Neither metric depends on the order of stops within a route, so neither can register reordering.
% ; the transition count and $\Phi_{\mathrm{Z}}$ can.

Because concentration is not normalized for route count, splitting a route can only increase the sum of dominant-zone counts, and the all-singleton partition attains $\mathrm{Conc}=1$ on any geography (as does any partition into single-zone routes). Differences between solutions with different route counts therefore cannot be attributed to the penalty alone. The zone-blind M3a-nz ($\lambda_{\mathrm{Z}}=0$) shows this: it reaches $\mathrm{Conc}=0.117$, against $0.129$ for M2 (Table~\ref{tab:main_ablation}), because the battery forces a second vehicle, reproducing about four fifths of the apparent zone effect, $(0.117-0.068)/(0.129-0.068)=0.80$. We therefore always report concentration with route count. The order-sensitive zone-transition count of Section~\ref{sec:driver-comparison} is much less exposed: concatenating the $m$ routes of any solution yields a single tour with at most $m-1$ additional transitions, so splitting can explain at most $m-1$ of any reduction. A route-count-matched zone-blind control would settle the M1-to-M2 attribution for concentration but is not among the runs reported here.

Proposition~\ref{prop:phi-identity} gives a reference that does not grow with route count in this way. A solution with $m$ routes has at least $\sum_{R}(|\Z(R)|-1)\ge|\Z|-m$ transitions, and a single route at least $|\Z|-1$; on the calibration route, with $30$ zones, no single route can have $\Phi_{\mathrm{Z}}$ below $29$.

% =====================================================================
\subsection{Zone-weight sweep and choice of \texorpdfstring{$\lambda_{\mathrm{Z}}$}{lambda Z}}
\label{sec:exp-pareto}
% =====================================================================

\begin{figure}[h!]
\centering
\includegraphics[width=0.92\textwidth]{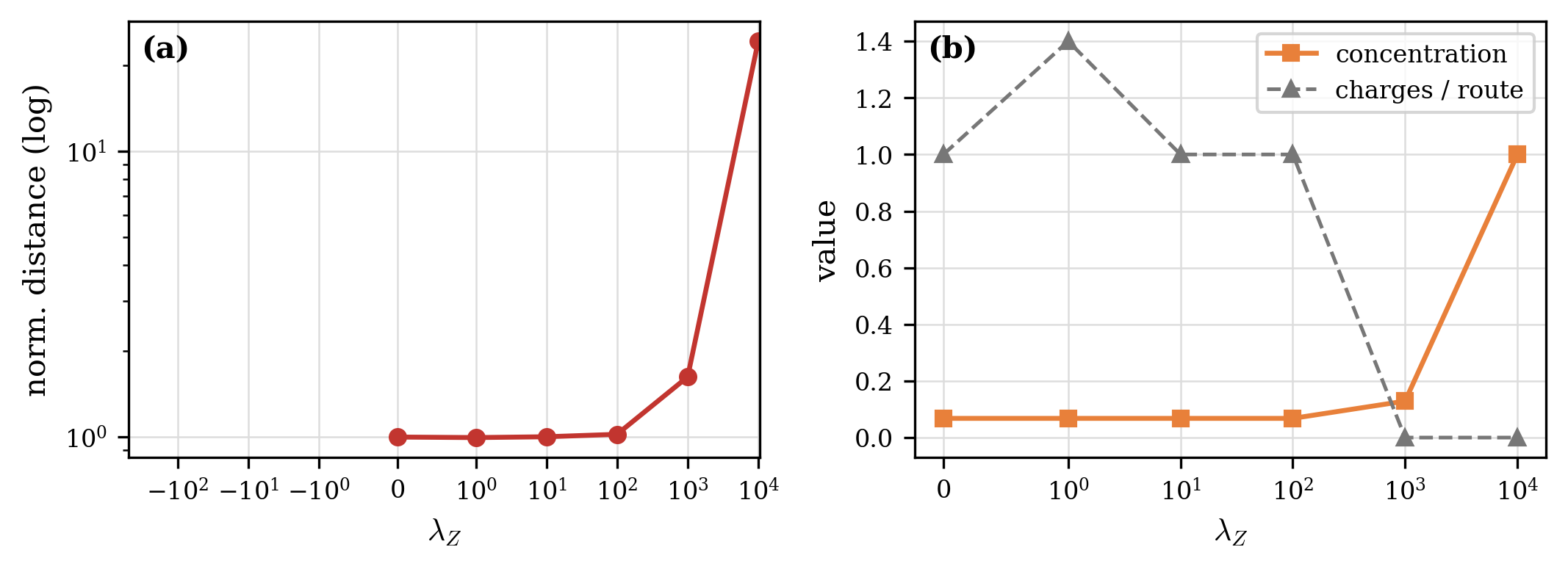}
\caption{Zone coherence sweep on the calibration route: (a) travel distance normalized to the mean distance at $\lambda_{\mathrm{Z}}=0$ and (b) dominant-zone concentration and charging insertions against $\lambda_{\mathrm{Z}}$ (insertions per solution and per route coincide here, since the solution has one route whenever it charges).}
\label{fig:pareto-single}
\end{figure}

The weight $\lambda_{\mathrm{Z}}$ is the main control parameter of the proposed models. Like the battery capacity (Section~\ref{sec:exp-battery}), it must be set before the tier experiments of ALMRRC, so this section analyzes its effect and fixes the weight used in Sections~\ref{sec:exp-ablation}--\ref{sec:driver-comparison}. We sweep it from $0$ (no zone penalty) to $10^{4}$ on the calibration route with M3b, using M2 as a battery-free reference that isolates the zone mechanism (Table~\ref{tab:pareto}, five-seed means with insertions per solution; Figure~\ref{fig:pareto-single}). The sweep uses the Tier~1 configuration, so its M3b runs at $\lambda_{\mathrm{Z}}=10^{3}$ and $\lambda_{\mathrm{Z}}=0$ are the M3b and M3b-nz rows of Table~\ref{tab:main_ablation} (Section~\ref{sec:exp-ablation}): $2.20$ routes, concentration $0.129$ and cost $52{,}439$, and cost $8{,}715.5$. All runs are battery-feasible at every weight.

Concentration cannot register the reordering that the penalty induces while the solution keeps one route. Table~\ref{tab:pareto} therefore also reports the mean $\Phi_{\mathrm{Z}}$, recovered from the objective as $(\text{cost}-\text{distance}-\gamma\cdot\text{routes})/\lambda_{\mathrm{Z}}$, which is exact because $W(R)=0$ on this route (Section~\ref{sec:exp-data}); for M3b this decomposition also requires the charging time, so we report $\Phi_{\mathrm{Z}}$ only where M3b does not charge. 

\begin{table}[t]
\centering
\caption{Effect of the zone coherence weight $\lambda_{\mathrm{Z}}$ on the calibration route ($118$ stops, $30$ zones), $5$ seeds; all runs are battery-feasible ($100\%$) at every weight. Distances are penalty-free travel distances, and $d/d_0$ normalizes each model's distance to its own mean distance at $\lambda_{\mathrm{Z}}=0$. $\Phi_{\mathrm{Z}}$ is the mean penalty derived from the mean objective (see text); ``--'' marks values that cannot be recovered.}
\label{tab:pareto}
\resizebox{\textwidth}{!}{%
\begin{tabular}{r rrrrrrr rrrrrr}
\toprule
& \multicolumn{7}{c}{M3b (electric)} & \multicolumn{6}{c}{M2 (zone only)} \\
\cmidrule(lr){2-8}\cmidrule(lr){9-14}
$\lambda_{\mathrm{Z}}$ & Routes & Conc. & Inserts & Distance & $d/d_0$ & $\Phi_{\mathrm{Z}}$ & Cost
& Routes & Conc. & Distance & $d/d_0$ & $\Phi_{\mathrm{Z}}$ & Cost \\
\midrule
$0$     &  1.00 & 0.068 & 1.00 &   $8{,}386$ &  1.000 & --   &   $8{,}715$ &  1.00 & 0.068 &   $8{,}392$ &  1.000 & --   &   $8{,}492$ \\
$1$     &  1.00 & 0.068 & 1.40 &   $8{,}350$ &  0.996 & --   &   $8{,}722$ &  1.00 & 0.068 &   $8{,}344$ &  0.994 & {67.4} &   $8{,}512$ \\
$10$    &  1.00 & 0.068 & 1.00 &   $8{,}405$ &  1.002 & --   &   $9{,}314$ &  1.00 & 0.068 &   $8{,}460$ &  1.008 & 60.6 &   $9{,}166$ \\
$100$   &  1.00 & 0.068 & 1.00 &   $8{,}573$ &  1.022 & --   &  $14{,}180$ &  1.00 & 0.068 &   $8{,}708$ &  1.038 & 43.8 &  $13{,}188$ \\
$1000$  &  2.20 & 0.129 & 0.00 &  $13{,}619$ &  1.624 & 38.6 &  $52{,}439$ &  2.20 & 0.129 &  $13{,}354$ &  1.591 & 39.4 &  $52{,}974$ \\
$10000$ & 57.00 & 1.000 & 0.00 & $204{,}066$ & 24.335 & 0.0  & $209{,}766$ & 57.00 & 1.000 & $204{,}066$ & 24.318 & 0.0  & $209{,}766$ \\
\bottomrule
\end{tabular}}
\end{table}

Up to $\lambda_{\mathrm{Z}}=10^{2}$ the solution keeps one route and is reordered: $\Phi_{\mathrm{Z}}$ falls from {$67.4$} at $\lambda_{\mathrm{Z}}=1$ to $60.6$ at $10$ and $43.8$ at $10^{2}$, while distance rises by at most $3.8\%$ (M2) or $2.2\%$ (M3b). At $\lambda_{\mathrm{Z}}=10^{3}$ the solution splits into $2.20$ routes, concentration nearly doubles to $0.129$ and distance reaches $1.59$ (M2) and $1.62$ (M3b) times its value at $\lambda_{\mathrm{Z}}=0$, yet $\Phi_{\mathrm{Z}}$ falls only to $39.4$ (M2) and $38.6$ (M3b). Since no single route on $30$ zones can go below $\Phi_{\mathrm{Z}}=29$ (Section~\ref{sec:zone-metric}), the reordering up to $10^{2}$ closes {$23.6$ of the $38.4$ units between $\Phi_{\mathrm{Z}}=67.4$} at $\lambda_{\mathrm{Z}}=1$ and that bound, whereas the split solutions at $10^{3}$ gain $4.4$ further units at $53\%$ more distance (M2: $8{,}708$ to $13{,}354$). At $\lambda_{\mathrm{Z}}=10^{4}$ every route is single-zone ($\Phi_{\mathrm{Z}}=0$, concentration $1.0$), but the solver returns $57$ routes on $30$ zones at $24.3$ times the mean distance at $\lambda_{\mathrm{Z}}=0$. By Remark~\ref{rem:phi-scale}, a partition with one route per zone would also have $\Phi_{\mathrm{Z}}=0$ at no higher cost, so these runs have likely not converged (ALMRRC travel times need not satisfy the triangle inequality) and their distance overstates the cost of full coherence; we exclude this corner from the trade-off. 
% The grid has no point between $10^{2}$ and $10^{3}$, so where splitting starts within that decade is unresolved.

The $\lambda_{\mathrm{Z}}=10^{3}$ runs are not fully converged. The mean M2 solution at $\lambda_{\mathrm{Z}}=10^{2}$, scored under the $\lambda_{\mathrm{Z}}=10^{3}$ objective, costs $8{,}708 + 100 + 10^{3}\times 43.8 = 52{,}608$, below the mean of $52{,}974$ returned at $\lambda_{\mathrm{Z}}=10^{3}$. Splitting at $10^{3}$ is thus at least partly a search artefact, consistent with the bias of distance-only local search (Section~\ref{sec:evolution}), and the route counts at this weight, here and in Tiers~1--3, describe the solver's response to a strong penalty rather than optimal trade-offs.

The electric constraints leave this trade-off unchanged. M3b and M2 return the same route counts ($1.00$, $2.20$, $57.00$) and concentrations ($0.068$, $0.129$, $1.000$) at every weight, identical distances at $\lambda_{\mathrm{Z}}=10^{4}$ ($204{,}066$), and normalized distances within $1.6$ percentage points up to $\lambda_{\mathrm{Z}}=10^{2}$ and $3.3$ at $10^{3}$ ($1.624$ against $1.591$).

Costs differ where charging occurs. At $\lambda_{\mathrm{Z}}=0$ the gap of $224$ decomposes into $-5.8$ in distance and $229.7$ of charging cost ($\lambda_{\mathrm{ch}}\Delta t$, with $\Delta t=459.5$ for the single recharge). At $\lambda_{\mathrm{Z}}=10^{2}$, the gap of $992$ mixes distance, penalty and charging, because the models reach different single-route solutions (M3b is $136$ shorter).

From $\lambda_{\mathrm{Z}}=10^{3}$ neither model charges, yet distances ($13{,}619$ against $13{,}354$) and costs ($52{,}439$ against $52{,}974$) differ, with $\Phi_{\mathrm{Z}}=38.6$ for M3b against $39.4$ for M2. Since the station-free M3b solution is M2-feasible, the $535$-unit difference is search variance, well within the seed-level standard deviations ($2{,}815$ and $3{,}693$; Table~\ref{tab:main_ablation}) and consistent with the incomplete convergence noted above and in Section~\ref{sec:exp-convergence}.

Tightening coherence never creates energy infeasibility. Charging stays at about one insertion per solution up to $\lambda_{\mathrm{Z}}=10^{2}$ ($1.00$--$1.40$) and vanishes from $\lambda_{\mathrm{Z}}=10^{3}$, where each sub-route fits within $Q_b$. On this route and at this weight, splitting replaces recharging, as Tier~1 confirms (Section~\ref{sec:exp-ablation}). The five-route sweep below{, run with an earlier version of the repair,} shows that this does not happen on every route.

\begin{table}[t]
\centering
\small
\caption{Zone coherence sweep with the full electric model M3b on five ALMRRC
routes, ordered by number of zones (mean over $8$ seeds; $\gamma=0$, $120$ generations). Insertions are per solution.}
\label{tab:pareto-multi-summary}
\begin{tabular}{lrr r r rr rrr r}
\toprule
& & & & & \multicolumn{2}{c}{$d/d_0$ at $\lambda_{\mathrm{Z}}=$} & \multicolumn{3}{c}{Inserts at $\lambda_{\mathrm{Z}}=$} & \\
\cmidrule(lr){6-7}\cmidrule(lr){8-10}
Route & Zones & Cust. & Conc.\ at $\lambda_{\mathrm{Z}}{=}0$ & $d_0$
      & $10^{3}$ & $10^{4}$ & $0$ & $10^{3}$ & $10^{4}$ & Feas.\ (\%) \\
\midrule
R1 &  6 & 117 & 0.231 & 10254 & 1.22 &  4.9 & 2.88 & 2.12 & 0.25 & 100 \\
R2 & 14 & 108 & 0.120 &  7413 & 1.21 & 19.5 & 1.00 & 1.38 & 0.00 & 100 \\
R3 & 22 & 141 & 0.085 &  9630 & 1.37 & 31.8 & 2.00 & 2.25 & 0.00 & 100 \\
R4 & 29 & 151 & 0.066 & 10435 & 1.36 & 23.5 & 3.00 & 2.25 & 0.00 & 100 \\
R5 & 37 & 183 & 0.049 & 10920 & 1.59 & 18.4 & 5.25 & 1.25 & 0.00 & 100 \\
\bottomrule
\end{tabular}
\end{table}

\begin{table}[t]
\centering
\small
\caption{Full zone coherence sweep with model M3b on the five ALMRRC routes
(mean over $8$ seeds).}
\label{tab:pareto-multi-full}
\begin{tabular}{r r r r r r}
\toprule
$\lambda_{\mathrm{Z}}$ & Distance & Concentration & Routes & Inserts & Feas.\ (\%) \\
\midrule
\multicolumn{6}{l}{\textit{R1}: $6$ zones, $117$ customers} \\
\quad 0     &  10254 & 0.231 &  1.00 & 2.88 & 100 \\
\quad 1     &  10199 & 0.231 &  1.00 & 2.88 & 100 \\
\quad 10    &  10174 & 0.231 &  1.00 & 3.00 & 100 \\
\quad 100   &  10299 & 0.231 &  1.00 & 3.00 & 100 \\
\quad 1000  &  12490 & 0.388 &  1.88 & 2.12 & 100 \\
\quad 10000 &  50370 & 1.000 &  9.75 & 0.25 & 100 \\
\addlinespace
\multicolumn{6}{l}{\textit{R2}: $14$ zones, $108$ customers} \\
\quad 0     &   7413 & 0.120 &  1.00 & 1.00 & 100 \\
\quad 1     &   7446 & 0.120 &  1.00 & 1.00 & 100 \\
\quad 10    &   7469 & 0.120 &  1.00 & 1.00 & 100 \\
\quad 100   &   7674 & 0.120 &  1.00 & 1.00 & 100 \\
\quad 1000  &   8937 & 0.145 &  1.25 & 1.38 & 100 \\
\quad 10000 & 144301 & 1.000 & 29.88 & 0.00 & 100 \\
\addlinespace
\multicolumn{6}{l}{\textit{R3}: $22$ zones, $141$ customers} \\
\quad 0     &   9630 & 0.085 &  1.00 & 2.00 & 100 \\
\quad 1     &   9645 & 0.085 &  1.00 & 2.00 & 100 \\
\quad 10    &   9641 & 0.085 &  1.00 & 2.00 & 100 \\
\quad 100   &   9845 & 0.085 &  1.00 & 2.00 & 100 \\
\quad 1000  &  13208 & 0.145 &  1.88 & 2.25 & 100 \\
\quad 10000 & 306035 & 1.000 & 52.50 & 0.00 & 100 \\
\addlinespace
\multicolumn{6}{l}{\textit{R4}: $29$ zones, $151$ customers} \\
\quad 0     &  10435 & 0.066 &  1.00 & 3.00 & 100 \\
\quad 1     &  10472 & 0.066 &  1.00 & 3.00 & 100 \\
\quad 10    &  10461 & 0.066 &  1.00 & 3.00 & 100 \\
\quad 100   &  10812 & 0.066 &  1.00 & 3.00 & 100 \\
\quad 1000  &  14187 & 0.116 &  2.00 & 2.25 & 100 \\
\quad 10000 & 245146 & 1.000 & 55.38 & 0.00 & 100 \\
\addlinespace
\multicolumn{6}{l}{\textit{R5}: $37$ zones, $183$ customers} \\
\quad 0     &  10920 & 0.049 &  1.00 & 5.25 & 100 \\
\quad 1     &  10876 & 0.049 &  1.00 & 5.00 & 100 \\
\quad 10    &  10991 & 0.049 &  1.00 & 5.00 & 100 \\
\quad 100   &  11163 & 0.049 &  1.00 & 5.00 & 100 \\
\quad 1000  &  17383 & 0.125 &  3.25 & 1.25 & 100 \\
\quad 10000 & 201302 & 1.000 & 95.12 & 0.00 & 100 \\
\bottomrule
\end{tabular}
\end{table}

\begin{figure}[t]
\centering
\includegraphics[width=\textwidth]{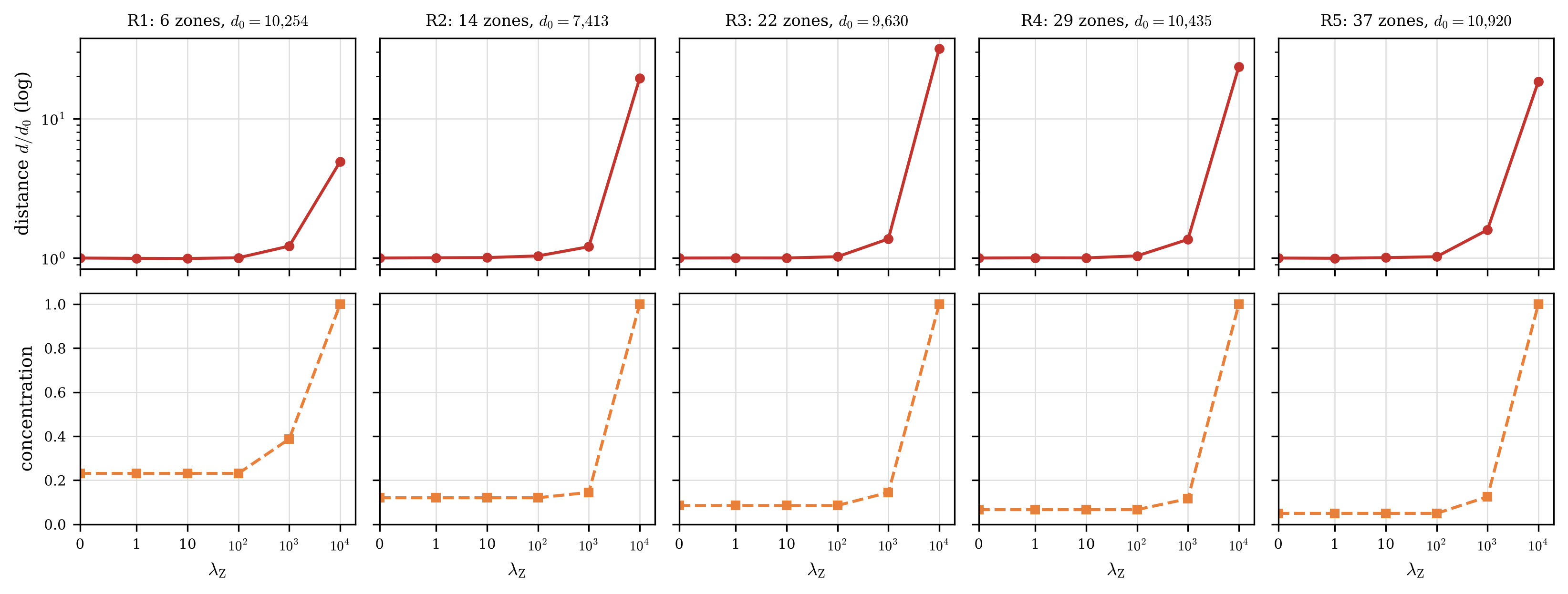}
\caption{Distance normalized to $d_0$ (top, logarithmic axis) and zone concentration (bottom) of model M3b as $\lambda_{\mathrm{Z}}$ varies, for the five ALMRRC routes of Table~\ref{tab:pareto-multi-summary}, ordered by zone count; none is the calibration route.}
\label{fig:pareto-multi}
\end{figure}

We repeat the sweep on five further routes spanning $6$--$37$ zones and $108$--$183$ customers (Tables~\ref{tab:pareto-multi-summary} and~\ref{tab:pareto-multi-full}; Figure~\ref{fig:pareto-multi}). These runs use $\gamma=0$, $120$ generations, and eight seeds (Table~\ref{tab:provenance}), so their distance ratios are not directly comparable with those of the calibration route ($\gamma=100$, $150$ generations, five seeds). All $240$ runs are battery-feasible. The concentration at $\lambda_{\mathrm{Z}}=0$ falls monotonically with zone count, from $0.231$ ($6$ zones) to $0.049$ ($37$ zones), and rises to $1.0$ on every route as $\lambda_{\mathrm{Z}}$ grows. At $\lambda_{\mathrm{Z}}=10^{3}$ distance rises to $1.21$--$1.59$ times its value at $\lambda_{\mathrm{Z}}=0$, whereas at $\lambda_{\mathrm{Z}}=10^{4}$ every route count ($9.75$ to $95.12$) exceeds the number of zones ($6$ to $37$), so by Remark~\ref{rem:phi-scale} these runs have likely not converged and their premiums of $4.9$ to $31.8$ overstate the cost of full coherence. Charging persists at $\lambda_{\mathrm{Z}}=10^{3}$: insertions remain at $1.25$--$2.25$ per solution and exceed their $\lambda_{\mathrm{Z}}=0$ value on two routes. They fall from $1.0$--$5.3$ per solution at $\lambda_{\mathrm{Z}}=0$ to at most $0.25$ only in the non-converged $\lambda_{\mathrm{Z}}=10^{4}$ corner, where routes are very short. These counts come from an earlier version of the repair, which recharged only when the next arc could not be driven and sized each recharge to reach the next customer and return to the depot, so a long route could receive several recharges. { The sweep is therefore a separate experiment under that repair, not a replication of the charging results of the other analyses.} Whether the penalty removes charging thus depends on whether it happens to shorten routes below the battery threshold. On all six swept routes, increasing $\lambda_{\mathrm{Z}}$ never decreases concentration and never causes battery infeasibility.

 The sweep shows two regimes short of the degenerate corner: up to $10^{2}$ the penalty reorders stops within one route, and at $10^{3}$, the smallest grid weight at which the route count changes on every swept route, it changes the partition; the same threshold holds on the calibration route for the battery-free M2 and for M3b with the current repair (Table~\ref{tab:pareto}). The tiers compare how the penalty and the battery interact through the partition, so we run them at $\lambda_{\mathrm{Z}}=10^{3}$ as a stress test of that interaction. Operationally, however, coherence is gained at little travel cost in the reordering regime, and executed driver tours imply a weight of at least about $40$ (Section~\ref{sec:driver-comparison}).

% =====================================================================
\subsection{Tier~1: a single route}
\label{sec:exp-ablation}
% =====================================================================

Table~\ref{tab:main_ablation} reports the seven variants on the calibration route ($5$ seeds; all runs feasible).

\begin{table}[h!]
\centering
\caption{Tier~1 ablation on the calibration route ($118$ stops, $30$ zones), $5$ seeds. \emph{Conc.}\ is the dominant-zone concentration \eqref{eq:zone-conc-solution}. \emph{Inserts} counts charging stops \emph{per solution}, as in Tables~\ref{tab:panel-summary}, \ref{tab:top5-summary}, \ref{tab:sensitivity}, \ref{tab:pareto}, \ref{tab:pareto-multi-summary} and \ref{tab:pareto-multi-full}; per-route rates appear only in Figure~\ref{fig:battery}(b).}
\label{tab:main_ablation}
\small
\setlength{\tabcolsep}{4.5pt}
\begin{tabular}{lcccccccc}
\toprule
Config & Zone & Routes & Inserts & Mean cost & Std & Purity & Conc. & \#Infeas \\
\midrule
M0     & \xmark & 1.00 & 0.00 & 16488.9 & 321.2  & 0.000 & 0.068 & 0 \\
M1     & \xmark & 1.00 & 0.00 &  8491.6 &  36.0  & 0.000 & 0.068 & 0 \\
M2     & \cmark & 2.20 & 0.00 & 52973.8 & 3692.8 & 0.000 & 0.129 & 0 \\
M3a    & \cmark & 2.40 & 0.00 & 52812.3 & 3560.6 & 0.000 & 0.136 & 0 \\
M3a-nz & \xmark & 2.00 & 0.00 & 11694.5 & 135.4  & 0.000 & 0.117 & 0 \\
M3b    & \cmark & 2.20 & 0.00 & 52439.0 & 2815.0 & 0.000 & 0.129 & 0 \\
M3b-nz & \xmark & 1.00 & 1.00 &  8715.5 & 100.5  & 0.000 & 0.068 & 0 \\
\bottomrule
\end{tabular}
\end{table}

Only M0, M1 and M3b-nz return a single route on every seed; the zone-on variants split the cross-zone tour into about two routes ($2.20$ for M2 and M3b, $2.40$ for M3a). The depletion budget binds even without the penalty, because the single tour, including its return to the depot, exceeds $Q_b$. The zone-off pair therefore isolates the route-versus-recharge substitution most cleanly: M3a-nz stays feasible by adding a vehicle ($2.00$ routes, cost $11{,}694.5$), whereas M3b-nz keeps one route by recharging once on every seed, at lower cost ($8{,}715.5$). With the penalty on, each route of M3b fits within $Q_b$, so M3b never charges and nearly coincides with M2; its advantage over M3a ($2.20$ against $2.40$ routes) is within seed-level spread, so the vehicle-count result rests on Tier~2 (Section~\ref{sec:multi-route-tests}). M3a's mean cost ($52{,}812$) is below M2's ($52{,}974$) although every M3a solution is M2-feasible, again within search variance. Both the penalty and the battery are satisfied by shortening routes; once one of them has shortened the routes enough, the other no longer binds.

Local search supplies the dominant cost reduction (M0$\to$M1, $-48.5\%$). Purity is zero throughout, and the rise in concentration from $0.068$ to $0.129$ ($1.9\times$) accompanies $2.20$ routes against $1.00$, so by Section~\ref{sec:zone-metric} it is not attributable to the penalty alone.\footnote{Concentration is instance-specific: with $30$ zones at $3.9$ stops per zone, one- or two-route solutions on the calibration route have a low attainable concentration. These values are therefore comparable with Table~\ref{tab:pareto} (same route and configuration) but not with Tables~\ref{tab:panel-summary}, \ref{tab:top5-summary} or \ref{tab:pareto-multi-summary}.}

% =====================================================================
\subsection{Tier~2: generalization across \texorpdfstring{$25$}{25} routes}
\label{sec:multi-route-tests}
% =====================================================================

\begin{figure}[h!]
\centering
\includegraphics[width=\textwidth]{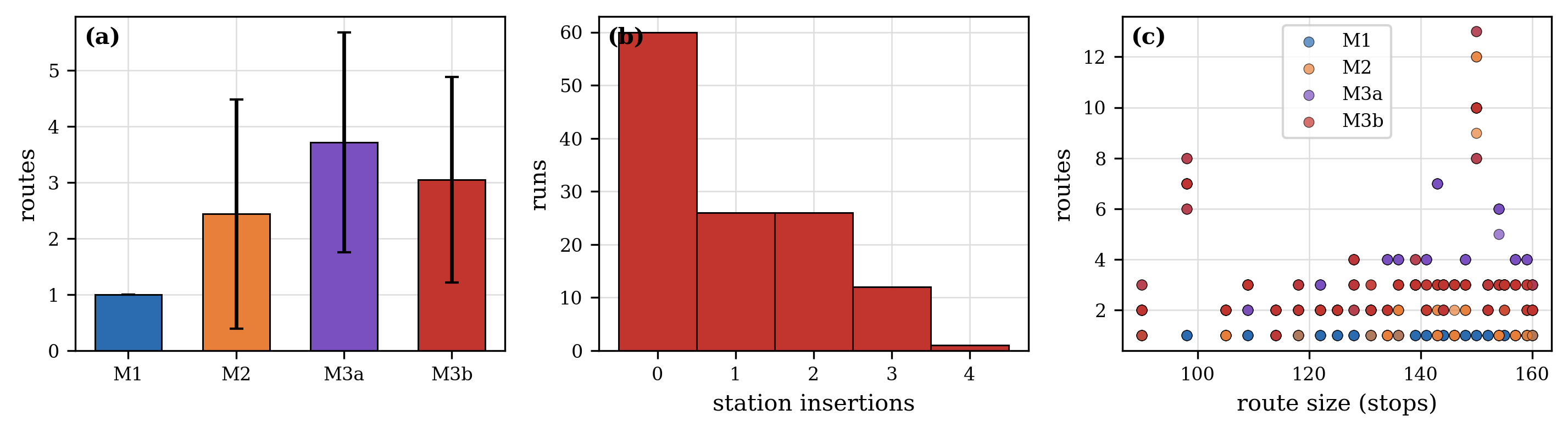}
\caption{Tier~2: (a) route count per configuration, (b) M3b station insertions, (c) route count versus route size.}
\label{fig:panel-ops}
\end{figure}

We rerun $\{$M1, M2, M3a, M3b$\}$ on $25$ routes ($125$ runs per configuration; Table~\ref{tab:panel-summary}, Figure~\ref{fig:panel-ops}). Since the seeds of a route are repeated measurements of one instance, paired Wilcoxon signed-rank tests \cite{Wilcoxon1945} and Spearman rank correlations $r_s$ \cite{Spearman1904} use the $25$ route-level means, a more conservative choice than run-level tests. The smallest $p$-values in Tables~\ref{tab:panel-wilcoxon} and~\ref{tab:top5-wilcoxon} ($6.0\times10^{-8}$ for $n=25$ and $1.8\times10^{-12}$ for $n=40$) equal the exact two-sided minimum $2/2^{n}$, so all paired differences in those comparisons have the same sign.

\begin{table}[h!]
\centering
\caption{Tier~2 cross-route operational summary.}
\label{tab:panel-summary}
\begin{tabular}{lrrrrr}
\toprule
Config & Routes (mean $\pm$ sd) & Inserts & Purity & Conc. & Median cost \\
\midrule
M1  & $1.00 \pm 0.00$ & $0.00$ & $0.000$ & $0.115$ & $11{,}510$ \\
M2  & $2.44 \pm 2.05$ & $0.00$ & $0.030$ & $0.190$ & $44{,}772$ \\
M3a & $3.72 \pm 1.96$ & $0.00$ & $0.035$ & $0.284$ & $50{,}059$ \\
M3b & $3.05 \pm 1.83$ & $0.94$ & $0.031$ & $0.242$ & $46{,}758$ \\
\bottomrule
\end{tabular}
\end{table}

M1 returns one route on all $125$ runs; the zone-on variants split into a median of two, with a tail to $13$ on the largest instances (Figure~\ref{fig:panel-ops}(c); panel~(a) shows means). Route count rises with route size for M3a ($r_s=+0.45$, $p=0.02$), more weakly and not significantly for M3b ($r_s=+0.28$, $p=0.18$), and not at all for M2 ($r_s=-0.10$, $p=0.63$). Concentration rises ($0.19$--$0.28$ against $0.115$ for M1) together with route count ($2.44$--$3.72$ against $1.00$), while purity stays near zero.

Unlike in Tier~1, M2 and M3a now differ: where the battery binds, M3a adds vehicles and is significantly more expensive (median cost $50{,}059$ against $44{,}772$; $p=2.3\times10^{-4}$; Table~\ref{tab:panel-wilcoxon}). M3a stays battery-feasible only by shortening routes ($3.72$ routes, no charging), whereas M3b recharges in $52\%$ of runs (median one insertion, mean $0.94$) and uses fewer routes ($3.05$; paired Wilcoxon on route-level mean route counts, $p=2\times10^{-3}$) at lower cost ($46{,}758$ against $50{,}059$; $p=7.0\times10^{-4}$). Charging scales with route length ($r_s=+0.55$, $p=0.005$).

\begin{table}[h!]
\centering
\caption{Tier~2 paired Wilcoxon tests on the $25$ route-level means ($n=25$; a positive median difference means $a$ is more expensive). Values are medians of the per-route paired differences, not differences of the marginal medians of Table~\ref{tab:panel-summary}.}
\label{tab:panel-wilcoxon}
\begin{tabular}{llrr}
\toprule
$a$ & $b$ & $p$-value & Median diff. \\
\midrule
M1  & M2  & $6.0\times10^{-8}$  & $-32{,}774.5$ \\
M2  & M3a & $2.3\times10^{-4}$  & $-2{,}599.6$ \\
M2  & M3b & $6.6\times10^{-3}$  & $-1{,}062.2$ \\
M3a & M3b & $7.0\times10^{-4}$  & $+1{,}430.4$ \\
\bottomrule
\end{tabular}
\end{table}

\begin{figure}[h!]
\centering
\includegraphics[width=0.92\textwidth]{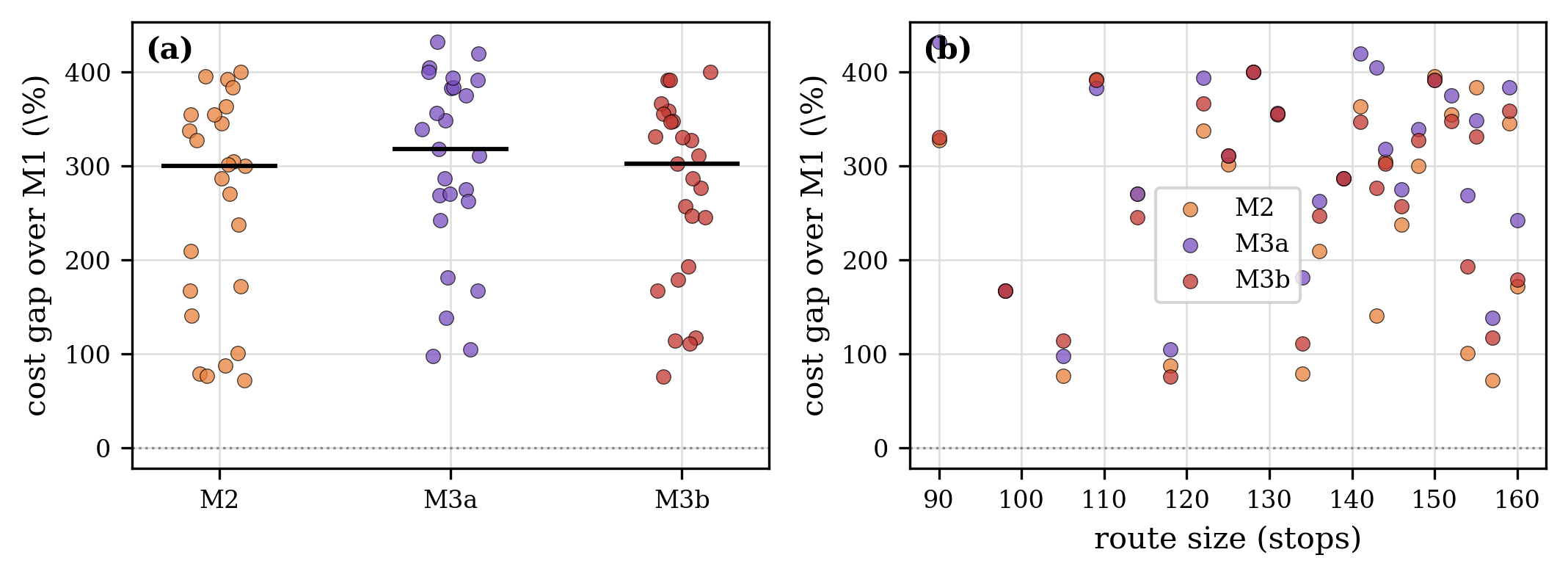}
\caption{Tier~2: cost gap over M1 (a) across routes and (b) versus route size.}
\label{fig:panel-costgap}
\end{figure}

The cost gap over M1 (Figure~\ref{fig:panel-costgap}) has medians of $300\%$ (M2), $318\%$ (M3a) and $302\%$ (M3b), since the penalty terms dominate the objective, and is independent of route size ($r_s$ between $-0.07$ and $+0.00$, all $p\ge0.76$).

\begin{figure}[h!]
\centering
\includegraphics[width=0.92\textwidth]{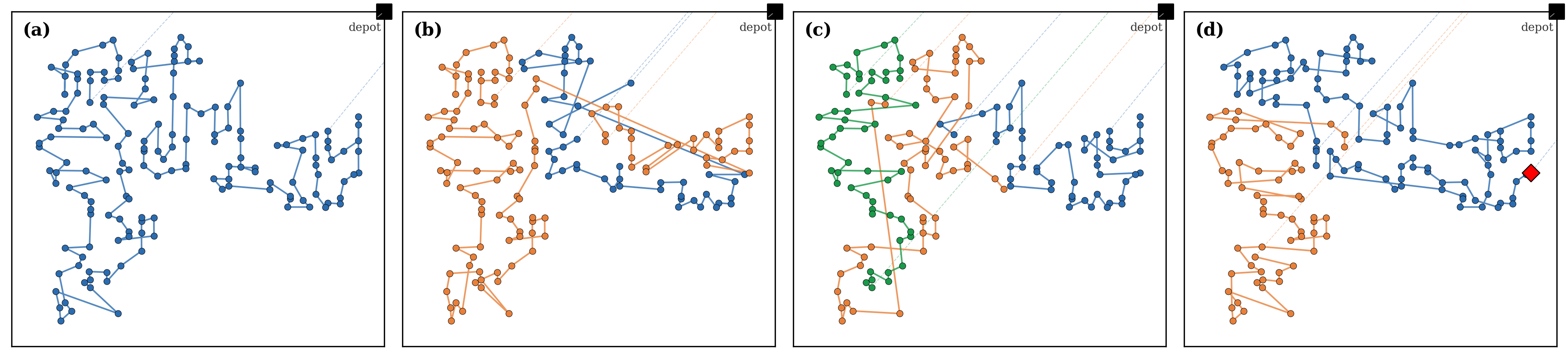}
\caption{Route partitions of (a) M1, (b) M2, (c) M3a and (d) M3b on Tier-2 route \texttt{RouteID\_6be551e1-5e3b-4241-84e1-2c47357700d3}, drawn at the anonymized stop coordinates supplied with ALMRRC. Colors distinguish routes, and the red diamond marks the charging stop inserted by M3b. The view is zoomed to the delivery area: the depot lies far outside it (black square in the corner), and the depot legs of each route are drawn as dashed lines leaving the frame.}
\label{fig:route-map}
\end{figure}

Figure~\ref{fig:route-map} shows the four partitions of one $160$-stop Tier-2 route at the anonymized coordinates supplied with ALMRRC; each pair of dashed lines to the distant depot is a round trip the solution pays for. M1 (a) uses one route and M2 (b) two, broadly dividing the area east--west, although the two routes interleave in the eastern cluster. M3a (c) carves a third route from the western cluster so that every sub-route closes on the battery, whereas M3b (d) recovers that vehicle with a single charging stop on the way from the depot to its first customer, keeping a partition close to that of M2. The figure illustrates the aggregate contrast of Table~\ref{tab:panel-summary} ($3.72$ against $3.05$ routes) and the cost of an extra vehicle on this data: another round trip across the gap between depot and delivery area.

% =====================================================================
\subsection{Tier~3: interaction of the zone penalty with recharging}
\label{sec:exp-top5}
% =====================================================================

Tier~3 runs M1, M3b-nz and M3b on $40$ routes, $36$ of them not in Tier~2, with paired tests on the $40$ route-level means. Like Tier~2, it excludes the largest instances of the dataset (median $150$, maximum $221$ stops). It contains no M3a, so it does not replicate the M3a--M3b contrast of Tier~2; it measures how the zone penalty interacts with recharging. All runs are feasible (Table~\ref{tab:top5-summary}).

\begin{table}[h!]
\centering
\caption{Tier~3 cross-route operational summary on $40$ routes ($5$ seeds, i.e.\ $200$ runs per configuration; the paired tests of Table~\ref{tab:top5-wilcoxon} use the $40$ route-level means).}
\label{tab:top5-summary}
\begin{tabular}{lrrrrr}
\toprule
Config & Routes (mean $\pm$ sd) & Inserts & Purity & Conc. & Median cost \\
\midrule
M1     & $1.00 \pm 0.00$ & $0.00$ & $0.000$ & $0.102$ & $11{,}016$ \\
M3b-nz & $1.65 \pm 0.53$ & $0.76$ & $0.000$ & $0.151$ & $14{,}151$ \\
M3b    & $2.36 \pm 0.66$ & $0.65$ & $0.004$ & $0.189$ & $39{,}762$ \\
\bottomrule
\end{tabular}
\end{table}

M1 serves every route with one tour. Without the zone penalty, M3b-nz keeps the fleet small by recharging ($1.65$ routes, $0.76$ insertions; charging on $55\%$ of runs), adding a vehicle where the repair cannot restore feasibility, at a premium over M1 (median $14{,}151$ against $11{,}016$; $p=4.6\times10^{-10}$; Table~\ref{tab:top5-wilcoxon}). With the penalty, M3b uses $2.36$ routes and $0.65$ insertions, charging on $40\%$ of runs, since splitting already brings some routes below the battery limit. The $0.71$-route difference between M3b and M3b-nz comes from the zone penalty, since both variants recharge; when coherence is priced at $\lambda_{\mathrm{Z}}=10^{3}$, splitting partly replaces recharging, as on the calibration route. The penalty also dominates the cost gap between the two (median $39{,}762$ against $14{,}151$; $p=1.8\times10^{-12}$).

\begin{table}[h!]
\centering
\caption{Selected Tier~3 paired Wilcoxon tests on the $40$ route-level means ($n=40$; a positive median difference means $a$ is more expensive).}
\label{tab:top5-wilcoxon}
\begin{tabular}{llrr}
\toprule
$a$ & $b$ & $p$-value & Median diff. \\
\midrule
M1     & M3b-nz & $4.6\times10^{-10}$ & $-3{,}321.8$ \\
M1     & M3b    & $1.8\times10^{-12}$ & $-29{,}554.8$ \\
M3b-nz & M3b    & $1.8\times10^{-12}$ & $-28{,}068.8$ \\
\bottomrule
\end{tabular}
\end{table}

% =====================================================================
\subsection{Comparison with executed driver routes}
\label{sec:driver-comparison}
% =====================================================================

\begin{figure}[h!]
\centering
\includegraphics[width=0.92\textwidth]{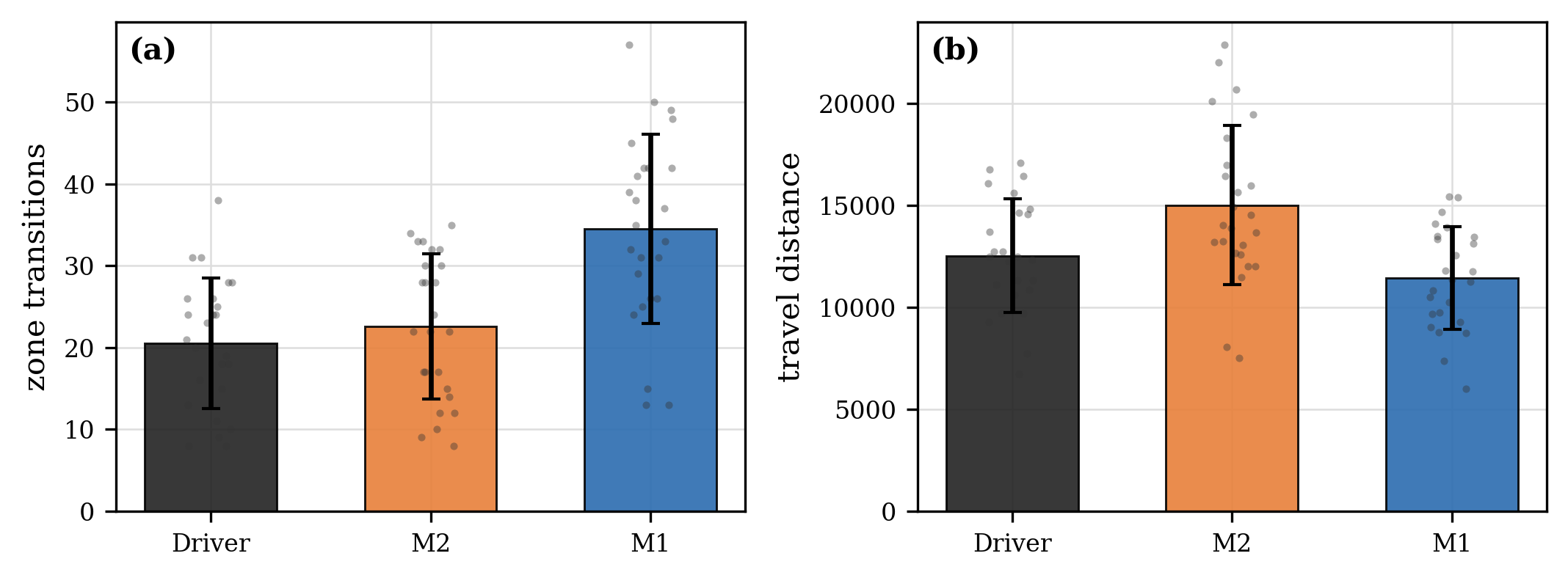}
\caption{Driver versus solver on the $25$ Tier-2 routes: (a) zone transitions and (b) travel distance. Bars are means with standard deviations; dots are individual routes.}
\label{fig:driver-comparison}
\end{figure}

Because ALMRRC records each driver's executed stop sequence, zone-by-zone behavior can be measured directly. On the $25$ Tier-2 routes ($8$--$29$ zones) we compare the executed tour with M1 ($\lambda_{\mathrm{Z}}=0$) and M2 ($\lambda_{\mathrm{Z}}=10^{3}$), excluding the electric models because the recorded fleet is conventionally powered and energy constraints the drivers did not face would confound the comparison. As concentration is not comparable between a single driver tour and a split solution, we count zone transitions in visiting order, totaled per solution, alongside distance (Table~\ref{tab:driver}, Figure~\ref{fig:driver-comparison}).

\begin{table}[t]
\centering
\caption{Driver versus solver on the $25$ Tier-2 ALMRRC routes (means). \emph{Transitions}: zone-boundary crossings in visiting order, totaled per solution (lower is more coherent); \emph{Trans./zone}: transitions per zone; \emph{Distance}: total travel distance. The last column expresses each model relative to the driver. Significance is assessed with paired Wilcoxon tests against the driver.}
\label{tab:driver}
\begin{tabular}{lrrrl}
\toprule
& Transitions & Trans./zone & Distance & vs.\ driver \\
\midrule
Driver          & 20.6 & 1.11 & 12520 & --- \\
M2 (zone-aware) & 22.6 & 1.22 & 15009 & $+10\%$ trans., $+20\%$ dist. \\
M1 (zone-blind) & 34.5 & 1.86 & 11425 & $+67\%$ trans., $-9\%$ dist. \\
\bottomrule
\end{tabular}
\end{table}

Drivers make $40\%$ fewer zone transitions than M1 ($20.6$ against $34.5$; paired Wilcoxon $p\approx1.2\times10^{-5}$), or $1.11$ transitions per zone against $1.86$, and travel $10\%$ farther ($12{,}520$ against $11{,}425$; $p\approx2.7\times10^{-5}$). This is consistent with drivers accepting extra travel to keep to zones, the trade-off that $\lambda_{\mathrm{Z}}$ parameterizes, although the data cannot exclude other explanations, such as parking, access restrictions, or travel times that differ from the ALMRRC matrix.

M2 reduces transitions from $34.5$ to $22.6$ ($1.22$ per zone), still significantly more than the drivers' $20.6$ ($p\approx0.02$). Part of this reduction could come from splitting, since M2 uses $2.44$ routes, but the effect is bounded (Section~\ref{sec:zone-metric}): concatenating the routes of each M2 solution gives single tours with, on average, at most $22.6 + 1.44 \approx 24.0$ transitions, so splitting accounts for at most $1.4$ of the $11.9$-transition reduction from M1. At $\lambda_{\mathrm{Z}}=10^{3}$, M2 also travels $20\%$ farther than the drivers ($15{,}009$ against $12{,}520$; $p<10^{-3}$) and $31\%$ farther than M1, so at this weight the solver buys its coherence with more travel than the drivers accept.

The comparison also bounds the weight implied by driver behavior. If drivers minimized travel plus $\lambda$ times the number of transitions, preferring their tour to the M1 tour would require $\lambda \ge (12{,}520-11{,}425)/(34.5-20.6) \approx 79$~s per transition avoided (computed from route means, under transition-only accounting). Both tours serve the same customers, so $|\Z(R)|$ is fixed and, by Proposition~\ref{prop:phi-identity}, one avoided transition lowers $\Phi_{\mathrm{Z}}$ by two. The bound therefore corresponds to $\lambda_{\mathrm{Z}}\ge\lambda/2\approx40$, below the $10^{2}$ grid point at which the calibration route is reordered without splitting (Section~\ref{sec:exp-pareto}) and $25$ times below the demonstration weight. M2 was run only at $\lambda_{\mathrm{Z}}\in\{0,10^{3}\}$ on these routes, so no solver run yet matches the drivers' trade-off.

Proposition~\ref{prop:phi-identity} also gives a floor for these counts: a single tour over $|\Z|$ zones needs at least $|\Z|-1$ transitions. With about $18.5$ zones per route on average ($20.6$ transitions at $1.11$ per zone), the drivers' tours are close to this floor, whereas M1 exceeds it by about $17$ transitions.

% =====================================================================
\subsection{Sensitivity of the full model M3b}
\label{sec:exp-sensitivity}
% =====================================================================

\begin{figure}[h!]
\centering
\includegraphics[width=\textwidth]{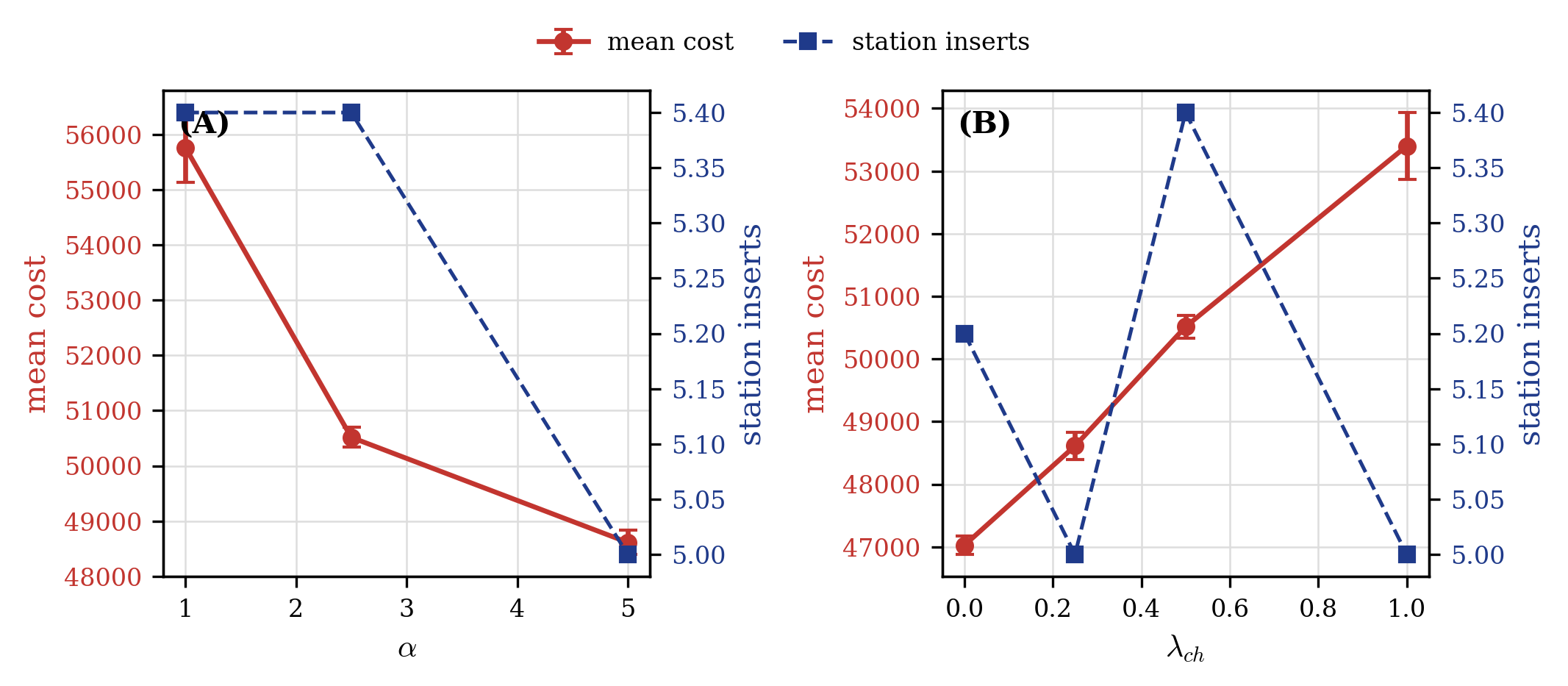}
\caption{M3b sensitivity under active charging ($\lambda_{\mathrm{Z}}=0$, $Q_b=1500$) to the recharge rate $\alpha$ (left) and the charging penalty $\lambda_{\mathrm{ch}}$ (right). Red: mean cost (left axis); blue: mean station insertions per solution (right axis).}
\label{fig:sensitivity}
\end{figure}

We vary the recharge rate $\alpha$ and the charging penalty $\lambda_{\mathrm{ch}}$ one at a time on the calibration route ($5$ seeds; Table~\ref{tab:sensitivity}, Figure~\ref{fig:sensitivity}). These parameters are identifiable only where charging occurs, and this route does not charge at the operating point (Section~\ref{sec:exp-battery}), so we set $\lambda_{\mathrm{Z}}=0$ and $Q_b=1500$, deliberately below the calibrated range, and $\gamma=5000$, so that an extra route costs more than a recharge: every run returns five routes with five to seven recharges (mean $5.2$ per solution, about one per route). The sweep therefore tests identifiability, not the operating point, and does not compare the exponential profile with a linear one.

Both parameters move cost monotonically in the expected direction (Table~\ref{tab:sensitivity}): a faster rate shortens every recharge ($\Delta t=-(Q_b/\alpha)\ln(\cdot)$), so mean cost falls by $12.8\%$ from $\alpha=1.0$ to $\alpha=5.0$ ($55{,}767$ to $48{,}612$), and pricing charging raises it. With slack windows ($W(R)=0$ at every swept value), shorter recharges cannot relieve lateness through \eqref{eq:arrival-M3b}, so the effect is entirely direct. The number of insertions barely changes ($5.0$--$5.4$ per solution): the parameters change the price of a charging plan that the energy deficit largely fixes, not the plan itself. The sweep therefore measures the sensitivity of the objective, not a change in the solver's charging behavior, which is governed by battery tightness and station layout.

\begin{remark}
\label{rem:ratio}
Charging time enters the objective directly, through $\lambda_{\mathrm{ch}}\sum\Delta t$, and indirectly, through the arrival recurrence \eqref{eq:arrival-M3b}, where a recharge delays later arrivals and may create lateness. The indirect channel depends on $\alpha$ but not on $\lambda_{\mathrm{ch}}$, so where it is active the two are separately identified. When $W(R)=0$, as in this instance, only the direct channel remains, and since $\Delta t = -(Q_b/\alpha)\ln(\cdot)$ by \eqref{eq:phi-exact}, the charging term equals $(\lambda_{\mathrm{ch}}/\alpha)\bigl[-Q_b\sum\ln(\cdot)\bigr]$ and depends on the parameters only through their ratio. Table~\ref{tab:sensitivity} confirms this exactly: $(\alpha,\lambda_{\mathrm{ch}})=(5.0,0.5)$ and $(2.5,0.25)$, both with ratio $0.1$, coincide seed for seed (mean cost $48{,}611.8$, $5.0$ insertions), and ordered by $\lambda_{\mathrm{ch}}/\alpha$ all sweep points lie on one increasing curve: $47{,}025$ at ratio $0$, $48{,}612$ at $0.1$, $50{,}515$ at $0.2$, $53{,}400$ at $0.4$ and $55{,}767$ at $0.5$. Calibration should therefore target the ratio; we report both axes because they are the parameters an operator sets.
\end{remark}

\begin{table}[h!]
\centering
\caption{M3b sensitivity on the calibration route under active charging ($\lambda_{\mathrm{Z}}=0$, $Q_b=1500$, $5$ seeds; every run returns five routes; $\gamma=5000$): mean cost and mean station insertions per solution at each swept value. Costs are not comparable with the tier tables, which use $\gamma=100$ and $Q_b=4000$.}
\label{tab:sensitivity}
\begin{tabular}{llrr}
\toprule
Parameter & Value & Mean cost & Inserts \\
\midrule
Recharge $\alpha$     & $1.0$ & $55{,}767$ & $5.4$ \\
                      & $2.5$ & $50{,}515$ & $5.4$ \\
                      & $5.0$ & $48{,}612$ & $5.0$ \\
Penalty $\lambda_{\mathrm{ch}}$ & $0.00$ & $47{,}025$ & $5.2$ \\
                      & $0.25$ & $48{,}612$ & $5.0$ \\
                      & $0.50$ & $50{,}515$ & $5.4$ \\
                      & $1.00$ & $53{,}400$ & $5.0$ \\
\bottomrule
\end{tabular}
\end{table}

% =====================================================================
\subsection{Convergence and runtime}
\label{sec:exp-convergence}
% =====================================================================

\begin{figure}[h!]
\centering
\includegraphics[width=\textwidth]{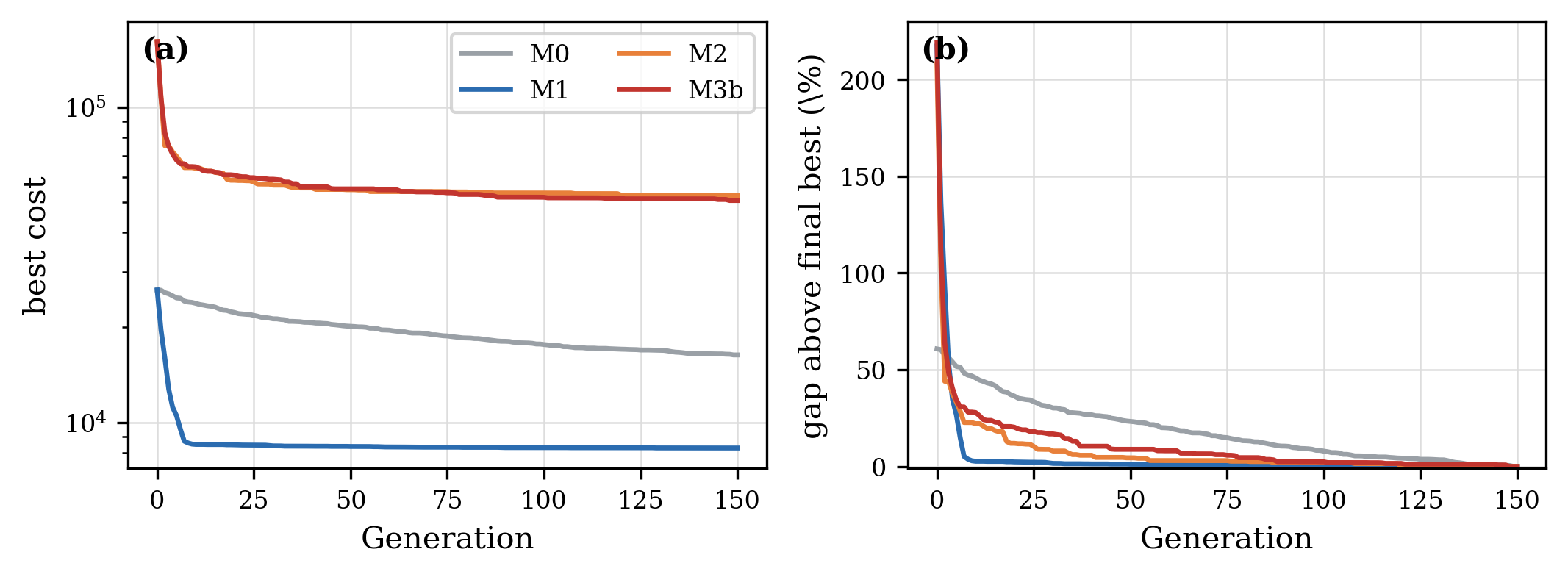}
\caption{Convergence over the $150$-generation budget: (a) best cost (log scale) and (b) gap above the final best cost, by configuration (mean over $3$ seeds).}
\label{fig:convergence}
\end{figure}

Figure~\ref{fig:convergence} tracks the best cost of M0, M1, M2 and M3b on the calibration route ($3$ seeds per variant) over the $150$ generations. These traces use $\gamma=0$, $\theta=0.2$ and no early stopping. The memetic variants improve on their initial solution by $67.5$--$68.7\%$, against $37.8\%$ for the genetic-only M0, consistent with local search driving solution quality per generation. M1 comes within $2\%$ of its final cost in $29$ generations; M2 and M3b, whose penalty and charging terms enlarge the search space, need $87$ and $101$. Between generations $100$ and $150$ the best cost still falls by $0.3\%$ (M1), $1.9\%$ (M2) and $2.4\%$ (M3b): M1 has converged, whereas M2 and M3b were still improving in the last $50$ generations. This residual is small relative to most between-variant differences, though not to the M2--M3b gap at $\lambda_{\mathrm{Z}}=10^{3}$, and it makes reported absolute costs upper bounds. M0 improves by a further $7.9\%$ and comes within $2\%$ of its final value only at generation $135$. Since M0 uses far less computing time (about $70$~s against $1{,}100$--$2{,}800$~s, below), a time-matched comparison would be needed to separate the effect of local search from that of the budget.

\begin{figure}[h!]
\centering
\includegraphics[width=\textwidth]{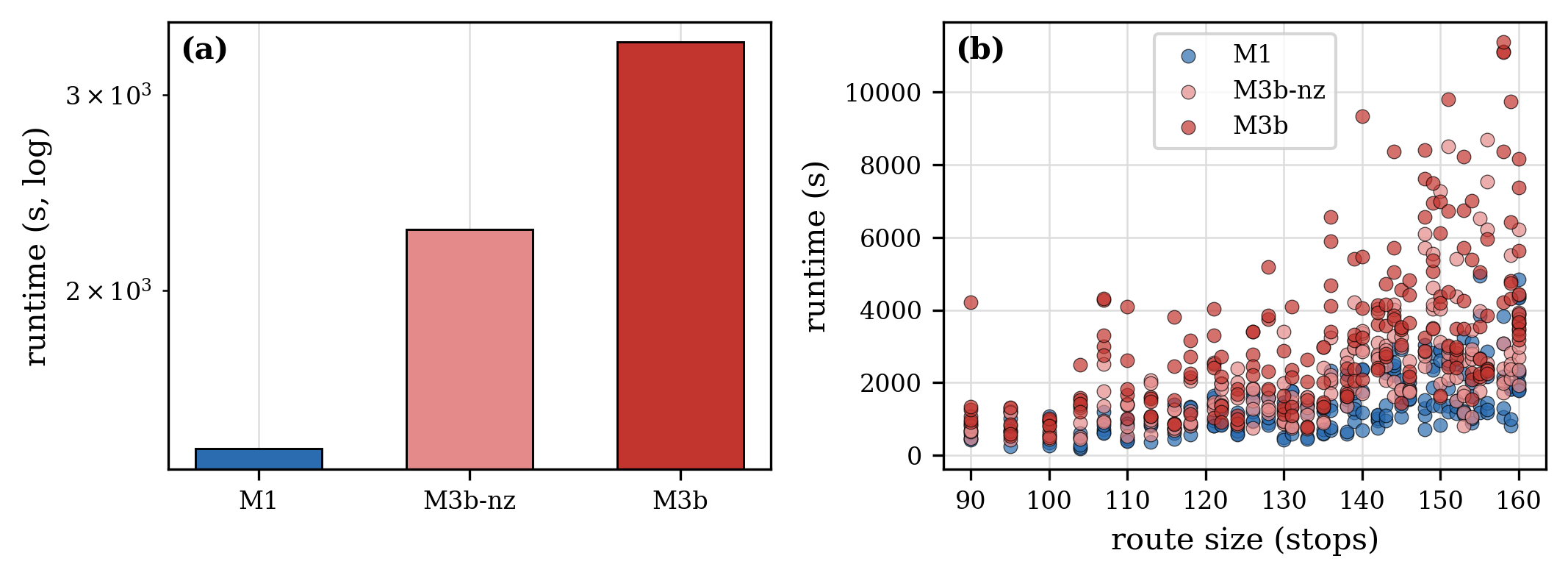}
\caption{Runtime on the Tier~3 routes: (a) mean runtime per configuration and (b) runtime versus route size. Calibration-route runtimes quoted in the text are not shown. }
\label{fig:runtime}
\end{figure}

Runtime grows with model complexity and instance size (Figure~\ref{fig:runtime}). On the calibration route M0 takes about $70$~s and the memetic variants about $1{,}100$--$2{,}800$~s, M3b being the slowest (about $2{,}790$~s); over the $40$ Tier-3 routes, M1 averages about $1{,}440$~s, M3b-nz about $2{,}270$~s and M3b about $3{,}350$~s, with a worst case of about $11{,}400$~s.

% =====================================================================
\section{Discussion }
\label{sec:discussion}
% =====================================================================

 (RQ1) On the calibration route and in the battery-free model M2, reordering at weights up to $10^{2}$ closes {$61\%$} of the gap between $\Phi_{\mathrm{Z}}$ at $\lambda_{\mathrm{Z}}=1$, the lowest weight at which it is recorded, and its single-route lower bound at under $4\%$ extra travel, and none of the six swept routes splits below $10^{3}$; the $\Phi_{\mathrm{Z}}$ evidence comes from one route. (RQ2) Model M3b adds $\Phi_{\mathrm{Z}}$ to an E-VRPTW with nonlinear partial recharging, and the closed-form inverse of the exponential profile gives exact recharge times inside the decoder. In this model, the zone penalty and the battery are both satisfied by shortening routes, so splitting and recharging substitute for each other: without the penalty, recharging keeps one route where depletion alone needs two (Tier~1); with the penalty at $10^{3}$, splitting replaces part of the charging (Tiers~1 and~3), and recharging still saves $0.67$ routes against depletion alone (Tier~2), with one pre-service recharge per route at most. (RQ3) Drivers make $40\%$ fewer transitions than a travel minimizer at $10\%$ more travel, which bounds the implied weight from below at $79$~s per avoided transition, or $\lambda_{\mathrm{Z}}\approx40$; the bound does not locate the drivers' weight.

 Each ALMRRC instance is a customer set that one driver executed in a single vehicle-day, whereas the model allows $|K|=n$ vehicles at $\gamma=100$ each, well below the cost of a depot round trip on this data (Figure~\ref{fig:route-map}). The vehicle counts we report, including the $3.72$ against $3.05$ contrast of Tier~2, therefore measure how many vehicles a cheap-vehicle objective adds to a one-vehicle workload. M3b's median cost ($46{,}758$) exceeds M2's ($44{,}772$) partly because it uses $0.61$ more routes on average; we do not separate the fleet, travel and charging components. The preference for recharging over an extra vehicle follows from the ratio of $\gamma=100$ to $\lambda_{\mathrm{ch}}=0.5$, neither calibrated against real costs. 
\section{Conclusions and future work}
\label{sec:conclusion}
% =====================================================================

A closed-form zone penalty that counts transitions and re-entries reduces to $2T(R)-|\Z(R)|+1$. Embedded in an E-VRPTW with nonlinear partial recharging and solved by a memetic algorithm with a single-pass Split decoder, it lets one weight trade zone coherence against travel without fixing zone boundaries.

On the calibration route, weights up to $10^{2}$ reorder stops without splitting the route and yield most of the reduction in $\Phi_{\mathrm{Z}}$ with at most $4\%$ extra travel, whereas $10^{3}$ adds little coherence at $1.6$ times the mean distance at $\lambda_{\mathrm{Z}}=0$ and splits routes. At that weight the solver approaches the drivers' transition count ($22.6$ against $20.6$; splitting explains at most $1.4$ transitions of the improvement over M1) but travels $20\%$ farther than the drivers. Where the battery binds, recharging keeps fleets smaller than a depletion-only model ($3.05$ against $3.72$ routes on Tier~2) at lower cost, given the assumed vehicle and charging costs and a repair that takes each recharge before the first customer.

Against MILP solutions, the algorithm reproduced the vehicle, charge and transition counts on the $8$- to $12$-customer instances within $0.41\%$ of cost, but on the three $6$-customer instances it opened a second vehicle where the optimum recharges, a limitation of the charge repair. On the Schneider benchmark, it found feasible solutions for $76$ of $92$ instances; the $16$ failures, all but two in the tight-window \texttt{r1} and \texttt{rc1} classes, and the larger fleets than the best-known solutions point to the greedy repair, the weighted objective and the lack of vehicle-minimization operators.

For operators, moderate weights improve coherence within a route at little travel cost, whereas large weights add vehicles, which on ALMRRC means extra round trips between depot and delivery area. Where batteries bind, a single recharge before the first customer already keeps fleets smaller than depletion alone, provided an extra vehicle costs more than the charging time it saves. The weight can also be anchored to observed behavior: executed driver tours imply at least about $79$~s of travel per avoided transition, that is $\lambda_{\mathrm{Z}}\gtrsim40$, a conditional lower bound that holds only if drivers trade travel against transitions at one common weight.

Penalty-aware local search and a repair that weighs recharging against splitting jointly would most directly address the two solver limitations found here; the single-recharge rule could also be replaced by one that places several recharges, or optimizes their positions and amounts jointly along the route. Further extensions include multi-vehicle instances built from same-station ALMRRC routes, finite station capacity with waiting times, heterogeneous fleets, multiple charging technologies, dynamic or stochastic customer sets, and dedicated vehicle-minimization operators under a lexicographic acceptance criterion.

\section*{Data and code availability}
The ALMRRC dataset used in this study is publicly available through the Amazon Last Mile Routing Research Challenge. The solver and experiment scripts are available from the authors upon request. 

\section*{Declarations}

\noindent\textbf{Funding.}
This research received no external funding.

\noindent\textbf{Declaration of generative AI use.}
During manuscript preparation, the author used Claude (Anthropic) for language editing and readability enhancement, and subsequently verified and approved all final text.

% \bibliographystyle{abbrv}
% \bibliography{refs}

\bibliographystyle{abbrvurl}
\bibliography{refs}

@article{Solomon1987,
  author  = {Solomon, Marius M.},
  title   = {Algorithms for the Vehicle Routing and Scheduling Problems
             with Time Window Constraints},
  journal = {Operations Research},
  volume  = {35},
  number  = {2},
  pages   = {254--265},
  year    = {1987},
  doi     = {10.1287/opre.35.2.254}
}

@book{TothVigo2014,
  editor    = {Toth, Paolo and Vigo, Daniele},
  title     = {Vehicle Routing: Problems, Methods, and Applications},
  edition   = {Second},
  publisher = {SIAM},
  series    = {MOS-SIAM Series on Optimization},
  year      = {2014},
  address   = {Philadelphia, PA},
  doi       = {10.1137/1.9781611973594}
}

@article{Prins2004,
  author  = {Prins, Christian},
  title   = {A Simple and effective evolutionary algorithm for the
             vehicle routing problem},
  journal = {Computers \& Operations Research},
  volume  = {31},
  number  = {12},
  pages   = {1985--2002},
  year    = {2004},
  doi     = {10.1016/S0305-0548(03)00158-8}
}

@article{Vidal2016Split,
  author  = {Vidal, Thibaut},
  title   = {Technical Note: Split Algorithm in {O(n)} for the
             Capacitated Vehicle Routing Problem},
  journal = {Computers \& Operations Research},
  volume  = {69},
  pages   = {40--47},
  year    = {2016},
  doi     = {10.1016/j.cor.2015.11.012}
}

@article{VidalHGS2022,
  author  = {Vidal, Thibaut},
  title   = {Hybrid Genetic Search for the {CVRP}: Open-Source
             Implementation and {SWAP*} Neighborhood},
  journal = {Computers \& Operations Research},
  volume  = {140},
  pages   = {105643},
  year    = {2022},
  doi     = {10.1016/j.cor.2021.105643}
}

@article{ErdoganMillerHooks2012,
  author  = {Erdo\u{g}an, Sevgi and Miller-Hooks, Elise},
  title   = {A Green Vehicle Routing Problem},
  journal = {Transportation Research Part E: Logistics and
             Transportation Review},
  volume  = {48},
  number  = {1},
  pages   = {100--114},
  year    = {2012},
  doi     = {10.1016/j.tre.2011.08.001}
}

@article{Schneider2014,
author = {Schneider, Michael and Stenger, Andreas and Goeke, Dominik},
 doi = {10.1287/trsc.2013.0490},
 journal = {Transportation Science},
 number = {4},
 pages = {500--520},
 publisher = {INFORMS},
 title = {The Electric Vehicle-Routing Problem with Time Windows and Recharging Stations},
 volume = {48},
 year = {2014}
}

@article{KeskinCatay2016,
  author  = {Keskin, Merve and \c{C}atay, B\"ulent},
  title   = {Partial Recharge Strategies for the Electric Vehicle
             Routing Problem with Time Windows},
  journal = {Transportation Research Part C: Emerging Technologies},
  volume  = {65},
  pages   = {111--127},
  year    = {2016},
  doi     = {10.1016/j.trc.2016.01.013}
}

@article{Montoya2017,
  author  = {Montoya, Alejandro and Gu\'eret, Christelle and Mendoza,
             Jorge E.\ and Villegas, Juan G.},
  title   = {The Electric Vehicle Routing Problem with Nonlinear
             Charging Function},
  journal = {Transportation Research Part B: Methodological},
  volume  = {103},
  pages   = {87--110},
  year    = {2017},
  doi     = {10.1016/j.trb.2017.02.004}
}

@article{HiermannPuchinger2016,
  author  = {Hiermann, Gerhard and Puchinger, Jakob and Ropke, Stefan
             and Hartl, Richard F.},
  title   = {The Electric Fleet Size and Mix Vehicle Routing Problem
             with Time Windows and Recharging Stations},
  journal = {European Journal of Operational Research},
  volume  = {252},
  number  = {3},
  pages   = {995--1018},
  year    = {2016},
  doi     = {10.1016/j.ejor.2016.01.038}
}

@article{Froger2019,
  author  = {Froger, Aur\'elien and Mendoza, Jorge E.\ and Jabali,
             Ola and Laporte, Gilbert},
  title = {Improved formulations and algorithmic components for the electric vehicle routing problem with nonlinear charging functions},
  journal = {Computers \& Operations Research},
  volume  = {104},
  pages   = {256--294},
  year    = {2019},
  doi     = {10.1016/j.cor.2018.12.013}
}

@article{Lee2020,
  title={An exact algorithm for the electric-vehicle routing problem with nonlinear charging time},
  author={Lee, Chungmok},
  journal={Journal of the Operational Research Society},
  volume={72},
  number={7},
  pages={1461--1485},
  year={2021},
  publisher={Taylor \& Francis},
  doi = {10.1080/01605682.2020.1730250}
}

@article{Lee2024BPC,
  title={Branch-price-and-cut for the electric vehicle routing problem with heterogeneous recharging technologies and nonlinear recharging functions},
  author={Nafstad, Gaute Messel and Desaulniers, Guy and St{\aa}lhane, Magnus},
  journal={Transportation Science},
  volume={59},
  number={3},
  pages={628--646},
  year={2025},
  publisher={INFORMS},
  doi = {10.1287/trsc.2024.0725}
}

@article{Zhang2022Capacitated,
  title = {Branch-and-cut-and-price for the Electric Vehicle Routing Problem with Time Windows, Piecewise-Linear Recharging and Capacitated Recharging Stations},
journal = {Computers \& Operations Research},
volume = {145},
pages = {105870},
year = {2022},
issn = {0305-0548},
doi = {10.1016/j.cor.2022.105870},
author = {Edward Lam and Guy Desaulniers and Peter J. Stuckey},
}

@book{RiosMercado2020,
  editor    = {R\'ios-Mercado, Roger Z.},
  title     = {Optimal Districting and Territory Design},
  series    = {International Series in Operations Research \&
               Management Science},
  volume    = {284},
  publisher = {Springer},
  address   = {Cham},
  year      = {2020},
  doi       = {10.1007/978-3-030-34312-5}
}

@article{Haugland2007,
  author  = {Haugland, Dag and Ho, Sin C.\ and Laporte, Gilbert},
  title   = {Designing Delivery Districts for the Vehicle Routing
             Problem with Stochastic Demands},
  journal = {European Journal of Operational Research},
  volume  = {180},
  number  = {3},
  pages   = {997--1010},
  year    = {2007},
  doi     = {10.1016/j.ejor.2005.11.070}
}

@article{LeiLaporteGuo2012,
  author  = {Lei, Hongtao and Laporte, Gilbert and Guo, Bo},
  title   = {Districting for Routing with Stochastic Customers},
  journal = {EURO Journal on Transportation and Logistics},
  volume  = {1},
  number  = {1--2},
  pages   = {67--85},
  year    = {2012},
  doi     = {10.1007/s13676-012-0005-x}
}

@article{Schneider2015TerritoryVRP,
  author  = {Schneider, Michael and Stenger, Andreas and Schwahn,
             Fabian and Vigo, Daniele},
  title   = {Territory-Based Vehicle Routing in the Presence of
             Time-Window Constraints},
  journal = {Transportation Science},
  volume  = {49},
  number  = {4},
  pages   = {732--751},
  year    = {2015},
  doi     = {10.1287/trsc.2014.0539}
}

@article{NucamendiGuillen2018,
  title={A discrete bilevel brain storm algorithm for solving a sales territory design problem: a case study},
  author={Nucamendi-Guill{\'e}n, Samuel and D{\'a}vila, D{\'a}maris and Camacho-Vallejo, Jos{\'e} Fernando and Gonz{\'a}lez-Ram{\'\i}rez, Rosa G.},
  journal={Memetic Computing},
  volume={10},
  number={4},
  pages={441--458},
  year={2018},
  publisher={Springer},
  doi={10.1007/s12293-018-0266-5}
}

@article{Bender2018,
  author  = {Bender, Matthias and Kalcsics, J\"org and Meyer, Anne},
  title   = {Districting for Parcel Delivery Services: A Two-Stage
             Solution Approach and a Real-World Case Study},
  journal = {Omega},
  volume  = {96},
  pages   = {102283},
  year    = {2020},
  doi     = {10.1016/j.omega.2020.102283}
}

@article{Sandoval2022,
  author  = {Sandoval, Mario G.\ and Alvarez-Miranda, Eduardo and
             Pereira, Jordi and Ríos-Mercado, Roger Z.\ and
             D\'iaz, Juan A.},
  title   = {A Novel Districting Design Approach for On-Time Last-Mile
             Delivery: An Application on an Express Postal Company},
  journal = {Omega},
  volume  = {113},
  pages   = {102687},
  year    = {2022},
  doi     = {10.1016/j.omega.2022.102687}
}

@article{Lespay2022,
  author  = {Lespay, Hugo and Suchan, Karol},
  title   = {Territory Design for the Multi-Period Vehicle Routing
             Problem with Time Windows},
  journal = {Computers \& Operations Research},
  volume  = {145},
  pages   = {105866},
  year    = {2022},
  doi     = {10.1016/j.cor.2022.105866}
}

@article{Groer2009,
  author  = {Gro\"er, Chris and Golden, Bruce and Wasil, Edward},
  title   = {The Consistent Vehicle Routing Problem},
  journal = {Manufacturing \& Service Operations Management},
  volume  = {11},
  number  = {4},
  pages   = {630--643},
  year    = {2009},
  doi     = {10.1287/msom.1080.0243}
}

@article{Merchan2022,
  author  = {Merch\'an, Daniel and Arora, Jatin and Pachon, Julian and
             Konduri, Karthik and Winkenbach, Matthias and Parks,
             Steven and Noszek, Joseph},
  title   = {2021 {A}mazon Last Mile Routing Research Challenge:
             Data Set},
  journal = {Transportation Science},
  volume  = {58},
  number  = {1},
  pages   = {8--11},
  year    = {2024},
  doi     = {10.1287/trsc.2022.1173}
}

@article{CookHeldHelsgaun2024,
  author  = {Cook, William and Held, Stephan and Helsgaun, Keld},
  title   = {Constrained Local Search for Last-Mile Routing},
  journal = {Transportation Science},
  volume  = {58},
  number  = {1},
  pages   = {12--26},
  year    = {2024},
  doi     = {10.1287/trsc.2022.1185}
}

@article{Wu2022Drivers,
  author  = {Wu, Chen and Song, Yin and March, Verdi and Duthie, Eden},
  title   = {Learning from Drivers to Tackle the {A}mazon Last Mile
             Routing Research Challenge},
  journal = {arXiv preprint arXiv:2205.04001},
  year    = {2022},
  doi     = {10.48550/arXiv.2205.04001}
}

@article{DieterCaron2024,
  title = {Integrating driver behavior into last-mile delivery routing: Combining machine learning and optimization in a hybrid decision support framework},
journal = {European Journal of Operational Research},
volume = {311},
number = {1},
pages = {283--300},
year = {2023},
issn = {0377-2217},
doi = {10.1016/j.ejor.2023.04.043},
author = {Peter Dieter and Matthew Caron and Guido Schryen},
}

@article{ZattoniScroccaro2024,
  author  = {Zattoni Scroccaro, Pedro and van Beek, Piet and
             Mohajerin Esfahani, Peyman and Atasoy, Bilge},
  title   = {Inverse Optimization for Routing Problems},
  journal = {Transportation Science},
  volume  = {59},
  number  = {2},
  pages   = {301--321},
  year    = {2025},
  doi     = {10.1287/trsc.2023.0241}
}

@article{Vidal2012HGS,
  author  = {Vidal, Thibaut and Crainic, Teodor Gabriel and Gendreau, Michel
             and Lahrichi, Nadia and Rei, Walter},
  title   = {A Hybrid Genetic Algorithm for Multidepot and Periodic
             Vehicle Routing Problems},
  journal = {Operations Research},
  volume  = {60}, number = {3}, pages = {611--624}, year = {2012},
  doi     = {10.1287/opre.1120.1048}
}

@article{Kovacs2014,
  author  = {Kovacs, Attila A. and Parragh, Sophie N. and Hartl, Richard F.},
  title   = {A Template-Based Adaptive Large Neighborhood Search for the
             Consistent Vehicle Routing Problem},
  journal = {Networks},
  volume  = {63}, number = {1}, pages = {60--81}, year = {2014},
  doi     = {10.1002/net.21522}
}

@article{Feillet2014,
  author  = {Feillet, Dominique and Garaix, Thierry and Lehuédé, Fabien
             and Péton, Olivier and Quadri, Dominique},
  title   = {A New Consistent Vehicle Routing Problem for the Transportation
             of People with Disabilities},
  journal = {Networks},
  volume  = {63}, number = {3}, pages = {211--224}, year = {2014},
  doi     = {10.1002/net.21538}
}

@incollection{OliverSmithHolland1987,
  author    = {Oliver, I. M. and Smith, D. J. and Holland, J. R. C.},
  title     = {A Study of Permutation Crossover Operators on the
               Traveling Salesman Problem},
  booktitle = {Proceedings of the Second International Conference on
               Genetic Algorithms},
  pages     = {224--230}, year = {1987}, publisher = {Lawrence Erlbaum}
}

@article{Wilcoxon1945,
  author  = {Wilcoxon, Frank},
  title   = {Individual Comparisons by Ranking Methods},
  journal = {Biometrics Bulletin},
  volume  = {1}, number = {6}, pages = {80--83}, year = {1945},
  doi     = {10.2307/3001968}
}

@article{Spearman1904,
  author  = {Spearman, C.},
  title   = {The Proof and Measurement of Association between Two Things},
  journal = {The American Journal of Psychology},
  volume  = {15}, number = {1}, pages = {72--101}, year = {1904},
  doi     = {10.2307/1412159}
}

@article{Goeke2015,
  author  = {Goeke, Dominik and Schneider, Michael},
  title   = {Routing a Mixed Fleet of Electric and Conventional Vehicles},
  journal = {European Journal of Operational Research},
  volume  = {245}, number = {1}, pages = {81--99}, year = {2015},
  doi     = {10.1016/j.ejor.2015.01.049}
}

@article{Battarra2014Clustered,
  author  = {Battarra, Maria and Erdo{\u{g}}an, G{\"u}ne{\c{s}} and Vigo, Daniele},
  title   = {Exact Algorithms for the Clustered Vehicle Routing Problem},
  journal = {Operations Research},
  volume  = {62},
  number  = {1},
  pages   = {58--71},
  year    = {2014},
  doi = {10.1287/opre.2013.1227}
}

@article{HintschIrnich2020,
  author  = {Hintsch, Timo and Irnich, Stefan},
  title   = {Exact solution of the soft-clustered vehicle-routing problem},
  journal = {European Journal of Operational Research},
  volume  = {280},
  number  = {1},
  pages   = {164--178},
  year    = {2020},
  doi = {10.1016/j.ejor.2019.07.019}
}

@article{Vidal2013HGSTW,
  author  = {Vidal, Thibaut and Crainic, Teodor Gabriel and Gendreau, Michel and Prins, Christian},
  title   = {A hybrid genetic algorithm with adaptive diversity management for a large class of vehicle routing problems with time-windows},
  journal = {Computers \& Operations Research},
  volume  = {40},
  number  = {1},
  pages   = {475--489},
  year    = {2013},
  doi     = {10.1016/j.cor.2012.07.018}
}

@article{Desaulniers2016Exact,
  author  = {Desaulniers, Guy and Errico, Fausto and Irnich, Stefan and Schneider, Michael},
  title   = {Exact algorithms for electric vehicle-routing problems with time windows},
  journal = {Operations Research},
  volume  = {64},
  number  = {6},
  pages   = {1388--1405},
  year    = {2016},
  doi     = {10.1287/opre.2016.1535}
}

@article{Jin2026CluEVRP,
  author  = {Jin, Yuheng and Bao, Xiaoguang and Wang, Zhaocai},
  title   = {A two-stage hybrid heuristic approach combining genetic algorithm and variable neighborhood descent for the clustered electric vehicle routing problem},
  journal = {Expert Systems with Applications},
  volume  = {298},
  pages   = {129848},
  year    = {2026},
  doi     = {10.1016/j.eswa.2025.129848}
}

@article{SunArslan2025,
  author  = {Sun, Huai Jun and Arslan, Okan},
  title   = {A contextual framework for learning routing experiences in last-mile delivery},
  journal = {Transportation Research Part B: Methodological},
  volume  = {194},
  pages   = {103172},
  year    = {2025},
  doi     = {10.1016/j.trb.2025.103172}
}

\appendix
% =====================================================================
\section{Two-index MILP used in the exact validation}
\label{app:milp}
% =====================================================================
\setcounter{equation}{0}
\renewcommand{\theequation}{A.\arabic{equation}}
 
Let $N'' = \{0\} \cup V_0 \cup F'$, where $F'$ contains $\nu$ copies of each station, and let $A''$ be the arcs between distinct nodes of $N''$, excluding arcs between two station copies. Binary $x_{ij}$ indicates that some vehicle traverses arc $(i,j)\in A''$. Since every customer and every station copy is visited at most once, the continuous variables need no vehicle index: $u_i$ is the cumulative load after node $i$, $\tau_i$ the arrival time, $w_i$ the lateness at customer $i$, $y_i$ the state of charge on arrival at $i \in V_0 \cup F'$, $Y_f$ the state of charge on departure from station copy $f$, and $\Delta t_f$ the charging time at $f$. We set $Y_0 = Q_b$, $\tau_0 = s_0 = 0$, $q_f = s_f = 0$ for $f\in F'$, $\bar{M}_b = Q_b + h \max_{(i,j)} d_{ij}$, and $\bar{M}=10^{7}$, which exceeds any route duration on these instances. Arc variables are defined only on $A''$. The nonnegative variable $\eta_{ifj}$ (continuous suffices, since $\lambda_{\mathrm{Z}}>0$) marks a zone transition through station copy $f$ between customers $i$ and $j$. The weight $\epsilon=10^{-2}$ in~\eqref{eq:A-obj} is a tie-break explained below. The integer variable $o_i$ orders the non-depot nodes within their route for the subtour-elimination constraints below.
\begin{align}
\min \quad & \sum_{(i,j)\in A''} d_{ij}x_{ij} + \lambda_{\mathrm{TW}}\sum_{i\in V_0} w_i + \gamma\sum_{j} x_{0j} + \lambda_{\mathrm{ch}}\sum_{f\in F'}\Delta t_f \nonumber\\
 & + \lambda_{\mathrm{Z}}\Bigl[\sum_{\substack{(i,j)\in A_{V_0}\\ z_i\ne z_j}} x_{ij} + \sum_{\substack{i,j\in V_0\\ z_i\ne z_j}}\sum_{f\in F'} \eta_{ifj}\Bigr] {\color{black} {}+ \epsilon\sum_{f\in F'}\sum_{j} x_{jf}} \label{eq:A-obj}\\
\text{s.t.}\quad & \textstyle\sum_{j} x_{ij} = \sum_{j} x_{ji} = 1, && \forall i\in V_0, \label{eq:A-visit}\\
& \textstyle\sum_{j} x_{fj} = \sum_{j} x_{jf} \le 1, && \forall f\in F', \label{eq:A-station}\\
& \textstyle\sum_{j} x_{0j} = \sum_{j} x_{j0} \le |K|, && \label{eq:A-fleet}\\
& u_j \ge u_i + q_j - Q(1-x_{ij}), && {\color{black}\forall (i,j)\in A'',\ i,j\ne 0,} \label{eq:A-load}\\
& q_i \le u_i \le Q \ (i\in V_0), \qquad 0 \le u_f \le Q \ (f\in F'), && \label{eq:A-cap}\\
& {\color{black} o_i - o_j + |V_0\cup F'|\,x_{ij} \le |V_0\cup F'| - 1,} && {\color{black}\forall (i,j)\in A'',\ i,j\ne 0,} \label{eq:A-mtz}\\
& {\color{black} 1 \le o_i \le |V_0\cup F'|,} && {\color{black}\forall i\in V_0\cup F',} \label{eq:A-order}\\
& \tau_j \ge \tau_i + s_i + \Delta t_i + d_{ij} - \bar{M}(1-x_{ij}), && \forall (i,j)\in A'',\ j\ne 0, \label{eq:A-time}\\
& e_i \le \tau_i,\quad w_i \ge \tau_i - l_i,\quad w_i\ge 0, && \forall i\in V_0, \label{eq:A-tw}\\
& y_j \le y_i - h\,d_{ij} + \bar{M}_b(1-x_{ij}), && {\color{black}\forall (i,j)\in A'',\ i\in V_0,\ j\ne 0,} \label{eq:A-bat-cust}\\
& y_j \le Y_i - h\,d_{ij} + \bar{M}_b(1-x_{ij}), && {\color{black}\forall (i,j)\in A'',\ i\in\{0\}\cup F',\ j\ne 0,} \label{eq:A-bat-stat}\\
& y_i - h\,d_{i0} \ge -\bar{M}_b(1-x_{i0}), && \forall i\in V_0, \label{eq:A-return}\\
& Y_f - h\,d_{f0} \ge -\bar{M}_b(1-x_{f0}), && \forall f\in F', \label{eq:A-return-f}\\
& Y_f = y_f + \Delta t_f/g,\quad Y_f \le Q_b,\quad 0 \le \Delta t_f \le g\,Q_b\textstyle\sum_{j} x_{jf}, && \forall f\in F', \label{eq:A-charge}\\
& y_i \ge 0 \ (i \in V_0\cup F'), && \label{eq:A-nonneg}\\
& \eta_{ifj} \ge x_{if} + x_{fj} - 1,\quad \eta_{ifj}\ge 0, && \forall i,j\in V_0,\ z_i\ne z_j,\ f\in F', \label{eq:A-eta}\\
& x_{ij}\in\{0,1\}, && \forall (i,j)\in A'', \label{eq:A-bin}
\end{align}
with $\Delta t_i = 0$ for $i \in V_0 \cup \{0\}$. Constraints \eqref{eq:A-bat-cust}--\eqref{eq:A-return-f} propagate the state of charge along every arc, including the return to the depot, and \eqref{eq:A-charge} applies the linear profile $\phi_{\mathrm{lin}}$. Without \eqref{eq:A-eta}, a transition across a station visit, $z_a, f, z_b$, would be missed, since neither arc of the path is a customer-to-customer arc (Remark~\ref{rem:arcs}). Constraints~\eqref{eq:A-mtz}--\eqref{eq:A-order} are Miller--Tucker--Zemlin subtour-elimination constraints. They are required on the validation instances because the connectivity arguments that exclude subtours in Section~\ref{sec:formulation} do not apply here: each station is placed at a customer location, so a station copy lies at zero distance from its host and the time big-$M$ in~\eqref{eq:A-time} does not forbid a cycle through such a pair, while the synthetic demands are small relative to $Q$, so the load constraints~\eqref{eq:A-load}--\eqref{eq:A-cap} never bind and are kept only for completeness. 
The objective also carries a negligible tie-break $\epsilon\sum_{f\in F'}\sum_{j} x_{jf}$ with $\epsilon=10^{-2}$, which suppresses zero-duration station visits that would otherwise be cost-neutral; it is subtracted from the reported costs, and since $F'$ has six copies on these instances, the reported cost of a proven MILP solution is within $0.06$ of the optimum of the unperturbed objective.
 
\paragraph{Validity of the transition-only zone term:}
Let $T(R)$ be the number of transitions on the customer subsequence of $R$, so that $\Phi_{\mathrm{Z}}(R) = T(R) + (\text{number of re-entries}) \ge T(R)$. Let $f_T$ and $f_\Phi$ denote the objectives with zone terms $\lambda_{\mathrm{Z}}\sum_R T(R)$ and $\lambda_{\mathrm{Z}}\sum_R \Phi_{\mathrm{Z}}(R)$, all other terms being equal. Then $f_\Phi(S) \ge f_T(S)$ for every solution $S$. If $S^{*}$ minimizes $f_T$ and contains no re-entry, then $f_\Phi(S^{*}) = f_T(S^{*}) \le f_T(S) \le f_\Phi(S)$ for every $S$, so $S^{*}$ also minimizes $f_\Phi$. The argument applies to the proven optima (instances with up to $10$ customers); for the $12$-customer incumbents it only gives $f_\Phi = f_T$ at the incumbent.

\end{document}